\documentclass[11pt,a4paper]{article}
\usepackage{fontspec}
\IfFontExistsTF{Latin Modern Roman}{%
  \setmainfont{Latin Modern Roman}
}{%
  \setmainfont{lmroman10-regular.otf}[
    BoldFont={lmroman10-bold.otf},
    ItalicFont={lmroman10-italic.otf},
    BoldItalicFont={lmroman10-bolditalic.otf}]
}
\usepackage{amsmath,amssymb,amsthm,mathtools}
\usepackage[margin=26mm,headheight=14pt]{geometry}
\usepackage{enumitem}
\usepackage{needspace}
\usepackage{xcolor}
\usepackage{graphicx}
\usepackage{tikz}
\usetikzlibrary{arrows.meta,calc,positioning,decorations.pathreplacing}
\usepackage{placeins}
\usepackage[font=small,labelfont=normalfont,labelsep=quad]{caption}

\usepackage{hyperref}
\hypersetup{unicode=true,colorlinks=true,
  linkcolor=blue!40!black,citecolor=blue!40!black,urlcolor=blue!40!black,
  pdftitle={Pathwise nonuniqueness for fractional Volterra equations in the subcritical regime},
  pdfauthor={Jie Xiong and Jiayu Zheng},
  pdfsubject={Weak coupling, conditional probability kernels, restarted mass, and pathwise separation under a common noise}}
\numberwithin{equation}{section}
\newtheoremstyle{paperplain}{8pt}{8pt}{\itshape}{}{\bfseries}{.}{0.6em}{}
\newtheoremstyle{paperdefinition}{8pt}{8pt}{\normalfont}{}{\bfseries}{.}{0.6em}{}
\newtheoremstyle{paperremark}{8pt}{8pt}{\normalfont}{}{\itshape}{.}{0.6em}{}
\theoremstyle{paperplain}
\newtheorem{theorem}{Theorem}[section]
\newtheorem{lemma}[theorem]{Lemma}
\newtheorem{proposition}[theorem]{Proposition}
\newtheorem{corollary}[theorem]{Corollary}
\theoremstyle{paperdefinition}
\newtheorem{definition}[theorem]{Definition}
\theoremstyle{paperremark}
\newtheorem{remark}[theorem]{Remark}

\newcommand{\Pp}{\mathbb P}

\DeclareMathOperator{\Law}{Law}

\allowdisplaybreaks[2]
\setlist[enumerate]{label=\textup{(\roman*)},leftmargin=2.5em,itemsep=3pt}
\newcommand{\proofstep}[1]{%
  \par\Needspace{5\baselineskip}\medskip
  \noindent\textbf{#1}\par\nobreak\smallskip}

\title{Pathwise nonuniqueness for fractional Volterra equations\\ in the subcritical regime}
\author{%
  Jie Xiong\thanks{Department of Mathematics, Southern University of Science
  and Technology, Shenzhen, China. Email:
  \href{mailto:xiongj@sustc.edu.cn}{\texttt{xiongj@sustc.edu.cn}}.
  Supported by the National Key R\&D Program of China under Grant
  No.~2022YFA1006102 and the National Natural Science Foundation of China
  under Grant No.~12471418.}
  \and
  Jiayu Zheng\thanks{Faculty of Computational Mathematics and Cybernetics,
  Shenzhen MSU-BIT University, Shenzhen, 518172, China. Email:
  \href{mailto:jyzheng@smbu.edu.cn}{\texttt{jyzheng@smbu.edu.cn}}.}
}
\date{}

\begin{document}
\maketitle

\begin{abstract}
We prove pathwise nonuniqueness for nonnegative stochastic Volterra
equations with kernel $K_a(t)=t^{a-1}/\Gamma(a)$, affine drift
$b+\beta x$, and diffusion coefficient $\sigma x^\gamma$ throughout
the strictly subcritical range $0<\gamma<1/(2a)$, where $1/2<a<1$.
The result holds for $x_0,b\ge0$ with $x_0+b>0$,
$\beta\in\mathbb R$, and $\sigma>0$, and includes the square-root case.
Combined with the known pathwise uniqueness results, this establishes
the sharpness of the regularity threshold $\gamma_c=1/(2a)$
under the common assumptions, away from the endpoint.

The proof uses conditional probability kernels to couple an
interacting immigrant clan approximation to a given weak solution
under a common Brownian driver. A drift-adjusted resolvent allows
us to compare newborn clan mass with the restarted mass of the
given solution. Exponential tests control the historical contribution,
while size biasing and a Bessel time change yield lower bounds
for clan mass. Mass-ratio estimates and aggregation over clans
give a positive-probability separation estimate uniform in the
approximation parameter. A joint limit preserves this separation
and produces two global nonnegative continuous solutions driven
by the same Brownian motion.
\end{abstract}

{\raggedright\noindent\textbf{Keywords:} stochastic Volterra equation;
fractional kernels; pathwise nonuniqueness;weak coupling;
conditional probability kernel; restarted mass; size biasing.\par}

{\raggedright\noindent\textbf{2020 Mathematics Subject Classification:}
Primary 60H20; secondary 60H10, 60G17.\par}

\tableofcontents
\clearpage

\section{Introduction and main result}\label{sec:introduction}

\subsection{Background and related work}

We prove pathwise nonuniqueness for nonnegative stochastic Volterra
equations with a power diffusion coefficient throughout the strictly
subcritical range. We consider
\begin{equation}\label{eq:target}
 X_t=x_0+\int_0^tK_a(t-s)(b+\beta X_s)\,\mathrm ds
 +\sigma\int_0^tK_a(t-s)X_s^\gamma\,\mathrm dW_s,\qquad t\ge0,
\end{equation}
where $W$ is a one-dimensional standard Brownian motion, $x_0,b\ge0$,
$\beta\in\mathbb R$, $\sigma>0$, and
\begin{equation}\label{eq:kernel-parameters}
 K_a(t)=\frac{t^{a-1}}{\Gamma(a)},\qquad \frac12<a<1,\qquad
 \alpha=1-a\in(0,1/2).
\end{equation}
Here $x_0$ is the initial state, $b$ is the constant immigration rate,
$\beta$ describes linear growth or mean reversion, and $\gamma$ determines
the regularity of the diffusion coefficient near zero.

Stochastic Volterra equations incorporate past states and random
perturbations into the current evolution through an integral kernel,
providing natural models for stochastic systems with memory.
The fractional kernel considered here is singular at zero and
square-integrable on every finite time interval, so the corresponding
stochastic convolution is well defined as an It\^o integral.
The dependence of the kernel on the observation time, however, means that
the solution is generally neither Markovian nor a semimartingale.
Consequently, well-posedness can differ from that of a classical
stochastic differential equation even when the diffusion coefficients have
the same form. Resolvents, infinite-dimensional lifts, and convolution
martingale problems provide important tools for studying these equations;
see~\cite{ALP,AJCLP,MS,PS}.

The square-root case $\gamma=1/2$ of~\eqref{eq:target} has important
modeling applications. When the kernel is the constant function $1$,
the equation reduces to a classical square-root diffusion, or the CIR
model~\cite{CIR} in the mean-reverting regime, whose instantaneous
quadratic variation density is proportional to the current state.
Replacing the constant kernel by the fractional
kernel~\eqref{eq:kernel-parameters} gives the structure of the variance
equation in the rough Heston model, with roughness parameter
$H=a-1/2\in(0,1/2)$.
El Euch and Rosenbaum~\cite{ER} studied its characteristic function using
a fractional Riccati equation. Jaisson and Rosenbaum~\cite{JR} obtained
an integrated fractional CIR process as a scaling limit of nearly unstable
Hawkes processes with heavy-tailed memory kernels.
These results explain the relevance of singular square-root equations
both to stochastic volatility modeling and to microscopic systems with
long-range dependence.

The weak solution theory for square-root Volterra equations is well
developed. Mytnik and Salisbury~\cite[Theorem~1.2]{MS} proved weak
uniqueness under their assumptions on nonnegative inputs.
Abi Jaber, Larsson, and Pulido~\cite{ALP} developed the theory of affine
Volterra processes, establishing existence of nonnegative weak solutions,
affine transform formulas, and uniqueness in law for square-root models.
Their nonnegative weak existence result also applies to continuous
nonaffine coefficients with linear growth satisfying the appropriate
boundary conditions; it will be used here to construct finite systems of
immigrant clans. Abi Jaber, Cuchiero, Larsson, and
Pulido~\cite{AJCLP} studied more general weak existence and stability
questions through convolution martingale problems.
Abi Jaber, Alfonsi, and Szulda~\cite{AAS} further studied stochastic
Volterra equations with general kernels in closed convex domains and weak
uniqueness for related square-root equations.
As regards long-time behavior and regularity of the law, Friesen and
Jin~\cite{FJ} studied stationarity, limiting distributions, and regularity
of densities for Volterra square-root processes.
Friesen, Gerhold, and Wiedermann~\cite{FGW} studied their boundary
behavior, proving under suitable assumptions that processes driven by
rough kernels hit zero with positive probability and that their
fixed-time distributions may have an atom at zero.

Pathwise uniqueness asks whether the solution is determined by the
driving noise: must two solutions on the same filtered probability space,
with the same initial value and driven by the same Brownian motion, be
indistinguishable? This question is closely related to the existence of
strong solutions and is particularly relevant to square-root Volterra
equations. For classical one-dimensional stochastic differential equations,
the Yamada--Watanabe method~\cite{YW} controls the difference of two
solutions through the modulus of continuity of the diffusion coefficient
and applies to the square-root coefficient.
In~\eqref{eq:target}, the diffusion coefficient is smooth on the positive
half-line and loses regularity only at the zero boundary, where the
singularity of the fractional kernel changes the effect of the noise.

For singular Volterra equations, Mytnik and
Salisbury~\cite[Theorem~1.1]{MS} used a connection with a point-source
stochastic partial differential equation governed by a degenerate
diffusion operator to prove pathwise uniqueness, under their coefficient
assumptions, when the H\"older exponent of the diffusion coefficient
satisfies
\begin{equation}\label{eq:known-threshold}
 \gamma>\gamma_c:=\frac{1}{2(1-\alpha)}=\frac{1}{2a}.
\end{equation}
The drift in their equation is a prescribed function of time.
Pr\"omel and Scheffels~\cite{PS} extended this uniqueness analysis to
time-inhomogeneous diffusion coefficients and state-dependent Lipschitz
drifts. The threshold reflects the interaction between the singularity of
the kernel and the regularity of the diffusion coefficient.
Since $a<1$, we have $\gamma_c>1/2$, so the pathwise uniqueness of
classical square-root diffusions does not follow from these uniqueness
conditions for singular kernels.
This raises the question of whether $\gamma_c$ is a genuine regularity
threshold for pathwise uniqueness and whether, throughout the strictly
subcritical range $0<\gamma<\gamma_c$, distinct nonnegative solutions can
be constructed with the same driving noise.

Recent preprints establish pathwise nonuniqueness in the square-root
case. Neuman~\cite[Theorem~1.1]{Neuman} constructs two nonnegative
solutions of the rough Heston variance equation with the same Brownian
driver, for positive initial variance, immigration, mean-reversion,
and noise parameters. In our notation, his equation corresponds to
$\gamma=1/2$, $x_0>0$, $b>0$, and $\beta<0$.
His proof includes a separation estimate uniform in the immigration
mesh. Huber~\cite[Theorem~1.2]{Huber} covers all $x_0,b\ge0$ and
$\beta\le0$ in the square-root model, and proves that pathwise
uniqueness holds precisely when $x_0=b=0$.
These results settle the corresponding square-root cases
of~\eqref{eq:target}.

The present paper establishes pathwise nonuniqueness
throughout the strictly subcritical range $0<\gamma<1/(2a)$
and allows arbitrary linear drift parameters $\beta\in\mathbb R$.
In particular, pathwise nonuniqueness persists even when
the H\"older exponent of the diffusion coefficient exceeds
$1/2$, provided that $\gamma<1/(2a)$.
Together with the known uniqueness results, this establishes
the sharpness of the regularity threshold away from the endpoint,
under the common assumptions.

The proof is inspired by Yu-Ting Chen's work~\cite{Chen} on pathwise
nonuniqueness for super-Brownian motion with immigration.
Chen's continuous decomposition organizes immigration approximations
into clans within a common filtration. Size biasing favors the growth
of one newborn clan, and estimates on spatial propagation control the
competing mass in its neighborhood. Combining the resulting clan
events yields separation under the original measure.

The recent square-root Volterra results also exploit the idea of
immigrant separation.
Neuman~\cite{Neuman} combines size biasing with a conditional estimate
at the zero boundary derived from fractional Riccati equations, and
uses a second change of measure together with an entropy estimate
to control the competing process.
Huber~\cite{Huber} employs finite-dimensional kernel approximations,
Poisson immigration, and a marked Paley--Zygmund argument.

The loss of additivity of the power variance is addressed by
constructing interacting immigrant clans whose individual variances
depend on the aggregate state, while their driving martingales
remain orthogonal.
Conditional probability kernels couple this system to an arbitrary
given exact weak solution under a common Brownian driver.
To control the competing mass beyond the affine setting, we develop
exponential estimates for the singular history contribution and
derive lower-envelope estimates for the augmented clan mass through
a Bessel representation with a random clock.
The strictly subcritical condition provides the gap between the
scaling exponents required for the mass-ratio estimate.

\subsection{Main result}

We work with the fractional kernel in~\eqref{eq:kernel-parameters} and
assume
\begin{equation}\label{eq:standing}
 x_0,b\ge0,\qquad x_0+b>0,\qquad \beta\in\mathbb R,\qquad
 \sigma>0,\qquad 0<\gamma<\frac{1}{2a}.
\end{equation}
Throughout, we write $p=2\gamma$, so the strictly subcritical condition is
equivalent to $0<p<1/a<2$.

By a nonnegative continuous weak solution, we mean a filtered probability
space satisfying the usual conditions, a one-dimensional standard
Brownian motion $W$ with respect to its filtration, and a continuous
adapted process $X$ taking values in $[0,\infty)$, such that the integrals
in~\eqref{eq:target} are well defined and the equation holds simultaneously
for all $t\ge0$ on an event of probability one.
Pathwise uniqueness in the class of nonnegative continuous solutions
means that any two such solutions on the same filtered probability space,
with the same initial value and driven by the same $W$, are
indistinguishable.

Our construction starts from an arbitrary given exact weak solution
$(X,W)$, forms an approximation $Y^\varepsilon$ by aggregating immigrant
clans, and obtains another exact weak solution $Y$ in a joint limit.
To retain the distinction between the two solutions through the
approximation, the main theorem gives a separation threshold and a
positive probability lower bound that are independent of the
approximation parameter.

\begin{theorem}[Quantitative pathwise nonuniqueness in the strictly subcritical range]\label{thm:main}
Assume~\eqref{eq:kernel-parameters} and~\eqref{eq:standing}.
There exist a filtered probability space satisfying the usual conditions,
a one-dimensional standard Brownian motion $W$ on that space, and two
global nonnegative continuous adapted processes $X,Y$ such that
$X_0=Y_0=x_0$ and both $X$ and $Y$ solve~\eqref{eq:target} with the same
driver $W$.
There are constants $T_*,r_*,c_*>0$, depending only on the fixed model
parameters, such that
\begin{equation}\label{eq:main-separation}
 \mathbb P\left(\sup_{0\le t\le T_*}(Y_t-X_t)\ge r_*\right)\ge c_*.
\end{equation}
Moreover, the joint law of $(X,W)$ may be prescribed as the joint law of
any global nonnegative continuous weak solution of~\eqref{eq:target} and
its driving Brownian motion.
For every $T<\infty$ and $v\ge1$, the constructed solutions satisfy
\[
 \mathbb E\sup_{0\le t\le T}(X_t^v+Y_t^v)<\infty.
\]
Consequently, pathwise uniqueness fails for~\eqref{eq:target} in the class
of nonnegative continuous solutions.
\end{theorem}

\begin{remark}[The square-root case, the input condition, and the critical exponent]
If $\gamma=1/2$, then $a<1$ implies $\gamma<1/(2a)$, so
Theorem~\ref{thm:main} includes the nonzero-input square-root cases
treated in~\cite{Neuman,Huber}.
Together with uniqueness in law for affine Volterra
equations~\cite{ALP}, this shows that the two state processes in this
special case have the same law, while their paths separate with positive
probability under a common Brownian driver.

The condition $x_0+b>0$ covers both a positive initial value without
immigration and a zero initial value with positive immigration.
Appendix~\ref{sec:boundary} proves pathwise uniqueness before the first
hit of zero when the initial value is positive, as well as uniqueness of
the nonnegative solution when $x_0=b=0$.
Thus, within our parameter range, nonzero input is necessary for pathwise
nonuniqueness among nonnegative solutions.

The theorem concerns the strictly subcritical range $0<\gamma<1/(2a)$,
or equivalently $0<\gamma<1/[2(1-\alpha)]$ in terms of the kernel
singularity exponent $\alpha=1-a$.
Pathwise uniqueness at the critical equality $\gamma=1/(2a)$ is not
addressed here.
\end{remark}

\subsection{Weak coupling and the five steps of the proof}\label{subsec:five-steps}

Chen's continuous decomposition~\cite[Theorem~2.6]{Chen} uses the
branching property to realize independent immigrant clans within a
common filtration. Their total masses are Feller branching diffusions,
and size biasing gives a closed squared-Bessel equation in physical
time. For~\eqref{eq:target}, general power variances and the memory
kernel both enter the clan comparison.
If $p\ne1$, then in general
$\sum_i(Z_t^i)^p\ne(\sum_iZ_t^i)^p$; we therefore use a variance
allocation based on the total state.
The mass used for comparison is a resolvent convolution of the state.
Its martingale bracket depends on the state, and is not determined by
the mass alone. For the given exact solution, the entire pre-birth
history also contributes to the drift of its restarted mass.

We retain Chen's comparison between a growing immigrant and the
competing mass, and develop estimates for these Volterra quantities.
The probabilistic construction uses conditional distributions of the
whole clan system given its aggregate Brownian path.
Temporal compatibility, in the sense of the weak solution framework
of Kurtz~\cite{Kurtz}, makes this construction compatible with a common
filtration. The first four steps establish that space and its
martingale identities; the fifth explains how the history and clan
estimates produce two different solution paths.

\proofstep{Step 1: Fix an exact weak solution $(X,W)$}

On a base probability space
$(\Omega,\mathcal F,(\mathcal F_t),\mathbb P)$ satisfying the usual
conditions, fix an arbitrary global nonnegative continuous weak solution
$(X,W)$ of~\eqref{eq:target}.
It serves as the comparison process throughout the separation argument.
We keep this solution fixed and approximate the initial value and
immigration input for the second solution. The joint law of $(X,W)$
is preserved in the coupling and in the subsequent joint limit.

\proofstep{Step 2: Construct immigrant clans on a separate reference probability space}

To treat the initial value and the constant immigration rate together,
use the resolvent of the first kind
$L(t)=t^{-a}/\Gamma(1-a)$ to express their contributions as the strictly
increasing cumulative input
\[
 A(t)=\frac{x_0t^{1-a}}{\Gamma(2-a)}+bt.
\]
Partition this cumulative input into portions of mass $\varepsilon$,
with one immigrant clan assigned to each portion.
Set $s_i=A^{-1}(i\varepsilon)$ as their birth times and approximate each
immigration input by a smooth pulse $q_i^\varepsilon$ delivered over a
short interval.
This smoothing controls the deterministic input error generated by the
singular kernel at the birth times.

On a reference probability space
$(\Omega^r,\mathcal F^r,(\mathcal F_t^r),\mathbb P^r)$, construct a finite
system of immigrant clans $Z^{1,\varepsilon},\ldots,Z^{n,\varepsilon}$
satisfying
\[
 Z_t^{i,\varepsilon}=\int_0^tK_a(t-s)\bigl(q_i^\varepsilon(s)+\beta Z_s^{i,\varepsilon}\bigr)\,\mathrm ds
 +\int_0^tK_a(t-s)\,\mathrm dM_s^i.
\]
Write $Y_t^\varepsilon=\sum_i Z_t^{i,\varepsilon}$.
To recover the diffusion structure of the target equation, allocate the
instantaneous variance in proportion to each clan's share of the total
state:
\[
 \mathrm d\langle M^i,M^j\rangle_t
 =\mathbf1_{\{i=j\}}\sigma^2(Y_t^\varepsilon)^{p-1}Z_t^{i,\varepsilon}\,\mathrm dt.
\]
The right-hand side is defined to be zero when the total state is zero.
This allocation keeps the driving clan martingales orthogonal and makes
their variances sum to $\sigma^2(Y_t^\varepsilon)^p$.
When $p\ne1$, each clan's variance density depends on the total state,
giving an interacting system of immigrant clans.

Normalizing the total martingale $M^\Sigma=\sum_iM^i$, with an
independent Brownian motion supplying the noise when the total state
is zero, gives an aggregate Brownian motion $W^r$ such that
\[
 M_t^\Sigma=\sigma\int_0^t(Y_s^\varepsilon)^\gamma\,\mathrm dW_s^r.
\]
Summing the clan equations yields
\[
 Y_t^\varepsilon=H^\varepsilon(t)+\beta\int_0^tK_a(t-s)Y_s^\varepsilon\,\mathrm ds
 +\sigma\int_0^tK_a(t-s)(Y_s^\varepsilon)^\gamma\,\mathrm dW_s^r.
\]
Here $H^\varepsilon$ is the deterministic term generated by the smoothed
immigration inputs. As $\varepsilon\downarrow0$, with the birth cutoff
beyond the observation interval, it converges to
$H(t)=x_0+bt^a/\Gamma(a+1)$ locally uniformly away from zero and in
$L^v(0,T)$ for every finite $T$ and $1\le v<\infty$.
The aggregate process now has the required variance structure; it remains
to couple it with the given exact solution under the same driving noise.

\proofstep{Step 3: Transport the clans by conditional probability kernels}

Collect all clan states, clan martingales, and the auxiliary Brownian
motion on the reference space into
\[
 C^\varepsilon=(Z^{1,\varepsilon},\ldots,Z^{n,\varepsilon},M^1,\ldots,M^n,B^0),
\]
viewed as a random variable with values in a Polish path space $E_C$.
Since the marginal law of $W^r$ is Wiener measure $\mathcal W$, its
joint law with the clan system admits the disintegration
\[
 \Law_{\mathbb P^r}(W^r,C^\varepsilon)(\mathrm dw,\mathrm dc)
 =\mathcal W(\mathrm dw)\kappa^\varepsilon(w;\mathrm dc),
\]
where $\kappa^\varepsilon(w;\mathrm dc)$ is a regular conditional
distribution of the entire clan system given $W^r=w$.
This conditional law contains both the dependence among the clans and
their dependence on the aggregate Brownian motion.
Transporting the entire system $C^\varepsilon$ therefore preserves this
joint probabilistic structure.

\proofstep{Step 4: Construct a coupling space with a common noise}

The driving Brownian motion $W$ of the given exact solution and the
reference Brownian motion $W^r$ have the same Wiener law.
We may therefore substitute the original Brownian path $W(\omega)$ into
the conditional kernel above.
On the extended space $\overline\Omega^\varepsilon=\Omega\times E_C$,
define
\[
 \overline{\mathbb P}^{\,\varepsilon}(\mathrm d\omega,\mathrm dc)
 =\mathbb P(\mathrm d\omega)\kappa^\varepsilon(W(\omega);\mathrm dc).
\]
The original coordinates give $(X,W)$, and the new coordinate $c$
gives the whole clan system transported according to the corresponding
conditional distribution.
This construction preserves the joint law of $(X,W)$ and makes the joint
law of the transported clans and $W$ agree with the joint law of
$(C^\varepsilon,W^r)$ on the reference space.

To identify the filtration of the common Brownian motion, we use
independence of future Brownian increments from the past in each
original system. Conditional on the entire Brownian path, the law of
each system's past depends only on the Brownian past.
This temporal compatibility gives immersion of the given solution's
filtration and the clan system's natural filtration into the common
filtration $(\mathcal G_t)$. The continuous local martingales of both
systems retain their martingale properties and quadratic covariations.

Suppressing the coordinate notation on the extended space, $X$ still
solves the original equation, while
\[
 Y_t^\varepsilon=H^\varepsilon(t)+\beta\int_0^tK_a(t-s)Y_s^\varepsilon\,\mathrm ds
 +\sigma\int_0^tK_a(t-s)(Y_s^\varepsilon)^\gamma\,\mathrm dW_s.
\]
The two processes are now driven by the same Brownian motion, with the
clan decomposition and the orthogonal martingale structure preserved,
so their masses can be compared within the common filtration.

\proofstep{Step 5: Obtain pathwise separation from a mass comparison}

The comparison starts at the birth time of a clan. At that time,
its cumulative immigration input is still to be delivered, while the
given exact solution carries a history that contributes to its
subsequent mass evolution.
Introduce the modified resolvent kernel $L_\beta=L-\beta$ and choose a
short interval $[0,T_*]$ on which it is strictly positive.
The restarted mass of the given exact solution at a birth time $s$ is
\[
 V_s(h)=\int_0^hL_\beta(h-u)X_{s+u}\,\mathrm du.
\]
Section~\ref{sec:history} establishes the semimartingale representation
\[
 V_s(h)=\int_0^h j_s(u)\,\mathrm du+M^X_{s+h}-M^X_s,
 \qquad M_t^X=\sigma\int_0^tX_u^\gamma\,\mathrm dW_u.
\]
The pre-birth history enters the subsequent mass evolution through the
restart drift $j_s$, and the main difficulty is the singularity of the
history weight.
The condition $X_s=0$ alone does not provide the required bound on
the singular history integral
\[
 J_s=\int_0^s(s-u)^{-1-a}X_u\,\mathrm du
\]
at the restart time.
Bounded exponential tests and fractional comparison functions yield a
uniformly positive lower bound for its Laplace transform on a fixed
birth window $[s_0,s_1]$.
This gives bounded-history events $E_s=\{J_s\le R_0\}$ satisfying
\[
 \inf_{s\in[s_0,s_1]}\mathbb P(E_s)\ge p_0>0,
 \qquad 0\le j_s(h)\le H_0\quad\text{on }E_s.
\]
The restart drift of the given exact solution is thus controlled
uniformly throughout the birth window.
The bounded-history estimate also gives a uniformly positive atom at
zero at deterministic times in the birth window, independently of
the choice of weak solution; see Corollary~\ref{an:zero-atom}.

The exponential tests accommodate the actual variance $\sigma^2X^p$.
For $p\le1$, a linear lower bound on this variance is available below
a fixed state cutoff, and an exit estimate controls the localization
error. For $1<p<1/a$, the deterministic comparison equation uses an
absorption term $Bv^\kappa$, with
\[
 \max\{1+a,2/p\}<\kappa<\frac{2(1+a)}{1+ap}.
\]
A Young-type estimate bounds the negative part of the exponential
drift by a deterministic multiple of $v^m$, where
$m=(p\kappa-2)/(p-1)$.
The comparison bound $v(t)\le Ct^{-(1+a)/\kappa}+C$ makes this
compensation integrable because $(1+a)m/\kappa<1$.
Thus the history estimate extends to the nonaffine variance through
a choice of absorption exponent governed by $ap<1$.

For an immigrant clan, adding the immigration mass that has not yet
been delivered to its resolvent mass gives the augmented mass martingale
$\mathcal N_i(t)=\varepsilon+M_t^i$; write
$n_i(h)=\mathcal N_i(s_i+h)$.
Section~\ref{cl:mass-estimate-section} proves that this process is strictly
positive and is a true martingale on $[0,T_*]$, so it defines the
size-biased measure
\[
 \left.\frac{\mathrm d\mathbb Q_i}{\mathrm d\mathbb P}\right|_{\mathcal G_{T_*}}
 =\frac{\mathcal N_i(T_*)}{\varepsilon}.
\]
Its density process equals one at birth, so the bounded-history event
$E_{s_i}$ retains its probability under the new measure.
Under $\mathbb Q_i$, the augmented mass admits a representation as a
three-dimensional Bessel process evaluated at the quadratic variation
clock of the augmented mass.
The clock has density
$\sigma^2(Y^\varepsilon)^{p-1}Z^{i,\varepsilon}$ and therefore depends
on the Volterra state and, when $p\ne1$, on the aggregate state.
An integral inequality relating the resolvent mass to this clock
converts the Bessel lower envelope in intrinsic time into
negative-moment estimates and a continuous-time lower envelope in
physical age. The estimate applies to adapted variance densities
satisfying a lower bound $g\ge cZ^r$, including those of the interacting
clan system.
The corresponding scaling exponents are
\begin{equation}\label{eq:effective-exponents}
 r=\max\{1,p\},\qquad \rho=\frac{1-r(1-a)}{2-r},\qquad
 \chi=\frac{2a-1}{2-r},\qquad \rho<q<1.
\end{equation}
Here $\rho$ governs the mass scale $h^\rho$ in the estimates, and
$\chi$ is the corresponding state-scaling exponent.
The strictly subcritical condition $p<1/a$ implies $ar<1$, hence
$1-\rho=(1-ar)/(2-r)>0$, allowing a comparison exponent $q\in(\rho,1)$.
Under suitable stopping conditions, the augmented mass of a single clan
stays above $h^q$ on a short age interval with high size-biased probability.

The estimates for the two sides are combined through a mass-ratio identity
under size biasing.
Section~\ref{co:separation-section} proves that, under $\mathbb Q_i$,
\[
 \frac{V_{s_i}(h)}{n_i(h)}
 =\int_0^h\frac{j_{s_i}(u)}{n_i(u)}\,\mathrm du+\mathcal M_i(h),
\]
where $\mathcal M_i$ is a continuous local martingale.
The covariation drift introduced by the change of measure cancels exactly
with the corresponding terms in It\^o's quotient formula, leaving a drift
that depends only on the ratio of the restart drift to the augmented
clan mass.
On $E_{s_i}$, the lower envelope bounds the drift accumulated after
the pulse layer, up to the lower-envelope and state stopping times,
by $H_0\delta^{1-q}/(1-q)$. The initial pulse layer contributes
$O(\varepsilon)$ to the corresponding size-biased expectation.
The stopped ratio estimate then bounds the probability that the
restarted mass exceeds a fixed fraction of the clan mass. Together
with the clan lower envelope, this gives mass separation at a fixed
age $\delta$.

After transferring the single-clan success probabilities back to the
original measure, we use the order $\varepsilon^{-1}$ candidate clans
in the birth window to obtain mass separation for the aggregate process.
Orthogonality of the clan martingales controls pairwise intersections of
success events, while uniform moment estimates control the total loss
from exits.
This yields a separation threshold and a positive probability lower bound
independent of the approximation parameter.

In Section~\ref{li:section}, we separate the deterministic initial layer
from $Y^\varepsilon$ and take a global joint limit of
$(Y^\varepsilon-H^\varepsilon,X,W,M^\Sigma,M^X)$.
Passing martingale and covariation identities to the limit identifies
the common Brownian driver of the two limiting processes.
Inversion of the resolvent convolution then recovers the original
equation, avoiding a direct weak limit of the singular stochastic
convolutions.
Continuity of the mass-separation functional preserves positive-probability
separation at a fixed scale.
This produces a second exact solution $Y$ and completes the proof of
pathwise nonuniqueness.

\subsection{Organization of the paper}

Section~\ref{cl:construction-section} carries out the first four steps.
It introduces the resolvent mass, constructs finite interacting clan
systems, and establishes the common filtration by conditional
probability kernels and filtration immersion.
The remaining sections implement the mass comparison in the fifth step.
Section~\ref{sec:history} controls the restart drift of the given exact
solution on bounded-history events with uniformly positive probability.
Section~\ref{cl:mass-estimate-section} constructs the size-biased measures
and derives the clan mass estimates from the Bessel clock.
Section~\ref{co:separation-section} combines these estimates through the
mass-ratio identity and aggregates the single-clan events to obtain
uniform separation. Section~\ref{li:section} takes the global joint
limit, identifies the common Brownian driver, and proves the main theorem.
Appendix~\ref{sec:boundary} records the role of the zero boundary and
the nonzero input condition.

Throughout, $K*\mathrm dM$ denotes stochastic convolution, and
$\beta_+=\max\{\beta,0\}$, $\beta_-=\max\{-\beta,0\}$.
Unless stated otherwise, a constant $C$ may depend on the fixed model
parameters and a finite observation horizon, but not on the approximation
parameter or the number of immigrant clans.
Any further dependence is specified in the corresponding estimate.

\section{Immigrant clan systems and the weak coupling construction}
\label{cl:construction-section}\label{sec:construction-coupling}

This section constructs the weak coupling used to prove pathwise nonuniqueness.
Starting from a given exact weak solution $(X,W)$, we construct a finite system
of clans with equal-mass immigration inputs on a separate reference probability space.
The variance allocation keeps the driving clan martingales orthogonal while ensuring
that the aggregate process $Y^\varepsilon$ has the diffusion coefficient of the original equation.
Using the joint conditional distribution given the aggregate Brownian path,
we transport the entire immigrant clan system to the probability space carrying
the given exact solution. Temporal compatibility then yields a common filtration
that preserves the martingale structures of both systems.
Thus the exact solution $X$ and the immigration approximation $Y^\varepsilon$
are driven by the same Brownian motion $W$ in the same filtration.
This provides the probability space for the subsequent history estimates,
single-clan mass estimates, and pathwise separation argument.

\subsection{The given exact solution and its resolvent mass}
\label{sec:analytic}\label{an:coordinates-section}

The clan construction and mass estimates below primarily involve the quadratic
variation of the noise martingales. To simplify the notation for the variance
exponent, set $p=2\gamma$. The strictly subcritical condition is then $0<p<1/a<2$.

For functions $f$ and $g$ on $\mathbb R_+$, write their time convolution as
\[
(f*g)(t)=\int_0^t f(t-s)g(s)\,\mathrm ds.
\]
For a measure $L$ of locally bounded variation, write
\[
(K*L)(t)=\int_{[0,t]}K(t-s)L(\mathrm ds),
\]
whenever the integral is well defined.

\begin{definition}[Resolvent of the first kind]
Let $K$ be a convolution kernel on $\mathbb R_+$. A measure $L$ of locally
bounded variation satisfying
\[
K*L=L*K\equiv 1,
\]
is called a resolvent of the first kind of $K$.
\end{definition}

See Abi Jaber, Larsson, and Pulido \cite[equation~(2.13)]{ALP} for this definition.
When $L$ is absolutely continuous, we also use $L$ to denote its density.

For the fractional kernel considered here,
\[
K(t)=K_a(t)=\frac{t^{a-1}}{\Gamma(a)},
\qquad \frac12<a<1,
\]
the resolvent of the first kind is
\[
L(t)=\frac{t^{-a}}{\Gamma(1-a)},\qquad t>0.
\]
Indeed, the beta integral gives
\begin{equation}\label{an:kernel-resolvent}
\begin{aligned}
(K*L)(t)
&=\frac{1}{\Gamma(a)\Gamma(1-a)}
  \int_0^t(t-s)^{a-1}s^{-a}\,\mathrm ds\\
&=\frac{1}{\Gamma(a)\Gamma(1-a)}
  \int_0^1(1-u)^{a-1}u^{-a}\,\mathrm du\\
&=1,\qquad t>0.
\end{aligned}
\end{equation}

Weak existence for the original equation and the finite immigrant clan systems
constructed below follows from Abi Jaber, Larsson, and Pulido
\cite[Theorem~3.6]{ALP}. In the proof of Proposition~\ref{cl:finite-system},
a clock process with convolution kernel $1$ will be introduced to handle the
time-dependent immigration inputs. The following proposition verifies the
required properties of $K$ and the constant kernel $1$.

\begin{proposition}[Basic properties of the convolution kernels]
\label{cl:kernel-properties}
The fractional kernel $K$ and the constant kernel $1$ are nonnegative,
nonincreasing, and continuous on $(0,\infty)$. Their resolvents of the first kind
are $L(t)\,\mathrm dt$ and $\delta_0$, respectively. Both measures are
nonnegative, and, for each fixed $h\ge0$, their mass on the translated interval
$[s,s+h]$ is nonincreasing in $s$.

Moreover, there is a constant $C>0$, depending only on $a$, such that
\begin{equation}\label{cl:kernel-increments}
\begin{aligned}
&\int_0^u|K(v-r)-K(u-r)|^2\,\mathrm dr
+\int_u^vK(v-r)^2\,\mathrm dr\\
&\qquad\le C(v-u)^{2a-1},
\qquad 0\le u<v.
\end{aligned}
\end{equation}
For the constant kernel $1$, the same estimate holds whenever $0<v-u\le1$.
Consequently, both kernels satisfy the kernel assumptions of
\cite[Theorem~3.6]{ALP}.
\end{proposition}

\begin{proof}
Nonnegativity, monotonicity, and continuity at positive times follow directly
from the formulas for $K$ and $1$. By \eqref{an:kernel-resolvent} and
$1*\delta_0=1$, their resolvents of the first kind are $L(t)\,\mathrm dt$ and
$\delta_0$, respectively. Since $L$ is nonnegative and nonincreasing, for each
fixed $h\ge0$ the map
\[
s\longmapsto\int_s^{s+h}L(r)\,\mathrm dr
\]
is nonincreasing. The corresponding property for $\delta_0$ is immediate.

To prove \eqref{cl:kernel-increments}, set $h=v-u$.
The change of variables $w=(u-r)/h$ gives
\[
\begin{aligned}
&\int_0^u|K(v-r)-K(u-r)|^2\,\mathrm dr\\
&\quad=
\frac{h^{2a-1}}{\Gamma(a)^2}
\int_0^{u/h}
|(w+1)^{a-1}-w^{a-1}|^2\,\mathrm dw.
\end{aligned}
\]
Since $a>1/2$, the integrand is integrable near zero. By the mean value theorem,
it is $O(w^{2a-4})$ as $w\to\infty$. Hence
\[
\int_0^\infty
|(w+1)^{a-1}-w^{a-1}|^2\,\mathrm dw<\infty.
\]
Direct integration also gives
\[
\int_u^v K(v-r)^2\,\mathrm dr
=\frac{h^{2a-1}}{(2a-1)\Gamma(a)^2}.
\]
These two estimates yield \eqref{cl:kernel-increments}.

For the constant kernel $1$, the translation increment vanishes, and
\[
\int_0^h 1^2\,\mathrm dr=h\le h^{2a-1},
\qquad 0<h\le1.
\]
Thus both kernels satisfy the assumptions of \cite[Theorem~3.6]{ALP}.
\end{proof}

In \eqref{eq:target}, the initial value $x_0$ is nonnegative, the drift
$b+\beta x$ equals $b\ge0$ at zero, and the diffusion coefficient
$\sigma(x_+)^{p/2}$ is continuous, has linear growth, and vanishes at zero.
By \cite[Theorem~3.6]{ALP}, the equation has a global nonnegative continuous
weak solution. Fix such an exact weak solution $(X,W)$ on a filtered probability space
\[
(\Omega,\mathcal F,(\mathcal F_t),\Pp)
\]
satisfying the usual conditions.

A Volterra state process is generally not a semimartingale. We therefore
convolve the original equation with its resolvent of the first kind to obtain
a process to which It\^o's formula and changes of measure can be applied.
The given exact weak solution satisfies
\begin{equation}\label{an:reference-equation}
\begin{aligned}
X_t
={}x_0+\int_0^tK(t-s)(b+\beta X_s)\,\mathrm ds
+\sigma\int_0^tK(t-s)X_s^{p/2}\,\mathrm dW_s.
\end{aligned}
\end{equation}
Set
\[
M_t^X=\sigma\int_0^tX_s^{p/2}\,\mathrm dW_s.
\]
Convolving the equation with $L$ and using $L*K=1$ together with the
stochastic Fubini theorem gives
\[
(L*X)(t)
=\frac{x_0t^{1-a}}{\Gamma(2-a)}
+bt+\beta\int_0^tX_s\,\mathrm ds+M_t^X.
\]
To remove the state-dependent linear drift on the right-hand side,
introduce the modified resolvent kernel
\begin{equation}\label{an:modified-resolvent}
L_\beta(t):=L(t)-\beta
=\frac{t^{-a}}{\Gamma(1-a)}-\beta.
\end{equation}
Then
\begin{equation}\label{an:reference-mass}
(L_\beta*X)(t)=A(t)+M_t^X,
\qquad
A(t)=\frac{x_0t^{1-a}}{\Gamma(2-a)}+bt.
\end{equation}
Thus convolution with $L_\beta$ transforms the Volterra state process into
a semimartingale whose finite-variation part is deterministic.

To ensure that this convolution preserves nonnegativity, choose $T_*>0$ such that
\begin{equation}\label{an:positive-resolvent}
L_\beta(t)>0,\qquad 0<t\le T_*.
\end{equation}
If $\beta\le0$, any finite $T_*$ is admissible. If $\beta>0$, we may take
\[
T_*<[\beta\Gamma(1-a)]^{-1/a}.
\]
For a continuous nonnegative process $Z$, call
\[
U_t^Z:=(L_\beta*Z)(t)
=\int_0^t L_\beta(t-s)Z_s\,\mathrm ds
\]
the resolvent mass of $Z$. By \eqref{an:positive-resolvent},
this mass is nonnegative on $[0,T_*]$.

The following lemma gives the resolvent mass identity for a Volterra equation
with a general deterministic input. For the immigrant clans with zero initial
state constructed below, this identity will be used for size biasing in
Section~\ref{cl:mass-estimate-section} and for the comparison with the given
exact solution in Section~\ref{co:separation-section}.

\begin{lemma}[Resolvent mass identity]\label{an:mass}
Let $Z$ be a continuous nonnegative adapted process satisfying
\begin{equation}\label{an:general-state-equation}
\begin{aligned}
Z_t
={}z_0+\int_0^tK(t-s)
\big(q(s)+\beta Z_s\big)\,\mathrm ds
+\int_0^tK(t-s)\,\mathrm dM_s,
\qquad z_0\ge0.
\end{aligned}
\end{equation}
Here $q\ge0$ is deterministic and locally integrable, all integrals in the
equation are well defined, and $M$ is a continuous local martingale starting
from zero. Assume that the density in
$\mathrm d\langle M\rangle_t=g_t\,\mathrm dt$ can be localized to bounded
processes by a sequence of stopping times increasing to infinity.

Then, almost surely, simultaneously for all $t\ge0$,
\begin{equation}\label{an:mass-identity}
(L_\beta*Z)(t)
=\frac{z_0t^{1-a}}{\Gamma(2-a)}+Q_t+M_t,
\qquad
Q_t=\int_0^tq(s)\,\mathrm ds.
\end{equation}
In particular, the resolvent mass of a clan with zero initial state is
\begin{equation}\label{an:clan-mass}
N_t=(L_\beta*Z)(t)=Q_t+M_t.
\end{equation}
For the given exact solution $X$, substituting $z_0=x_0$, $q=b$, and $M=M^X$
yields \eqref{an:reference-mass}.
\end{lemma}

\begin{proof}
Fix a finite time horizon $T$. Suppose first that the quadratic variation
density is bounded on $[0,T]$ by a deterministic constant.
Since $a>1/2$, we have $K\in L^2(0,T)$ and $L\in L^1(0,T)$.
The integrability condition for the stochastic Fubini theorem follows from
\begin{align}
\int_0^t L(t-u)
\left(\int_0^uK(u-r)^2\,\mathrm dr\right)^{1/2}
\,\mathrm du
\nonumber
\qquad\le
\|L\|_{L^1(0,t)}\|K\|_{L^2(0,t)}
<\infty.
\label{an:mass-fubini-bound}
\end{align}
Tonelli's theorem applies to the deterministic immigration term.
For the linear drift, absolute integrability follows from the boundedness
of $Z$ on compact time intervals and the identity $L*K=1$.

Convolving \eqref{an:general-state-equation} with $L$ and using
\eqref{an:kernel-resolvent}, we obtain
\begin{align*}
(L*Z)(t)
={}&z_0\int_0^tL(u)\,\mathrm du
+\int_0^t(L*K)(t-r)
\big(q(r)+\beta Z_r\big)\,\mathrm dr
+\int_0^t(L*K)(t-r)\,\mathrm dM_r\\
={}&\frac{z_0t^{1-a}}{\Gamma(2-a)}
+Q_t+\beta\int_0^tZ_r\,\mathrm dr+M_t.
\end{align*}
Moving $\beta\int_0^tZ_r\,\mathrm dr$ to the left-hand side yields
\eqref{an:mass-identity}.

In the general case, choose stopping times $\tau_n\uparrow\infty$ such that
$g\mathbf1_{[0,\tau_n]}$ and $Z\mathbf1_{[0,\tau_n]}$ have deterministic
bounds, and set
\[
U_t^{(n)}
=\int_0^t\mathbf1_{\{r\le\tau_n\}}
\big(q(r)+\beta Z_r\big)\,\mathrm dr
+M_{t\wedge\tau_n}.
\]
Apply the preceding Fubini calculation to $z_0+K*\mathrm dU^{(n)}$.
On $\{t\le\tau_n\}$, the locality of stopped stochastic integrals and
Fubini's theorem show that this process agrees with $Z$ Lebesgue almost
everywhere on $[0,t]$, and the resulting identity agrees with the original one.

Let $n\to\infty$ for each nonnegative rational $t$, and then use the
continuity of $L_\beta*Z$, $Q$, and $M$. This proves that
\eqref{an:mass-identity} holds almost surely simultaneously at all nonnegative
times. Substituting the parameters of a clan with zero initial state and of
the given exact solution yields \eqref{an:clan-mass} and
\eqref{an:reference-mass}.
\end{proof}

\subsection{Equal-mass immigration inputs and finite clan systems}

By \eqref{an:reference-mass}, the resolvent mass of the given exact solution
$X$ is the sum of the deterministic cumulative input $A(t)$ and the continuous
martingale $M_t^X$. To construct the immigration approximation, combine the
contribution of $x_0$ and the constant immigration rate $b$ into the nonnegative input
\begin{equation}\label{cl:birth-clock}
 \ell(t)=x_0L(t)+b,\qquad
 A(t)=\int_0^t\ell(r)\,\mathrm dr
 =\frac{x_0t^{1-a}}{\Gamma(2-a)}+bt.
\end{equation}
The condition $x_0+b>0$ ensures that $A$ is continuous, strictly increasing,
and tends to infinity. We can therefore divide the immigration mass into equal
portions according to $A$. For $\varepsilon>0$, define the birth time of clan $i$ by
\[
 s_i=A^{-1}(i\varepsilon),\qquad i\ge1.
\]
The cumulative input between two consecutive birth times is exactly $\varepsilon$.

Since $K$ is singular at zero, an instantaneous injection of mass
$\varepsilon$ at a birth time would produce a singular deterministic state input.
We instead inject each portion smoothly over a short interval after birth. Set
\[
 \eta_\varepsilon=\varepsilon^2,\qquad
 h_\varepsilon=2\eta_\varepsilon,
\]
and choose a nonnegative $\varphi\in C_c^\infty((0,1))$ such that
\[
 \int_0^1\varphi(u)\,\mathrm du=1.
\]
Define
\begin{equation}\label{cl:input-pulses}
 \varphi_\eta(t)=\eta^{-1}\varphi(t/\eta),\qquad
 q_i^\varepsilon(t)
 =\varepsilon\varphi_{\eta_\varepsilon}(t-s_i),
\end{equation}
where $\varphi$ and all input functions are extended by zero outside their
defining intervals. Clan $i$ then starts receiving immigration at time $s_i$, and
\[
 \int_{s_i}^{s_i+\eta_\varepsilon}
 q_i^\varepsilon(r)\,\mathrm dr=\varepsilon.
\]
Its entire immigration input is delivered by time $s_i+\eta_\varepsilon$.
The single-clan lower-envelope estimates below begin at age $h_\varepsilon$.

Given a finite birth-time cutoff $T\ge T_*$, retain only the clans with
$s_i\le T$. Their number is
\[
 n=n_\varepsilon(T)
 =\left\lfloor\frac{A(T)}{\varepsilon}\right\rfloor.
\]
Write the unsmoothed cumulative immigration input as
\[
 A_{\rm raw}^\varepsilon(t)
 =\varepsilon\sum_{s_i\le T}\mathbf1_{\{s_i\le t\}},
\]
and define
\begin{equation}\label{cl:deterministic-inputs}
 A^\varepsilon
 =\varphi_{\eta_\varepsilon}*A_{\rm raw}^\varepsilon,
 \qquad
 H^\varepsilon
 =K*\sum_{s_i\le T}q_i^\varepsilon.
\end{equation}
Here
\[
 A^\varepsilon(t)
 =\sum_{s_i\le T}\int_0^tq_i^\varepsilon(r)\,\mathrm dr
\]
is the cumulative immigration mass delivered by time $t$, whereas
$H^\varepsilon$ is the deterministic input in the approximating equation.

To recover the original equation as $\varepsilon\downarrow0$, we need
$A^\varepsilon\to A$ and convergence of $H^\varepsilon$ to the original
deterministic input
\[
 H(t)=x_0+\frac{bt^a}{\Gamma(a+1)}.
\]
If $x_0>0$, then $H^\varepsilon(0)=0$ while $H(0)=x_0$. An initial layer
therefore develops near zero, and uniform convergence of $H^\varepsilon$ to
$H$ cannot hold on an interval containing zero. The following lemma gives
uniform boundedness on the full interval, uniform convergence away from zero,
and convergence in $L^v$. These properties will be used in the moment estimates
and the identification of the limiting equation.

\begin{lemma}[Approximation of the deterministic inputs]
\label{cl:forcing}
For every finite birth-time cutoff $T\ge T_*$,
\begin{align}
 \sup_{0\le t\le T}
 |A_{\rm raw}^\varepsilon(t)-A(t)|
 &\le\varepsilon,\notag\\
 \sup_{0\le t\le T}
 |A^\varepsilon(t)-A(t)|
 &\le\varepsilon+\omega_{A,T}(\eta_\varepsilon),
 \label{cl:cumulative-input-bound}
\end{align}
where $\omega_{A,T}$ is the modulus of continuity of $A$ on $[0,T]$.

Let
\[
 H(t)=x_0+\frac{bt^a}{\Gamma(a+1)},\qquad t\ge0,
\]
and extend $H$ by zero to negative times. There is a constant $C>0$,
independent of $\varepsilon$, such that
\begin{equation}\label{cl:state-input-bound}
 \sup_{0\le t\le T}
 \left|H^\varepsilon(t)
 -(\varphi_{\eta_\varepsilon}*H)(t)\right|
 \le C\varepsilon^{2a-1}.
\end{equation}
Consequently, as $\varepsilon\downarrow0$, the functions $H^\varepsilon$
are uniformly bounded on $[0,T]$, converge uniformly to $H$ on every $[u,T]$
with $0<u<T$, and converge to $H$ in $L^v(0,T)$ for every $1\le v<\infty$.

Moreover, on any fixed observation interval $[0,T_0]$, the uniform bound
for $H^\varepsilon$ can be chosen independently of the birth-time cutoff.
\end{lemma}

\begin{proof}
For $0\le t\le T$, the definition of the birth times gives
\[
 A_{\rm raw}^\varepsilon(t)
 =\varepsilon\left\lfloor
 \frac{A(t)}{\varepsilon}\right\rfloor.
\]
Hence
\[
 0\le A(t)-A_{\rm raw}^\varepsilon(t)\le\varepsilon.
\]
Convolution with the nonnegative unit-mass function $\varphi_\eta$ does not
increase this error. Moreover, continuity of $A$ and $A(0)=0$ give
\[
 \sup_{0\le t\le T}
 |(\varphi_\eta*A)(t)-A(t)|
 \le\omega_{A,T}(\eta).
\]
Taking $\eta=\eta_\varepsilon$ proves
\eqref{cl:cumulative-input-bound}.

To estimate the state input, introduce the smoothed convolution kernel
\[
 h^{(\eta)}=K*\varphi_\eta.
\]
Homogeneity of the fractional kernel gives
\[
 h^{(\eta)}(t)
 =\eta^{a-1}h^{(1)}(t/\eta).
\]
Since $\varphi\in C_c^\infty((0,1))$, the function $h^{(1)}$ vanishes
near zero and is smooth on finite intervals. For $t\ge2$, differentiating
the kernel directly yields
\[
 \left|(h^{(1)})'(t)\right|
 =\left|\int_0^1K'(t-u)\varphi(u)\,\mathrm du\right|
 \le Ct^{a-2}.
\]
Since $a-2<-1$, the preceding scaling relation implies
\begin{equation}\label{cl:smoothed-kernel-variation}
 h^{(\eta)}(0)=0,\qquad
 \int_0^\infty
 \left|(h^{(\eta)})'(t)\right|\,\mathrm dt
 \le C\eta^{a-1}.
\end{equation}

Set
\[
 F=A_{\rm raw}^\varepsilon-A.
\]
Using $F(0)=h^{(\eta)}(0)=0$, Stieltjes integration by parts, and
\eqref{cl:smoothed-kernel-variation}, we obtain
\[
\begin{aligned}
 \left|\int_0^t h^{(\eta)}(t-r)\,\mathrm dF(r)\right|
 &=\left|\int_0^t
 (h^{(\eta)})'(t-r)F(r)\,\mathrm dr\right|\\
 &\le\varepsilon\int_0^t
 \left|(h^{(\eta)})'(t-r)\right|\,\mathrm dr\\
 &\le C\varepsilon\eta^{a-1},
 \qquad 0\le t\le T.
\end{aligned}
\]
By \eqref{cl:input-pulses} and \eqref{cl:deterministic-inputs},
\[
 H^\varepsilon
 =h^{(\eta_\varepsilon)}*\mathrm dA_{\rm raw}^\varepsilon.
\]
Using $K*L=1$, for $t>0$ we have
\[
\begin{aligned}
 (K*\mathrm dA)(t)
 &=(K*\ell)(t)\\
 &=x_0(K*L)(t)+b\int_0^tK(r)\,\mathrm dr\\
 &=x_0+\frac{bt^a}{\Gamma(a+1)}
 =H(t).
\end{aligned}
\]
Associativity of convolution gives
\[
 h^{(\eta)}*\mathrm dA
 =\varphi_\eta*H.
\]
Thus, with $\eta=\eta_\varepsilon=\varepsilon^2$,
\[
\begin{aligned}
 \sup_{0\le t\le T}
 |H^\varepsilon(t)-(\varphi_{\eta_\varepsilon}*H)(t)|
 &\le C\varepsilon\eta_\varepsilon^{a-1}\\
 &=C\varepsilon^{2a-1}.
\end{aligned}
\]
This proves \eqref{cl:state-input-bound}. Since $a>1/2$, the right-hand
side tends to zero as $\varepsilon\downarrow0$, which explains the choice
of smoothing scale $\eta_\varepsilon=\varepsilon^2$.

The function $H$ is bounded on finite time intervals and uniformly continuous
on intervals bounded away from zero. The approximate identity property and
\eqref{cl:state-input-bound} yield uniform boundedness of $H^\varepsilon$
and uniform convergence on $[u,T]$. Dominated convergence then gives
\[
 \lim_{\varepsilon\downarrow0}
 \|H^\varepsilon-H\|_{L^v(0,T)}=0,
 \qquad 1\le v<\infty.
\]

Fix an observation interval $[0,T_0]$. If the birth-time cutoff precedes
$T_0$, adding the omitted later clans can only increase the nonnegative input
$H^\varepsilon$. If the cutoff exceeds $T_0$, clans born after $T_0$ have no
effect on the observation interval. Thus the uniform bound on a fixed
observation interval can be chosen independently of the birth-time cutoff.
\end{proof}

With the immigration inputs specified, we now construct the corresponding
nonnegative clan system. For a clan state $z=(z_1,\ldots,z_n)\in[0,\infty)^n$,
write the total state as
\[
 S=\sum_{i=1}^n z_i.
\]
The sum of the clan states should have diffusion coefficient
$\sigma S^\gamma$, so that the total martingale has instantaneous variance
$\sigma^2S^p$. For $S>0$, allocate this variance in proportion to the
relative clan states $z_i/S$ and take the driving clan martingales to be pairwise orthogonal.

Specifically, define the instantaneous variance of clan $i$ by
\[
 g_i(z)=\frac{z_i}{S}\sigma^2S^p
       =\sigma^2S^{p-1}z_i,
\]
and introduce the diagonal diffusion matrix $D(z)$:
\begin{equation}\label{cl:diagonal-coefficients}
 \begin{aligned}
 g_i(z)&=\sigma^2S^{p-1}z_i,\\
 D_{ii}(z)&=\sigma S^{(p-1)/2}\sqrt{z_i},\\
 D_{ij}(z)&=0,\qquad i\ne j.
 \end{aligned}
\end{equation}
At $S=0$, define all these coefficients to be zero. Then
\begin{equation}\label{cl:variance-sum}
 \sum_{i=1}^n g_i(z)=\sigma^2S^p,\qquad
 0\le g_i(z)\le\sigma^2S^p.
\end{equation}
This allocation ensures that the sum of the driving clan martingales has
the quadratic variation required by the original equation.

When $p=1$,
\[
 g_i(z)=\sigma^2z_i,\qquad
 D_{ii}(z)=\sigma\sqrt{z_i},
\]
and the clan equations reduce to the usual square-root Volterra equations.
When $p\ne1$, the clans interact through $S$, while their driving
martingales remain orthogonal. This orthogonality will also be used in
Section~\ref{co:separation-section} to control the probability that two clans succeed simultaneously.

We now prove global weak existence of a continuous nonnegative finite clan
system with these immigration inputs and covariance structure.

\begin{proposition}[Finite nonnegative orthogonal clan systems]
\label{cl:finite-system}
For every $\varepsilon>0$ and every finite birth-time cutoff $T\ge T_*$,
there is a filtered probability space satisfying the usual conditions that
carries a global continuous nonnegative weak solution $Z=(Z^1,\ldots,Z^n)$ of
\begin{equation}\label{cl:vector-equation}
 \begin{aligned}
 Z_t^i
 ={}&\int_0^tK(t-r)
 \bigl(q_i^\varepsilon(r)+\beta Z_r^i\bigr)\,
 \mathrm dr+\int_0^tK(t-r)\,\mathrm dM_r^i,
 \qquad Z_0^i=0,\qquad 1\le i\le n,
 \end{aligned}
\end{equation}
where $n=n_\varepsilon(T)$ and $M^1,\ldots,M^n$ are continuous martingales
starting from zero and satisfying
\begin{equation}\label{cl:clan-brackets}
 \mathrm d\langle M^i,M^j\rangle_t
 =\mathbf1_{\{i=j\}}g_i(Z_t)\,\mathrm dt.
\end{equation}
Moreover, $Z^i$ and $M^i$ vanish up to the birth time $s_i$: almost surely,
for all $t\in[0,s_i]$,
\[
 Z_t^i=M_t^i=0.
\]
\end{proposition}

\begin{proof}
If $n=0$, take the empty clan system. Henceforth assume $n\ge1$.

By \eqref{cl:diagonal-coefficients}, $D$ is continuous on the region
$S>0$. Since
\[
 |D_{ii}(z)|
 =\sigma S^{(p-1)/2}\sqrt{z_i}
 \le\sigma S^{p/2},
\]
and $p>0$, it is continuous at the origin as well.
When $z_i=0$, its $i$th row vanishes.

To extend the diffusion coefficient to the whole Euclidean space, set
$z_+=(z_1^+,\ldots,z_n^+)$ and use $D(z_+)$. By
\eqref{cl:variance-sum}, for every fixed dimension $n$,
\[
 \|D(z_+)\|_{\mathrm{HS}}^2
 =\sigma^2\left(\sum_{i=1}^n z_i^+\right)^p
 \le C_n(1+|z|^2),
\]
where the final inequality uses $p<2$. Thus the extended diffusion
coefficient is continuous and has linear growth.

The immigration rates $q_i^\varepsilon$ depend explicitly on time.
To apply the weak existence theorem \cite[Theorem~3.6]{ALP}, introduce the clock process
\[
 \Theta_t=\int_0^t1\,\mathrm dr=t.
\]
The time-dependent rate $q_i^\varepsilon(t)$ can then be written as the
function $q_i^\varepsilon(\Theta_t)$ of the augmented state.

Consider the augmented state $(Z^1,\ldots,Z^n,\Theta)$ with zero initial
state and convolution kernel matrix
\[
 \widetilde K
 =\operatorname{diag}(K,\ldots,K,1),
\]
drift coefficient
\[
 \widetilde b(z,\theta)
 =\bigl(q_1^\varepsilon(\theta)+\beta z_1,\ldots,
        q_n^\varepsilon(\theta)+\beta z_n,1\bigr),
\]
and diffusion matrix
\[
 \widetilde D(z,\theta)
 =
 \begin{pmatrix}
 D(z_+) & 0\\
 0 & 0
 \end{pmatrix}.
\]
For fixed $\varepsilon$, each $q_i^\varepsilon$ is smooth, bounded,
and nonnegative. The augmented drift and diffusion coefficients are therefore
continuous and have linear growth.

At the boundary $z_i=0$ of the nonnegative orthant, the $i$th drift
component satisfies
\[
 q_i^\varepsilon(\theta)+\beta z_i
 =q_i^\varepsilon(\theta)\ge0,
\]
and the $i$th row of the diffusion matrix vanishes. The clock coordinate
has drift $1$ and diffusion coefficient zero, so it also satisfies the boundary
condition. Proposition~\ref{cl:kernel-properties} verifies the required
kernel assumptions for every diagonal entry of the augmented convolution kernel matrix.

The initial state, coefficients, and convolution kernel of the augmented
system thus satisfy the assumptions of Abi Jaber, Larsson, and Pulido
\cite[Theorem~3.6]{ALP}. The system consequently has a global continuous
nonnegative weak solution. Its clock equation gives $\Theta_t=t$, and the
remaining coordinates satisfy the finite immigrant clan equations.

Let $B^1,\ldots,B^n$ be the first $n$ Brownian coordinates in the weak
solution and define
\[
 M_t^i=\int_0^tD_{ii}(Z_r)\,\mathrm dB_r^i.
\]
By \cite[Lemma~3.1]{ALP}, the fixed finite clan system has bounded pointwise
moments of every order on finite time intervals. Together with linear growth
of the diffusion coefficient, this implies that $M^i$ is square integrable
on every finite interval and hence is a true martingale.
The diagonal form of the diffusion matrix gives
\[
 \mathrm d\langle M^i,M^j\rangle_t
 =\mathbf1_{\{i=j\}}g_i(Z_t)\,\mathrm dt,
\]
which is \eqref{cl:clan-brackets}. The corresponding clan state equation
is precisely \eqref{cl:vector-equation}.

It remains to show that each clan vanishes before birth. By the definition
of the immigration rate, for $t\le s_i$,
$q_i^\varepsilon(t)=0$.
Taking expectations in \eqref{cl:vector-equation} and writing
$m_i(t)=\mathbb E Z_t^i$, we obtain
\[
 m_i(t)=\beta\int_0^tK(t-r)m_i(r)\,\mathrm dr,
 \qquad 0\le t\le s_i.
\]
The fractional Gronwall inequality yields
\[
 m_i(t)=0,\qquad 0\le t\le s_i.
\]
Nonnegativity and path continuity of $Z^i$ imply that, almost surely,
$Z_t^i=0$ for all $t\in[0,s_i]$. Since $g_i(z)=0$ whenever $z_i=0$,
we further have
\[
 \langle M^i\rangle_t
 =\int_0^t g_i(Z_r)\,\mathrm dr=0,
 \qquad 0\le t\le s_i.
\]
As $M^i$ is a continuous martingale starting from zero, it vanishes
throughout $[0,s_i]$.
\end{proof}

Proposition~\ref{cl:finite-system} provides all the nonnegative immigrant
clans and their driving martingales. We next sum the clan states and their
martingales, use \eqref{cl:variance-sum} to construct an aggregate Brownian
motion, and show that the aggregate process satisfies the original equation
with an approximating input.

\subsection{The aggregate Brownian motion and uniform moment estimates}

Proposition~\ref{cl:finite-system} constructs finitely many nonnegative
immigrant clans and their driving martingales. To make their sum an
approximation to the original equation, we must construct a one-dimensional
Brownian motion from the clan martingales. Orthogonality and
\eqref{cl:variance-sum} show that the quadratic variation of the total
martingale has exactly the required form. Normalizing this martingale therefore
yields an aggregate Brownian motion.

\begin{lemma}[The aggregate Brownian motion and the total state equation]
\label{cl:aggregate-driver}
For the finite immigrant clan system in Proposition~\ref{cl:finite-system}, set
\[
 Y_t^\varepsilon=\sum_{i=1}^nZ_t^i,\qquad
 M_t^\Sigma=\sum_{i=1}^nM_t^i.
\]
On a suitable extension of its filtered probability space, there is a
one-dimensional Brownian motion $W^r$ such that
\begin{align}
 Y_t^\varepsilon
 &=H^\varepsilon(t)
   +\beta\int_0^tK(t-u)Y_u^\varepsilon\,\mathrm du
+\sigma\int_0^tK(t-u)
       (Y_u^\varepsilon)^{p/2}\,\mathrm dW_u^r,
 \label{cl:aggregate-equation}\\
 M_t^\Sigma
 &=\sigma\int_0^t(Y_u^\varepsilon)^{p/2}\,\mathrm dW_u^r.
 \label{cl:aggregate-martingale}
\end{align}
\end{lemma}

\begin{proof}
By the orthogonality in \eqref{cl:clan-brackets} and the variance identity
\eqref{cl:variance-sum},
\[
\begin{aligned}
 \langle M^\Sigma\rangle_t
 =\sum_{i=1}^n\langle M^i\rangle_t
 =\int_0^t\sum_{i=1}^n g_i(Z_u)\,\mathrm du
 =\sigma^2\int_0^t(Y_u^\varepsilon)^p\,\mathrm du.
\end{aligned}
\]
Where $Y_u^\varepsilon>0$, we can normalize the total martingale by
$\sigma(Y_u^\varepsilon)^{p/2}$. Where $Y_u^\varepsilon=0$, its quadratic
variation density vanishes. An additional Brownian motion is therefore needed
to supply the quadratic variation on this set.

Adjoin a standard Brownian motion $B^0$, independent of the entire clan
system, and enlarge the original filtration by its past. Independence ensures
that the clan martingales remain martingales in the enlarged filtration and
are orthogonal to $B^0$. Define
\[
\begin{aligned}
 W_t^r
 ={}&\int_0^t
 \frac{\mathbf1_{\{Y_u^\varepsilon>0\}}}
 {\sigma(Y_u^\varepsilon)^{p/2}}\,
 \mathrm dM_u^\Sigma+\int_0^t
 \mathbf1_{\{Y_u^\varepsilon=0\}}\,\mathrm dB_u^0,
\end{aligned}
\]
where the first integrand is defined to be zero when $Y_u^\varepsilon=0$.

The formula for the quadratic variation of the total martingale gives
\[
 \int_0^t
 \frac{\mathbf1_{\{Y_u^\varepsilon>0\}}}
 {\sigma^2(Y_u^\varepsilon)^p}\,
 \mathrm d\langle M^\Sigma\rangle_u
 =
 \int_0^t\mathbf1_{\{Y_u^\varepsilon>0\}}\,
 \mathrm du\le t.
\]
so the first stochastic integral is well defined. Since $M^\Sigma$ and
$B^0$ are orthogonal, the two stochastic integrals have zero quadratic
covariation. Thus
\[
\begin{aligned}
 \langle W^r\rangle_t
 =\int_0^t\mathbf1_{\{Y_u^\varepsilon>0\}}\,\mathrm du
   +\int_0^t\mathbf1_{\{Y_u^\varepsilon=0\}}\,\mathrm du =t.
\end{aligned}
\]
L\'evy's characterization shows that $W^r$ is a standard one-dimensional
Brownian motion in the enlarged clan filtration.

Moreover,
\[
 \left\langle
 \int_0^\cdot\mathbf1_{\{Y_u^\varepsilon=0\}}\,
 \mathrm dM_u^\Sigma
 \right\rangle_t
 =
 \sigma^2\int_0^t
 \mathbf1_{\{Y_u^\varepsilon=0\}}(Y_u^\varepsilon)^p\,
 \mathrm du=0.
\]
Hence
\[
 \int_0^t\mathbf1_{\{Y_u^\varepsilon=0\}}\,
 \mathrm dM_u^\Sigma=0.
\]
By the definition of $W^r$ and associativity of stochastic integration,
\[
\begin{aligned}
 \sigma\int_0^t(Y_u^\varepsilon)^{p/2}\,\mathrm dW_u^r
 &=\int_0^t\mathbf1_{\{Y_u^\varepsilon>0\}}\,
             \mathrm dM_u^\Sigma\\
 &=M_t^\Sigma,
\end{aligned}
\]
which proves \eqref{cl:aggregate-martingale}.

Summing the clan equations \eqref{cl:vector-equation} yields
\[
\begin{aligned}
 Y_t^\varepsilon
 ={}&\int_0^tK(t-u)
       \sum_{i=1}^nq_i^\varepsilon(u)\,\mathrm du+\beta\int_0^tK(t-u)Y_u^\varepsilon\,\mathrm du
   +\int_0^tK(t-u)\,\mathrm dM_u^\Sigma.
\end{aligned}
\]
The definition of $H^\varepsilon$ and
\eqref{cl:aggregate-martingale} now give
\eqref{cl:aggregate-equation}.
\end{proof}

Denote the enlarged clan probability space by
\[
 (\Omega^r,\mathcal F^r,(\mathcal F_t^r),\mathbb P^r).
\]
The superscript $r$ in $W^r$ indicates the reference probability space
used for the clan construction, which depends on $\varepsilon$ and the
birth-time cutoff. We also write $M^\varepsilon$ for $M^\Sigma$ below.

By \eqref{cl:aggregate-equation}, the aggregate process $Y^\varepsilon$
has the same linear drift and diffusion coefficient as the original equation;
only the deterministic input is approximated. Lemma~\ref{cl:forcing} gives
uniform boundedness and convergence of $H^\varepsilon$. To control the
aggregate process as $\varepsilon\downarrow0$ and the number of clans
increases, we need moment and increment estimates independent of that number.

Since the aggregate process satisfies a scalar Volterra equation, these
estimates can be obtained directly from that equation without estimating
each clan separately. The following scalar estimate allows a general
deterministic input. It applies both to the given exact solution $X$ and
to $Y^\varepsilon$, and will be used in the exit probability estimates and
the joint tightness argument.

\begin{lemma}[Moment and increment estimates for scalar weak solutions]
\label{cl:uniform-moments}
Let $0<p<2$, and let $H$ be a bounded deterministic input on a finite
observation interval $[0,T_0]$. Suppose that a nonnegative continuous adapted
process $Z$ satisfies
\begin{equation}\label{cl:scalar-moment-equation}
\begin{aligned}
 Z_t
 &=H(t)+\beta\int_0^tK(t-r)Z_r\,\mathrm dr
       +\int_0^tK(t-r)\,\mathrm dM_r,\\
 \mathrm d\langle M\rangle_t
 &=\sigma^2Z_t^p\,\mathrm dt,\qquad M_0=0,
\end{aligned}
\end{equation}
where $M$ is a continuous local martingale.

Set $U=Z-H$. For every $2\le m<\infty$, there is a constant
$C_{m,T_0}>0$, depending only on $a,p,\beta,\sigma,T_0,m$ and
$\|H\|_\infty$, such that
\begin{align}
 \sup_{0\le t\le T_0}\mathbb E Z_t^m
 +\mathbb E\sup_{0\le t\le T_0}|M_t|^m
 &\le C_{m,T_0},
 \label{cl:point-moments}\\
 \mathbb E|U_t-U_u|^m
 &\le C_{m,T_0}|t-u|^{m(a-1/2)},
 \label{cl:random-increments}\\
 \mathbb E|M_t-M_u|^m
 &\le C_{m,T_0}|t-u|^{m/2},
 \label{cl:martingale-increments}
\end{align}
for $0\le u<t\le T_0$. Both $U$ and the stochastic convolution admit
continuous versions.

Moreover, for every $1\le v<\infty$,
\begin{equation}\label{cl:state-moments}
 \mathbb E\sup_{0\le t\le T_0}Z_t^v
 \le C_{v,T_0}.
\end{equation}

These estimates hold uniformly for $Y^\varepsilon$, with constants
independent of $\varepsilon\in(0,1]$, the number of clans, and the
birth-time cutoff. They also apply to the given exact solution $X$.
\end{lemma}

\begin{proof}
To estimate the state moments, take $R>1+Z_0$ and define
\[
 \tau_R^Z=\inf\{t\in[0,T_0]:Z_t\ge R\},
 \qquad \inf\varnothing=\infty,
\]
and
\[
 f_R(t)=\mathbb E\big[
 \mathbf1_{\{t\le\tau_R^Z\}}Z_t^m\big].
\]
Multiply the integrands in both convolutions of
\eqref{cl:scalar-moment-equation} by $\mathbf1_{\{r\le\tau_R^Z\}}$, and set
\[
\begin{aligned}
 Q_t^R
 ={}&H(t)+\beta\int_0^tK(t-r)
       \mathbf1_{\{r\le\tau_R^Z\}}Z_r\,\mathrm dr\\
 &+\int_0^tK(t-r)
       \mathbf1_{\{r\le\tau_R^Z\}}\,\mathrm dM_r.
\end{aligned}
\]
For each fixed observation time $t$, locality of stochastic integration
gives $Q_t^R=Z_t$ on $\{t\le\tau_R^Z\}$. Consequently,
\[
 f_R(t)\le\mathbb E|Q_t^R|^m.
\]

Weighted Jensen gives the drift estimate
\[
\begin{aligned}
 &\mathbb E\left|
 \int_0^tK(t-r)
 \mathbf1_{\{r\le\tau_R^Z\}}Z_r\,\mathrm dr
 \right|^m \quad\le
 \left(\int_0^tK(r)\,\mathrm dr\right)^{m-1}
 \int_0^tK(t-r)f_R(r)\,\mathrm dr.
\end{aligned}
\]
For the stochastic convolution, the Burkholder--Davis--Gundy inequality
and weighted Jensen give
\[
\begin{aligned}
 &\mathbb E\left|
 \int_0^tK(t-r)
 \mathbf1_{\{r\le\tau_R^Z\}}\,\mathrm dM_r
 \right|^m\\
 &\quad\le C_m
 \mathbb E\left(
 \int_0^tK(t-r)^2
 \mathbf1_{\{r\le\tau_R^Z\}}Z_r^p\,\mathrm dr
 \right)^{m/2}\\
 &\quad\le C_m
 \left(\int_0^tK(r)^2\,\mathrm dr\right)^{m/2-1}
 \int_0^tK(t-r)^2
 \mathbb E\big[
 \mathbf1_{\{r\le\tau_R^Z\}}Z_r^{mp/2}
 \big]\,\mathrm dr.
\end{aligned}
\]
The stopped quadratic variation density is bounded and
$K\in L^2(0,T_0)$, so these martingale integrals and moment estimates are well defined.

Since $p<2$, for every $x\ge0$,
\[
 x^{mp/2}\le1+x^m.
\]
Since $K(t)=t^{a-1}/\Gamma(a)$, on the finite interval $(0,T_0]$ we also have
\[
 K(r)\le C_{T_0}K(r)^2.
\]
Combining these estimates with boundedness of $H$ yields
\begin{equation}\label{cl:localized-volterra-moment}
 f_R(t)\le C_{m,T_0}
 \left(
 1+\int_0^t(t-r)^{2a-2}f_R(r)\,\mathrm dr
 \right),
\end{equation}
with $C_{m,T_0}$ independent of $R$.

The integral kernel is integrable near zero because $a>1/2$.
Set $\zeta=2a-1>0$. Using the convolution identity
\[
 (t^{\zeta-1})^{*j}(t)
 =\frac{\Gamma(\zeta)^j}{\Gamma(j\zeta)}
 t^{j\zeta-1},
\]
we iterate \eqref{cl:localized-volterra-moment}. Writing $C=C_{m,T_0}$,
after $j$ iterations we obtain
\[
\begin{aligned}
 f_R(t)
 \le{}&
 C\sum_{k=0}^{j-1}
 \frac{(C\Gamma(\zeta))^k t^{k\zeta}}
      {\Gamma(k\zeta+1)}+
 R^m\frac{(C\Gamma(\zeta))^j t^{j\zeta}}
           {\Gamma(j\zeta+1)},
\end{aligned}
\]
where we used $f_R(t)\le R^m$. For each fixed $R$, the last term tends to
zero as $j\to\infty$, and the Mittag--Leffler series converges. Thus
\[
 \sup_{0\le t\le T_0}f_R(t)\le C_{m,T_0},
\]
with a constant independent of $R$.

Continuity of $Z$ implies that its paths are almost surely bounded on
finite time intervals, so $\tau_R^Z\uparrow\infty$. Letting $R\to\infty$
and applying monotone convergence gives
\[
 \sup_{0\le t\le T_0}\mathbb E Z_t^m
 \le C_{m,T_0}.
\]
This proves the state moment estimate in \eqref{cl:point-moments}.

The pointwise moment estimates also control the driving martingale. Indeed,
\[
 \mathbb E\langle M\rangle_{T_0}
 =\sigma^2\int_0^{T_0}\mathbb E Z_r^p\,\mathrm dr
 <\infty.
\]
Hence $M$ is square integrable on finite intervals. Applying the
Burkholder--Davis--Gundy inequality again, together with $p<2$ and weighted
Jensen, yields
\[
\begin{aligned}
 \mathbb E\sup_{0\le t\le T_0}|M_t|^m
 \le C_m\mathbb E\langle M\rangle_{T_0}^{m/2}
 \le C_m\mathbb E
 \left(\sigma^2\int_0^{T_0}Z_r^p\,\mathrm dr
 \right)^{m/2}
 \le C_{m,T_0}.
\end{aligned}
\]
This completes the proof of \eqref{cl:point-moments}.
Applying the same estimates on $[u,t]$, we obtain
\[
\begin{aligned}
 \mathbb E|M_t-M_u|^m
 &\le C_m\mathbb E
 \left(\sigma^2\int_u^tZ_r^p\,\mathrm dr\right)^{m/2}\\
 &\le C_m(t-u)^{m/2-1}
        \int_u^t\mathbb E Z_r^{mp/2}\,\mathrm dr\\
 &\le C_{m,T_0}|t-u|^{m/2},
\end{aligned}
\]
which proves \eqref{cl:martingale-increments}.

To estimate increments of $U=Z-H$, use \eqref{cl:scalar-moment-equation}
to split $U_t-U_u$ into a translation difference of the past kernel and
integrals over the new time interval:
\[
\begin{aligned}
 U_t-U_u
 ={}&
 \beta\int_0^u
 \big(K(t-r)-K(u-r)\big)Z_r\,\mathrm dr
 +\beta\int_u^tK(t-r)Z_r\,\mathrm dr\\
 &+\int_0^u
 \big(K(t-r)-K(u-r)\big)\,\mathrm dM_r
 +\int_u^tK(t-r)\,\mathrm dM_r.
\end{aligned}
\]
For brevity, define
\[
 k_{u,t}(r)=
 \begin{cases}
 K(t-r)-K(u-r),&0\le r<u,\\
 K(t-r),&u\le r<t,\\
 0,&r\ge t.
 \end{cases}
\]
Then
\[
 U_t-U_u
 =\beta\int_0^t k_{u,t}(r)Z_r\,\mathrm dr
  +\int_0^t k_{u,t}(r)\,\mathrm dM_r.
\]

For the drift term, Minkowski's inequality, the pointwise moment bound,
and Cauchy--Schwarz give
\[
\begin{aligned}
 \left\|
 \int_0^t k_{u,t}(r)Z_r\,\mathrm dr
 \right\|_{L^m}
 &\le\int_0^t|k_{u,t}(r)|
             \|Z_r\|_{L^m}\,\mathrm dr\\
 &\le C_{m,T_0}
 \left(\int_0^t|k_{u,t}(r)|^2\,\mathrm dr\right)^{1/2}.
\end{aligned}
\]
For the martingale term, the Burkholder--Davis--Gundy inequality, weighted
Jensen, and the pointwise moment bound give
\[
\begin{aligned}
 &\mathbb E\left|
 \int_0^t k_{u,t}(r)\,\mathrm dM_r
 \right|^m\\
 &\quad\le C_m
 \left(\int_0^t|k_{u,t}(r)|^2\,\mathrm dr
 \right)^{m/2-1}
 \int_0^t|k_{u,t}(r)|^2
          \mathbb E Z_r^{mp/2}\,\mathrm dr\\
 &\quad\le C_{m,T_0}
 \left(\int_0^t|k_{u,t}(r)|^2\,\mathrm dr
 \right)^{m/2}.
\end{aligned}
\]
Therefore,
\[
\begin{aligned}
 \|U_t-U_u\|_{L^m}
 &\le C_{m,T_0}
 \left(\int_0^t|k_{u,t}(r)|^2\,\mathrm dr\right)^{1/2}\\
 &=C_{m,T_0}
 \left(
 \int_0^u|K(t-r)-K(u-r)|^2\,\mathrm dr
 +\int_u^tK(t-r)^2\,\mathrm dr
 \right)^{1/2}.
\end{aligned}
\]
The squared-kernel increment estimate \eqref{cl:kernel-increments} in
Proposition~\ref{cl:kernel-properties} yields
\[
 \|U_t-U_u\|_{L^m}
 \le C_{m,T_0}|t-u|^{a-1/2}.
\]
Taking the $m$th power proves \eqref{cl:random-increments}.
Since $a>1/2$, choose $m$ sufficiently large that $m(a-1/2)>1$.
Kolmogorov's continuity theorem gives a continuous version of $U$.
The deterministic drift convolution has continuous paths, so the stochastic
convolution also admits a continuous version.

We now use the increment estimates to bound moments of the time supremum.
For a given $v\ge1$, choose
\[
 m>\max\left\{
 v,\,2,\,\frac{1}{a-1/2}
 \right\}.
\]
Consider the dyadic grids on $[0,T_0]$ given by
\[
 t_{j,k}=\frac{kT_0}{2^j},
 \qquad 0\le k\le2^j,
\]
and let the largest adjacent increment at level $j$ be
\[
 D_j=\max_{1\le k\le2^j}
 |U_{t_{j,k}}-U_{t_{j,k-1}}|.
\]
By \eqref{cl:random-increments},
\[
\begin{aligned}
 \mathbb E D_j^m
 &\le\sum_{k=1}^{2^j}
 \mathbb E|U_{t_{j,k}}-U_{t_{j,k-1}}|^m
\le C_{m,T_0}2^j
 \left(\frac{T_0}{2^j}\right)^{m(a-1/2)}.
\end{aligned}
\]
Hence
\[
 \|D_j\|_{L^m}
 \le C_{m,T_0}T_0^{a-1/2}
 2^{-j(a-1/2-1/m)}.
\]
Using continuity and $U_0=0$, approximate any time successively along
the dyadic grids to obtain
\[
 \sup_{0\le t\le T_0}|U_t|
 \le\sum_{j=0}^\infty D_j.
\]
It follows that
\[
\begin{aligned}
 \left\|\sup_{0\le t\le T_0}|U_t|\right\|_{L^m}
 &\le\sum_{j=0}^\infty\|D_j\|_{L^m}
 \le C_{m,T_0}T_0^{a-1/2}
 \sum_{j=0}^\infty
 2^{-j(a-1/2-1/m)}
 <\infty.
\end{aligned}
\]
The series converges because $m(a-1/2)>1$.

Since $H$ is bounded and $Z$ is continuous, evaluating $Z=H+U$ on a
countable dense set of times and using the continuous version of $U$ gives
\[
 \sup_{0\le t\le T_0}Z_t
 \le\|H\|_\infty+\sup_{0\le t\le T_0}|U_t|
 \qquad\text{a.s.}
\]
As $v\le m$, this yields
\[
 \mathbb E\sup_{0\le t\le T_0}Z_t^v
 \le C_{v,T_0},
\]
which is \eqref{cl:state-moments}.

For the aggregate process $Y^\varepsilon$, Lemma~\ref{cl:forcing} gives
\[
 \sup_{0<\varepsilon\le1}
 \sup_{0\le t\le T_0}H^\varepsilon(t)<\infty,
\]
with a bound independent of the birth-time cutoff. The constants in the
moment and increment estimates can therefore be chosen independently of
$\varepsilon$, the number of clans, and the birth-time cutoff.

For the given exact solution $X$, the deterministic input is
\[
 H(t)=x_0+\frac{bt^a}{\Gamma(a+1)},
\]
which is bounded on finite time intervals. The estimates therefore apply
to $X$ as well.
\end{proof}

We have now constructed the clan system, the aggregate process
$Y^\varepsilon$, and its Brownian driver $W^r$ on the reference probability
space, together with moment and increment bounds independent of the
approximation parameter. We next use the joint conditional distribution of
the entire clan system given the aggregate Brownian path to adjoin it to
the space carrying $(X,W)$, so that $Y^\varepsilon$ and $X$ share a
Brownian driver.

\subsection{Transporting clans by conditional probability kernels}
\label{co:transport-subsection}

The preceding subsection constructs the clan system and its aggregate
Brownian motion $W^r$ on the reference space
$(\Omega^r,\mathcal F^r,(\mathcal F_t^r),\Pp^r)$.
By \eqref{cl:aggregate-equation}, $Y^\varepsilon$ and the given exact
solution $X$ have drift and diffusion coefficients of the same form.
They currently live on different probability spaces and are driven by
$W^r$ and $W$, respectively. To compare their evolution under a common
noise, we use equality of the laws of $W^r$ and $W$ to transport the
entire clan system to the space carrying $(X,W)$ by a conditional probability kernel.

Collect the clan system and its associated noises on the reference space into
\[
 C^\varepsilon
 =\bigl(Z^{1,\varepsilon},\ldots,Z^{n,\varepsilon},
         M^1,\ldots,M^n,B^0\bigr),
\]
where $B^0$ is the auxiliary Brownian motion used in
Lemma~\ref{cl:aggregate-driver} to construct the aggregate driver.
In formulas for the finite clan system, we continue to abbreviate
$Z^i=Z^{i,\varepsilon}$.

Regard $C^\varepsilon$ as a random variable taking values in
\[
 E_C
 =C([0,\infty);[0,\infty)^n)
 \times C_0([0,\infty);\mathbb R^{n+1})
\]
where $C_0$ denotes the space of continuous paths starting from zero.
An element records the state paths and driving martingale paths of all
clans, together with the auxiliary Brownian path. With the topology of
locally uniform convergence in each component, $E_C$ is a Polish space.

Similarly, write the path space of a one-dimensional Brownian motion as
\[
 E_W=C_0([0,\infty);\mathbb R),
\]
and let $\mathcal W$ denote Wiener measure on this space.
Since $W^r$ is a standard Brownian motion,
\[
 \Law_{\Pp^r}(W^r)=\mathcal W.
\]
Existence of regular conditional distributions on Polish spaces gives a
probability kernel $\kappa^\varepsilon(w;\mathrm dc)$ from $E_W$ to $E_C$ such that
\begin{equation}\label{co:conditional-kernel}
\begin{aligned}
 \Law_{\Pp^r}(W^r,C^\varepsilon)
       (\mathrm dw,\mathrm dc)
 &=\mathcal W(\mathrm dw)
       \kappa^\varepsilon(w;\mathrm dc),\\
 \kappa^\varepsilon(w;\mathrm dc)
 &=\Pp^r(C^\varepsilon\in\mathrm dc\mid W^r=w),
 \qquad \mathcal W\text{-a.e. }w.
\end{aligned}
\end{equation}
For each $w\in E_W$, $\kappa^\varepsilon(w;\cdot)$ is a probability
measure on $E_C$, and for each Borel set $D\subset E_C$, the map
$w\mapsto\kappa^\varepsilon(w;D)$ is measurable.

The kernel $\kappa^\varepsilon(w;\mathrm dc)$ is the joint conditional
law of the entire clan system given that the aggregate Brownian path is
$w$. Since the clans interact through the total state, this joint law
contains both the dependence among the clans and their dependence on the
aggregate Brownian motion. We therefore transport $C^\varepsilon$ as a
whole, preserving its joint law with the aggregate driver.

Return to the space carrying the given exact solution $(X,W)$,
$(\Omega,\mathcal F,(\mathcal F_t),\Pp)$.
Since $W$ and $W^r$ have the same Wiener law, we may substitute the
original Brownian path $W(\omega)$ into $\kappa^\varepsilon$ and define
\begin{equation}\label{co:extended-space}
\begin{aligned}
 \overline\Omega^{\,\varepsilon}
 &=\Omega\times E_C,\\
 \overline{\mathcal F}^{\,\varepsilon}
 &=\mathcal F\otimes\mathcal B(E_C),\\
 \overline\Pp^{\,\varepsilon}
       (\mathrm d\omega,\mathrm dc)
 &=\Pp(\mathrm d\omega)
       \kappa^\varepsilon(W(\omega);\mathrm dc).
\end{aligned}
\end{equation}
On this extended space, the original coordinate gives the exact solution
and its Brownian driver, while the new coordinate gives the transported clan system:
\[
 \overline X(\omega,c)=X(\omega),\qquad
 \overline W(\omega,c)=W(\omega),\qquad
 \overline C^{\,\varepsilon}(\omega,c)=c.
\]
More explicitly, given an original outcome with Brownian path $W(\omega)$,
the new coordinate $c$ is distributed according to
$\kappa^\varepsilon(W(\omega);\mathrm dc)$, the conditional law on the
reference space for that Brownian path. Thus the clan system retains the
randomness described by its joint conditional distribution even when the
Brownian path is fixed.

We verify that the required joint laws are preserved. Since
$\kappa^\varepsilon(w;\cdot)$ is a probability measure, for every
$F\in\mathcal F$,
\[
\begin{aligned}
 \overline\Pp^{\,\varepsilon}(F\times E_C)
 &=\int_F
   \kappa^\varepsilon(W(\omega);E_C)\,\Pp(\mathrm d\omega)\\
 &=\Pp(F).
\end{aligned}
\]
The marginal on the original space is therefore still $\Pp$. In particular,
\[
 \Law_{\overline\Pp^{\,\varepsilon}}
       (\overline X,\overline W)
 =\Law_{\Pp}(X,W).
\]

For Borel sets $D\subset E_C$ and $G\subset E_W$,
\eqref{co:extended-space} gives
\[
\begin{aligned}
 &\overline\Pp^{\,\varepsilon}
 \bigl(\overline C^{\,\varepsilon}\in D,\,
       \overline W\in G\bigr)\\
 &\quad=
 \int_\Omega
 \mathbf1_{\{W(\omega)\in G\}}
 \kappa^\varepsilon(W(\omega);D)\,\Pp(\mathrm d\omega)\\
 &\quad=
 \int_G\kappa^\varepsilon(w;D)\,\mathcal W(\mathrm dw)\\
 &\quad=
 \Pp^r(C^\varepsilon\in D,W^r\in G),
\end{aligned}
\]
where the second equality uses $\Law_{\Pp}(W)=\mathcal W$ and the
last equality follows from the disintegration
\eqref{co:conditional-kernel}.
Consequently,
\[
 \Law_{\overline\Pp^{\,\varepsilon}}
       (\overline C^{\,\varepsilon},\overline W)
 =\Law_{\Pp^r}(C^\varepsilon,W^r).
\]

The given exact solution and the entire clan system now live on the same
probability space, and their respective joint laws with the Brownian driver
are preserved. In particular, nonnegativity, the properties at birth times,
and the moment and increment estimates for the clan states remain valid.

To use the stochastic integrals and martingale properties of both systems
on this extended space, we must construct a common filtration in which
$\overline W$ remains Brownian and the original continuous martingale
structures are preserved. This is the purpose of the next subsection.

\subsection{Constructing a coupling space with a common noise}
\label{co:section}

The preceding subsection transports the entire clan system to the space
carrying $(X,W)$ by a conditional probability kernel, preserving the joint
law of each system with its Brownian motion. Since the kernel is parametrized
by the entire Brownian path, we must check whether the transported clan
information affects the independent-increment property of $W$.
This determines whether the original martingale properties and stochastic
integral representations remain valid in the common filtration.

In each original probability space, Brownian increments after time $t$
are independent of all information available in the system at time $t$.
Consequently, the conditional law of the system's past given the entire
Brownian path depends only on the Brownian path up to time $t$.
This property yields immersion of each original filtration into the common
filtration and hence preserves its martingale structure.

The following lemma gives a general form of this construction. Because the
original filtration of the given exact solution may contain information
beyond the state and the Brownian motion, we allow one side to have a
general filtration. The construction is closely related to Kurtz's
compatibility framework for weak solutions~\cite{Kurtz}.

\begin{lemma}[Compatible gluing preserving martingale structures]
\label{co:gluing}
Let
$(\Omega_A,\mathcal F^A,(\mathcal F_t^A),\Pp_A)$
be a filtered probability space carrying a standard one-dimensional
$(\mathcal F_t^A)$-Brownian motion $W^A$.

On another probability space, consider a system $(B,W^B)$, where $B$
takes values in a Polish path space $E_B$ and $W^B$ is a standard
one-dimensional Brownian motion with respect to the natural filtration:
\[
 \mathcal F_t^B
 =\sigma(B|_{[0,t]},W^B|_{[0,t]})
\]

Let $Q_B(w;\mathrm db)$ be a regular conditional distribution of $B$
given $W^B=w$. On $\Omega_A\times E_B$, the probability measure
\begin{equation}\label{co:conditional-product}
 \Pp_*(\mathrm d\omega_A,\mathrm db)
 =\Pp_A(\mathrm d\omega_A)
 Q_B(W^A(\omega_A);\mathrm db)
\end{equation}
defines a joint realization preserving the probability law on the
original space $\Omega_A$ and the joint law of $(B,W^B)$, with the same
Brownian motion $W$ used by both systems.

Pull back both filtrations to the product space and set
\[
 \mathcal G_t^0=\mathcal F_t^A\vee\mathcal F_t^B.
\]
For every integrable $\mathcal F_\infty^A$-measurable random variable
$Z_A$ and every integrable $\mathcal F_\infty^B$-measurable random variable
$Z_B$, we then have
\begin{equation}\label{co:immersion}
\begin{aligned}
 \mathbb E_*[Z_A\mid\mathcal G_t^0]
 &=\mathbb E_*[Z_A\mid\mathcal F_t^A],\\
 \mathbb E_*[Z_B\mid\mathcal G_t^0]
 &=\mathbb E_*[Z_B\mid\mathcal F_t^B],
\end{aligned}
\end{equation}
where
$\mathcal F_\infty^J=\bigvee_{t\ge0}\mathcal F_t^J$,
$J=A,B$.

In particular, continuous local martingales from either original filtration
remain continuous local martingales in the common filtration, with their
within-system quadratic covariations unchanged. After the usual augmentation
of $(\mathcal G_t^0)$, $W$ remains Brownian and these local martingale
properties continue to hold.
\end{lemma}

\begin{proof}
Let $\mathcal W$ be Wiener measure. By the definition of a regular
conditional distribution,
\[
 \Law_{\Pp_B}(W^B,B)(\mathrm dw,\mathrm db)
 =\mathcal W(\mathrm dw)Q_B(w;\mathrm db).
\]
Since $\Law_{\Pp_A}(W^A)=\mathcal W$, the measure in
\eqref{co:conditional-product} preserves both original laws.
Write $W$ for the common Brownian path, and denote expectations on the two
original spaces and the product space by $\mathbb E_A$, $\mathbb E_B$,
and $\mathbb E_*$, respectively.

Fix $t\ge0$ and a bounded $\mathcal F_t^B$-measurable random variable
$H_B$. Since $W^B$ is an $(\mathcal F_t^B)$-Brownian motion, the future
increment process
\[
 (W_{t+u}^B-W_t^B)_{u\ge0}
\]
is independent of $\mathcal F_t^B$. In particular, it is independent
of the pair consisting of $H_B$ and
$W^B|_{[0,t]}$.

Let $f$ be a bounded measurable function of the Brownian past and $g$ a
bounded cylinder function of the future increment path. Independence gives
\[
\begin{aligned}
 &\mathbb E_B\left[
 H_B f(W^B|_{[0,t]})
 g((W_{t+u}^B-W_t^B)_{u\ge0})
 \right]\\
 &\quad=
 \mathbb E_B\left[H_Bf(W^B|_{[0,t]})\right]
 \mathbb E_B\left[
 g((W_{t+u}^B-W_t^B)_{u\ge0})
 \right].
\end{aligned}
\]
The entire Brownian path is determined by its past and its future
increments. The definition of conditional expectation and a monotone class
argument therefore yield
\begin{equation}\label{co:causality}
\begin{aligned}
 \mathbb E_B[H_B\mid\sigma(W_r^B:r\ge0)]
 &=\mathbb E_B[H_B\mid\sigma(W_r^B:0\le r\le t)]\\
 &=k_B(W^B|_{[0,t]}),
\end{aligned}
\end{equation}
for a bounded measurable function $k_B$.

Thus, although $Q_B$ is parametrized by the entire Brownian path, the
conditional law of the system $B$ up to time $t$ depends only on the
Brownian path up to that time. Similarly, for every bounded
$\mathcal F_t^A$-measurable random variable $H_A$,
\[
\begin{aligned}
 \mathbb E_A[H_A\mid\sigma(W_r^A:r\ge0)]
 &=\mathbb E_A[H_A\mid\sigma(W_r^A:0\le r\le t)]\\
 &=k_A(W^A|_{[0,t]}),
\end{aligned}
\]
for a bounded measurable function $k_A$.

We use this property to prove immersion for both filtrations. Let $Z_A$
be any integrable $\mathcal F_\infty^A$-measurable random variable.
Integrating the $B$ coordinate in \eqref{co:conditional-product} and using
\eqref{co:causality}, we obtain
\[
\begin{aligned}
 \mathbb E_*[Z_AH_AH_B]
 &=\mathbb E_A[
 Z_AH_Ak_B(W^A|_{[0,t]})]\\
 &=\mathbb E_A\left[
 \mathbb E_A[Z_A\mid\mathcal F_t^A]
 H_Ak_B(W^A|_{[0,t]})
 \right]\\
 &=\mathbb E_*\left[
 \mathbb E_*[Z_A\mid\mathcal F_t^A]H_AH_B
 \right].
\end{aligned}
\]
The second equality uses the $\mathcal F_t^A$-measurability of
$H_Ak_B(W^A|_{[0,t]})$. The third uses the integral representation by
the conditional kernel and preservation of the original marginal law.

Products of the form $H_AH_B$ generate the bounded
$\mathcal G_t^0$-measurable functions. A monotone class argument gives
\[
 \mathbb E_*[Z_A\mid\mathcal G_t^0]
 =\mathbb E_*[Z_A\mid\mathcal F_t^A].
\]

For the other side, take an integrable $\mathcal F_\infty^B$-measurable
random variable $Z_B$. The conditional product construction and the
representation of the conditional expectation of $H_A$ given the entire
Brownian path similarly give
\[
\begin{aligned}
 \mathbb E_*[Z_BH_BH_A]
 &=\mathbb E_B[
 Z_BH_Bk_A(W^B|_{[0,t]})]\\
 &=\mathbb E_B\left[
 \mathbb E_B[Z_B\mid\mathcal F_t^B]
 H_Bk_A(W^B|_{[0,t]})
 \right]\\
 &=\mathbb E_*\left[
 \mathbb E_*[Z_B\mid\mathcal F_t^B]H_BH_A
 \right].
\end{aligned}
\]
Another monotone class argument yields
\[
 \mathbb E_*[Z_B\mid\mathcal G_t^0]
 =\mathbb E_*[Z_B\mid\mathcal F_t^B].
\]
This proves \eqref{co:immersion}.

To see the consequence for martingale structures, let $N$ be a true
$(\mathcal F_t^A)$-martingale. For $0\le t\le s$,
\eqref{co:immersion} gives
\[
\begin{aligned}
 \mathbb E_*[N_s\mid\mathcal G_t^0]
 &=\mathbb E_*[N_s\mid\mathcal F_t^A]\\
 &=N_t.
\end{aligned}
\]
Thus $N$ remains a martingale in $(\mathcal G_t^0)$. For a continuous
local martingale, the original localizing stopping times are still stopping
times in the common filtration, so the local martingale property is also
preserved. The second immersion identity gives the same conclusions for
system $B$.

Let $N^1,N^2$ be continuous local martingales from the same system.
The process
\[
 N_t^1N_t^2-\langle N^1,N^2\rangle_t
\]
is a local martingale in the original filtration and therefore also in the
common filtration. Uniqueness of quadratic covariation for continuous local
martingales implies that the original quadratic covariation is unchanged.

It remains to consider the usual augmentation. Set
\[
 \mathcal G_{t+}^0=\bigcap_{s>t}\mathcal G_s^0.
\]
Let $N$ be a continuous $(\mathcal G_t^0)$-local martingale. By
localization it can be reduced to a true martingale on a finite time
interval. For $t<s$, choose $t_j\downarrow t$ with $t_j<s$.
For a localized martingale $N^\tau$,
\[
 \mathbb E_*[N_{s\wedge\tau}\mid\mathcal G_{t_j}^0]
 =N_{t_j\wedge\tau}.
\]
The reverse martingale convergence theorem and continuity of $N^\tau$
allow us to let $j\to\infty$, obtaining
\[
 \mathbb E_*[N_{s\wedge\tau}\mid\mathcal G_{t+}^0]
 =N_{t\wedge\tau}.
\]
Removing the localization and adjoining null sets shows that the continuous
local martingale property survives the usual augmentation.

In particular, $W$ is a continuous local martingale in the usually
augmented common filtration, starting from zero and satisfying
\[
 \langle W\rangle_t=t
\]
By L\'evy's characterization, $W$ remains a standard Brownian motion.
\end{proof}

Apply Lemma~\ref{co:gluing} to the space constructed in the preceding subsection,
\eqref{co:extended-space}.
Here system $A$ is the original
filtered probability space carrying $(X,W)$, and system $B$ is the
immigrant clan system $C^\varepsilon$ on the reference space, with
conditional probability kernel $\kappa^\varepsilon$.

On the extended space $\overline\Omega^{\,\varepsilon}$, define
\[
 \mathcal G_t^0
 =\mathcal F_t\vee
 \sigma(\overline C^{\,\varepsilon}|_{[0,t]}),
\]
where $\mathcal F_t$ is pulled back through the first coordinate of the
product space. Denote the usual augmentation of $(\mathcal G_t^0)$ by
$(\mathcal G_t)$.

By Lemma~\ref{co:gluing}, $\overline W$ is a $(\mathcal G_t)$-Brownian
motion. Continuous local martingales in the original filtration of the
given exact solution and in the natural filtration of the reference clan
system remain continuous local martingales in the common filtration, with
their within-system quadratic covariations preserved. We henceforth omit
the overbars on the extended coordinates and continue to write $\Pp$ for
the common probability measure.

With the notation of \eqref{an:reference-mass}, the noise martingale of
the given exact solution is
\[
 M_t^X=\sigma\int_0^tX_u^\gamma\,\mathrm dW_u.
\]
By Lemma~\ref{cl:uniform-moments}, $M^X$ and the clan martingales $M^i$
are square integrable on finite time intervals. Immersion ensures that
the original stochastic integral representations remain valid after the
enlargement. Indeed, the original integrals can be approximated by elementary
predictable stochastic integrals, whose expressions are unchanged by the
filtration enlargement. Since the integrators remain continuous local
martingales, the corresponding limits in probability are the stochastic
integrals in the common filtration.

For the subsequent mass comparison, we also need the quadratic covariation
between a clan martingale $M^i$ and the noise martingale $M^X$ of the
given exact solution. Write
\[
 Y_t^\varepsilon=\sum_{i=1}^nZ_t^i,\qquad
 M_t^\Sigma=\sum_{i=1}^nM_t^i.
\]
On the reference space, the construction of $W^r$ in
Lemma~\ref{cl:aggregate-driver} and orthogonality of the clan martingales give
\[
\begin{aligned}
 \mathrm d\langle M^i,W^r\rangle_t
 &=
 \frac{\mathbf1_{\{Y_t^\varepsilon>0\}}}
 {\sigma(Y_t^\varepsilon)^{p/2}}\,
 \mathrm d\langle M^i,M^\Sigma\rangle_t\\
 &=
 \frac{\mathbf1_{\{Y_t^\varepsilon>0\}}}
 {\sigma(Y_t^\varepsilon)^{p/2}}\,
 \mathrm d\langle M^i\rangle_t,
\end{aligned}
\]
where the quotient is defined to be zero when $Y_t^\varepsilon=0$.
Here we used orthogonality of $B^0$ to the clan martingales.

Transport preserves the joint law of $(C^\varepsilon,W^r)$ as that of
$(C^\varepsilon,W)$. Since quadratic covariation is determined by limits
in probability of sums of products of path increments, this relation is
preserved in the common filtration. Using
\eqref{cl:diagonal-coefficients}, when $Y_t^\varepsilon>0$ we obtain
\begin{equation}\label{co:cross-brackets}
\begin{aligned}
 \mathrm d\langle M^i,W\rangle_t
 &=
 \frac{\sigma^2(Y_t^\varepsilon)^{p-1}Z_t^i}
 {\sigma(Y_t^\varepsilon)^{p/2}}\,\mathrm dt\\
 &=\sigma(Y_t^\varepsilon)^{p/2-1}Z_t^i\,\mathrm dt,\\
 \mathrm d\langle M^i,M^X\rangle_t
 &=\sigma X_t^\gamma\,\mathrm d\langle M^i,W\rangle_t\\
 &=\sigma^2X_t^\gamma
 (Y_t^\varepsilon)^{p/2-1}Z_t^i\,\mathrm dt.
\end{aligned}
\end{equation}
Both right-hand sides are defined to be zero when $Y_t^\varepsilon=0$.
Since $0\le Z_t^i\le Y_t^\varepsilon$,
\[
 0\le (Y_t^\varepsilon)^{p/2-1}Z_t^i
 \le (Y_t^\varepsilon)^{p/2},
\]
so these quadratic covariation densities extend continuously to zero total state.

The identities \eqref{co:cross-brackets} describe the dependence between
the noise of a single clan and that of the given exact solution under the
common driver. Summing the first identity over $i$ gives
\[
\begin{aligned}
 \mathrm d\langle M^\Sigma,W\rangle_t
 &=\sum_{i=1}^n\mathrm d\langle M^i,W\rangle_t\\
 &=\sigma(Y_t^\varepsilon)^{p/2}\,\mathrm dt.
\end{aligned}
\]
Orthogonality of the clan martingales also yields
\[
 \mathrm d\langle M^\Sigma\rangle_t
 =\sigma^2(Y_t^\varepsilon)^p\,\mathrm dt.
\]

We can now verify directly in the common filtration the representation of
$M^\Sigma$ as a stochastic integral against $W$. Set
\[
 D_t^\varepsilon
 =M_t^\Sigma
 -\sigma\int_0^t(Y_u^\varepsilon)^\gamma\,\mathrm dW_u.
\]
Then $D^\varepsilon$ is a continuous local martingale starting from zero.
Since $p=2\gamma$, the preceding covariation identities give
\begin{equation}\label{co:zero-noise-defect}
\begin{aligned}
 \langle D^\varepsilon\rangle_t
 ={}&\langle M^\Sigma\rangle_t
 +\sigma^2\int_0^t(Y_u^\varepsilon)^{2\gamma}\,\mathrm du\\
 &-2\sigma\int_0^t(Y_u^\varepsilon)^\gamma
             \,\mathrm d\langle M^\Sigma,W\rangle_u\\
 ={}&\sigma^2\int_0^t(Y_u^\varepsilon)^p\,\mathrm du
 +\sigma^2\int_0^t(Y_u^\varepsilon)^{2\gamma}\,\mathrm du\\
 &-2\sigma^2\int_0^t
       (Y_u^\varepsilon)^{\gamma+p/2}\,\mathrm du\\
 ={}&0.
\end{aligned}
\end{equation}
Thus $D^\varepsilon\equiv0$, that is,
\[
 M_t^\Sigma
 =\sigma\int_0^t(Y_u^\varepsilon)^\gamma\,\mathrm dW_u.
\]
The transported aggregate process therefore uses the Brownian driver of
the given exact solution. These quadratic variation and covariation
identities will also be used in the joint limit argument of Section~\ref{li:section}.

To substitute this representation into the aggregate state equation, we
must also verify preservation of the stochastic convolution with the singular
kernel $K$. For fixed $t>0$ and $0<\delta<t$, the truncated convolution
\[
 \int_0^{t-\delta}K(t-r)\,\mathrm dM_r^\Sigma
\]
can be approximated by elementary sums of path increments. Because the
joint law of the relevant coordinates is preserved by transport, the
truncated stochastic integral identity remains valid in the common
filtration. Moreover, It\^o's isometry and Lemma~\ref{cl:uniform-moments} give
\[
\begin{aligned}
 \mathbb E\left|
 \int_{t-\delta}^tK(t-r)\,\mathrm dM_r^\Sigma
 \right|^2
 &=\sigma^2\int_{t-\delta}^tK(t-r)^2
       \mathbb E(Y_r^\varepsilon)^p\,\mathrm dr\\
 &\le C\int_0^\delta K(r)^2\,\mathrm dr\\
 &\le C\delta^{2a-1}.
\end{aligned}
\]
Since $a>1/2$, the right-hand side tends to zero as $\delta\downarrow0$.
The truncated convolutions therefore converge to the full stochastic
convolution, preserving the stochastic integral identity in the aggregate
state equation. The same argument applies to the noise martingale $M^X$
of the given exact solution. Using continuous versions of the convolutions,
these identities hold almost surely simultaneously at all times.

We have thus obtained a common filtered probability space satisfying the
usual conditions on which the given exact solution $X$ and the immigration
approximation $Y^\varepsilon$ satisfy
\begin{equation}\label{co:common-system}
\begin{aligned}
 X_t
 ={}&x_0+\int_0^tK(t-r)(b+\beta X_r)\,\mathrm dr\\
 &+\sigma\int_0^tK(t-r)X_r^\gamma\,\mathrm dW_r,\\
 Y_t^\varepsilon
 ={}&H^\varepsilon(t)
 +\beta\int_0^tK(t-r)Y_r^\varepsilon\,\mathrm dr\\
 &+\sigma\int_0^tK(t-r)
       (Y_r^\varepsilon)^\gamma\,\mathrm dW_r.
\end{aligned}
\end{equation}

This completes the weak coupling construction with a common noise.
The joint law of $(X,W)$ is unchanged, and the clan system retains
nonnegativity, its properties at birth times, the orthogonality of its
martingales, and all the moment estimates established above.

\begin{figure}[!htbp]
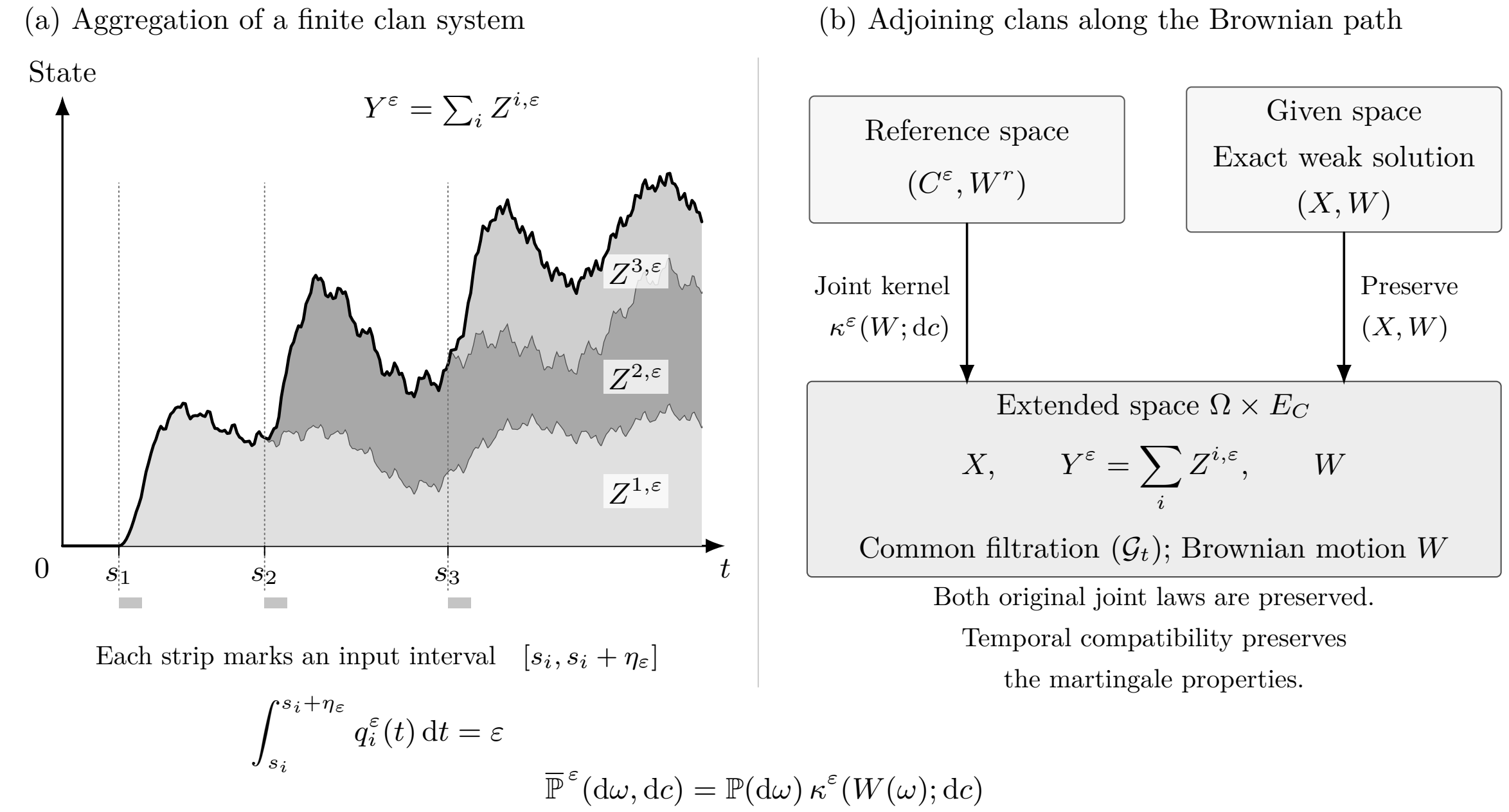

\centering
\begingroup
\linespread{1}\selectfont
\resizebox{\linewidth}{!}{%

}%
\endgroup
\caption{Aggregation and weak coupling of a finite immigrant clan system.
In the left panel, the layer thicknesses represent the clan states
$Z^{i,\varepsilon}$ and the upper boundary is $Y^\varepsilon$.
The strips below the time axis indicate immigration pulses of total mass
$\varepsilon$. The right panel shows the attachment of the clan system by
a joint conditional kernel and the preservation of martingale structures
in the common filtration through temporal compatibility.
The curves are schematic illustrations of the construction.}
\label{fig:weak-coupling}
\end{figure}

Figure~\ref{fig:weak-coupling} summarizes the construction.
The clan states sum to $Y^\varepsilon$, while the given exact solution
$X$ is coupled to the clan system through the common Brownian motion.
The kernel acts on the joint distribution of the entire clan system,
preserving both the dependence among clans and their relation to the aggregate noise.

\FloatBarrier

The next task is to use the clan decomposition of the immigration
approximation to establish mass separation between $X$ and $Y^\varepsilon$
under the common noise. Section~\ref{sec:history} studies the restarted
mass of the given exact solution after a clan birth and the contribution
of its past. Section~\ref{cl:mass-estimate-section} gives lower bounds for
single-clan mass under size biasing. Combining these estimates,
Section~\ref{co:separation-section} proves pathwise separation that persists
as $\varepsilon\downarrow0$. Section~\ref{li:section} then takes a joint
limit to construct a second exact solution driven by the same Brownian
motion as the given exact solution.

\section{Restarted mass and history control for the given solution}
\label{sec:history}\label{an:history-section}

Section~\ref{sec:construction-coupling} constructed the given exact solution $X$ and the immigration approximation $Y^\varepsilon$ under a common noise.
To compare the mass of a newborn immigrant clan with that of the given exact solution,
we measure the resolvent mass of $X$ from the birth time of each clan.

Because the Volterra equation has memory, the state trajectory before birth continues to affect the subsequent evolution of mass.
In this section, we derive a semimartingale representation of the restarted mass and identify the contribution of the past trajectory to its drift.
We then construct events on which this history contribution is uniformly bounded throughout the birth window,
with a positive probability bound independent of the birth time.
These history events depend only on the information about the given exact solution available before birth,
and will be used in the subsequent size biasing and single-clan mass comparison.

\subsection{Restarted mass at a birth time}

The mass of an immigrant clan born at time $s$ accumulates from time $s$ onward.
To compare the mass of this clan with that of the given exact solution over the same time interval,
we move the lower limit in the resolvent-mass integral of $X$ from zero to $s$,
and write $h$ for the time elapsed since $s$.

The resulting mass process starts from zero.
The memory in the original equation means that its finite-variation part contains,
in addition to the original deterministic input, a contribution from the trajectory of $X$ on $[0,s]$.
The following lemma gives an explicit expression for the restarted mass
and quantifies the relation between the history contribution and the resulting drift.

\begin{lemma}[Restarted mass of the given exact solution]
\label{an:restart}
Suppose that $X$ satisfies \eqref{an:reference-equation}.
Fix $s\in(0,T_*)$ and define
\begin{equation}\label{an:restart-mass}
 V_s(h)=\int_0^hL_\beta(h-r)X_{s+r}\,\mathrm dr,
 \qquad 0\le h\le T_*-s.
\end{equation}
We call $V_s(h)$ the restarted mass of the given exact solution $X$ at time $s$.

Then $V_s$ is a continuous nonnegative semimartingale starting from zero with respect to the shifted filtration $(\mathcal G_{s+h})_{h\ge0}$, and
\begin{equation}\label{an:restart-integral}
 V_s(h)=\int_0^hj_s(u)\,\mathrm du+M^X_{s+h}-M^X_s,
\end{equation}
where, for every $h>0$,
\begin{equation}\label{an:restart-flux}
 j_s(h)=x_0L(s+h)+b+
 \frac{a}{\Gamma(1-a)}
 \int_0^s(s+h-r)^{-1-a}X_r\,\mathrm dr.
\end{equation}
For each $h>0$, $j_s(h)$ is a nonnegative $\mathcal G_s$-measurable random variable, and almost surely
\[
 \int_0^h j_s(u)\,\mathrm du<\infty,
 \qquad 0\le h\le T_*-s.
\]

Define the history functional
\begin{equation}\label{an:history-functional}
 J_s=\int_0^s(s-r)^{-1-a}X_r\,\mathrm dr.
\end{equation}
Then $J_s$ is a $\mathcal G_s$-measurable random variable with values in $[0,\infty]$.
For every constant $R_0>0$, on the event $\{J_s\le R_0\}$ we have
\begin{equation}\label{an:restart-flux-bound}
 0\le j_s(h)\le x_0L(s)+b+\frac{aR_0}{\Gamma(1-a)},
 \qquad 0<h\le T_*-s.
\end{equation}
\end{lemma}

\begin{proof}
To identify the effect of the trajectory before birth on the restarted mass, write
\[
 \mathcal R_s(h)=\int_0^sL_\beta(s+h-r)X_r\,\mathrm dr.
\]
By the resolvent-mass identity \eqref{an:reference-mass}, splitting the convolution at time $s+h$ at $s$ gives
\[
\begin{aligned}
 A(s+h)+M^X_{s+h}
 &=\int_0^sL_\beta(s+h-r)X_r\,\mathrm dr
   +\int_s^{s+h}L_\beta(s+h-r)X_r\,\mathrm dr\\
 &=\mathcal R_s(h)+V_s(h).
\end{aligned}
\]
At time $s$, the same identity gives
\[
 A(s)+M^X_s=\mathcal R_s(0).
\]
Subtracting these two identities yields
\begin{equation}\label{an:restart-retained-history}
 V_s(h)=A(s+h)-A(s)+M^X_{s+h}-M^X_s
       +\mathcal R_s(0)-\mathcal R_s(h).
\end{equation}

Here $\mathcal R_s(0)-\mathcal R_s(h)$ describes the contribution of the trajectory before time $s$ to the restarted mass.
By the definition $L_\beta=L-\beta$ of the modified resolvent kernel,
the constant term $-\beta$ cancels in the difference of the two history terms, so that
\[
 \mathcal R_s(0)-\mathcal R_s(h)
 =\int_0^s\bigl(L(s-r)-L(s+h-r)\bigr)X_r\,\mathrm dr.
\]
Using the explicit formula $L(t)=t^{-a}/\Gamma(1-a)$, we obtain, for every $0\le r<s$,
\[
 L(s-r)-L(s+h-r)
 =\frac{a}{\Gamma(1-a)}
 \int_0^h(s+u-r)^{-1-a}\,\mathrm du.
\]
Since $X$ is nonnegative, Tonelli's theorem allows us to interchange the integrals and obtain
\begin{equation}\label{an:history-integrated-flux}
 \mathcal R_s(0)-\mathcal R_s(h)
 =\frac{a}{\Gamma(1-a)}
 \int_0^h\int_0^s(s+u-r)^{-1-a}X_r\,\mathrm dr\,\mathrm du.
\end{equation}
The left-hand side is finite because $L$ is locally integrable and $X$ is continuous and bounded on $[0,s]$.
Thus, although the history contribution may be singular as $u\downarrow0$, its integral with respect to the time variable $u$ is finite.

Using also the expression for the deterministic cumulative input,
\[
 A(s+h)-A(s)=\int_0^h\bigl(x_0L(s+u)+b\bigr)\,\mathrm du,
\]
and substituting \eqref{an:history-integrated-flux} into \eqref{an:restart-retained-history},
we obtain \eqref{an:restart-integral} and \eqref{an:restart-flux}.

By \eqref{an:restart-flux}, $j_s(h)$ depends only on the trajectory of $X$ on $[0,s]$ and is therefore $\mathcal G_s$-measurable.
Together with the integrability of the history term established above, this gives
\[
 j_s(h)\ge0,\qquad
 \int_0^h j_s(u)\,\mathrm du<\infty.
\]
Consequently, $\int_0^h j_s(u)\,\mathrm du$ is a continuous finite-variation process adapted to the shifted filtration,
and $M^X_{s+h}-M^X_s$ is a continuous local martingale starting from zero with respect to this filtration.
It follows from \eqref{an:restart-integral} that $V_s$ is a continuous semimartingale starting from zero.
The nonnegativity of $X$ and \eqref{an:positive-resolvent} give $V_s(h)\ge0$ for all $0\le h\le T_*-s$.

To control the restart drift, observe that for every $h>0$ and $0\le r<s$,
\[
 (s+h-r)^{-1-a}\le(s-r)^{-1-a}.
\]
Hence
\[
 \int_0^s(s+h-r)^{-1-a}X_r\,\mathrm dr
 \le\int_0^s(s-r)^{-1-a}X_r\,\mathrm dr=J_s.
\]
The monotonicity of $L$ also gives $L(s+h)\le L(s)$.
Thus, on the event $\{J_s\le R_0\}$,
\[
 0\le j_s(h)\le x_0L(s)+b+\frac{aR_0}{\Gamma(1-a)},
\]
which proves \eqref{an:restart-flux-bound}.
\end{proof}

Lemma~\ref{an:restart} expresses the restarted mass of the given exact solution as the sum of a finite-variation process and a continuous local martingale.
The history functional $J_s$ controls the effect of the state trajectory before time $s$ on the restart drift.

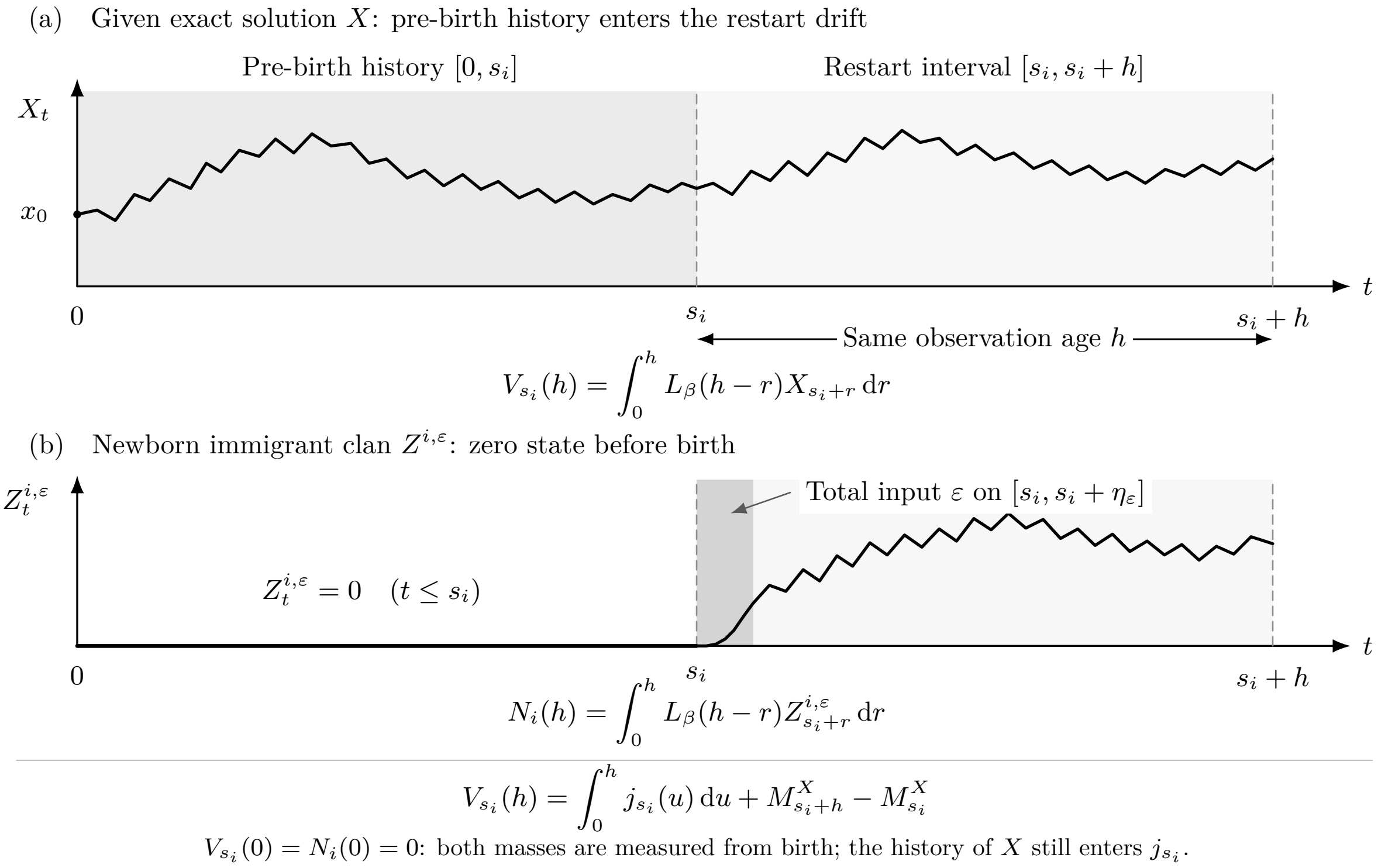
\begin{figure}[!htbp]
\centering
\begingroup
\linespread{1}\selectfont
\resizebox{\linewidth}{!}{%
\begin{tikzpicture}[x=1cm,y=1cm,font={\fontsize{9}{11}\selectfont},line cap=round,line join=round,>=Latex]
  \path[use as bounding box] (0,0) rectangle (16,10.25);

  \def\xzero{0.85}
  \def\xbirth{8.0}
  \def\xend{14.65}
  \def\xpulse{8.65}
  \def\ytop{6.85}
  \def\ybottom{2.70}

  \node[anchor=west] at (0.15,9.92) {(a)\quad Given exact solution $X$: pre-birth history enters the restart drift};
  \fill[black!8] (\xzero,\ytop) rectangle (\xbirth,9.10);
  \fill[black!3] (\xbirth,\ytop) rectangle (\xend,9.10);
  \node at (4.35,9.36) {Pre-birth history $[0,s_i]$};
  \node at (11.32,9.36) {Restart interval $[s_i,s_i+h]$};
  \draw[->,line width=.65pt] (\xzero,\ytop) -- (15.55,\ytop) node[anchor=west] {$t$};
  \draw[->,line width=.65pt] (\xzero,\ytop) -- (\xzero,9.25);
  \node[anchor=east] at (0.68,8.89) {$X_t$};
  \draw[densely dashed,black!45,line width=.5pt] (\xbirth,\ytop) -- (\xbirth,9.10);
  \draw[densely dashed,black!45,line width=.5pt] (\xend,\ytop) -- (\xend,9.10);
  \node[below=3pt] at (\xzero,\ytop) {$0$};
  \node[below=3pt] at (\xbirth,\ytop) {$s_i$};
  \node[below=3pt] at (\xend,\ytop) {$s_i+h$};

  \draw[line width=1.0pt] plot coordinates {
    (0.85,7.68) (1.08,7.73) (1.29,7.61) (1.51,7.91) (1.69,7.84)
    (1.91,8.09) (2.16,7.98) (2.34,8.27) (2.51,8.17) (2.72,8.42)
    (2.95,8.35) (3.14,8.55) (3.35,8.39) (3.56,8.61) (3.78,8.47)
    (4.01,8.50) (4.22,8.27) (4.42,8.32) (4.66,8.10) (4.86,8.19)
    (5.08,8.01) (5.30,8.14) (5.51,7.97) (5.71,8.06) (5.95,7.87)
    (6.17,7.97) (6.37,7.82) (6.59,7.94) (6.81,7.80) (7.03,7.91)
    (7.24,7.84) (7.46,8.02) (7.67,7.94) (7.83,8.04) (8.00,7.98)
    (8.19,8.04) (8.41,7.91) (8.63,8.18) (8.85,8.07) (9.06,8.29)
    (9.28,8.13) (9.51,8.39) (9.72,8.29) (9.94,8.56) (10.15,8.44)
    (10.37,8.65) (10.58,8.51) (10.80,8.56) (11.01,8.37) (11.22,8.48)
    (11.44,8.31) (11.66,8.39) (11.89,8.21) (12.10,8.30) (12.31,8.14)
    (12.53,8.24) (12.74,8.08) (12.96,8.17) (13.18,8.04) (13.41,8.20)
    (13.63,8.12) (13.84,8.25) (14.05,8.14) (14.25,8.29) (14.45,8.19)
    (14.65,8.32)
  };
  \fill (0.85,7.68) circle (1.3pt);
  \node[anchor=east] at (0.66,7.68) {$x_0$};
  \draw[<->,line width=.55pt] (\xbirth,6.24) -- (\xend,6.24);
  \node[fill=white,inner sep=2pt] at (11.325,6.24) {Same observation age $h$};
  \node at (8,5.72) {$V_{s_i}(h)=\displaystyle\int_0^h L_\beta(h-r)X_{s_i+r}\,\mathrm dr$};

  \node[anchor=west] at (0.15,5.02) {(b)\quad Newborn immigrant clan $Z^{i,\varepsilon}$: zero state before birth};
  \fill[black!3] (\xbirth,\ybottom) rectangle (\xend,4.62);
  \fill[black!17] (\xbirth,\ybottom) rectangle (\xpulse,4.62);
  \draw[->,line width=.65pt] (\xzero,\ybottom) -- (15.55,\ybottom) node[anchor=west] {$t$};
  \draw[->,line width=.65pt] (\xzero,\ybottom) -- (\xzero,4.67);
  \node[anchor=east] at (0.68,4.39) {$Z_t^{i,\varepsilon}$};
  \draw[densely dashed,black!45,line width=.5pt] (\xbirth,\ybottom) -- (\xbirth,4.62);
  \draw[densely dashed,black!45,line width=.5pt] (\xend,\ybottom) -- (\xend,4.62);
  \draw[line width=1.3pt] (\xzero,\ybottom) -- (\xbirth,\ybottom);
  \draw[line width=1.0pt] plot coordinates {
    (8.00,2.70) (8.11,2.70) (8.22,2.72) (8.33,2.78) (8.43,2.88)
    (8.54,3.04) (8.65,3.19) (8.84,3.40) (9.03,3.33) (9.23,3.58)
    (9.42,3.45) (9.62,3.74) (9.80,3.62) (10.00,3.89) (10.20,3.75)
    (10.40,3.98) (10.60,3.84) (10.80,4.05) (11.00,3.91) (11.20,4.17)
    (11.40,4.04) (11.60,4.23) (11.80,4.06) (12.00,4.16) (12.20,3.94)
    (12.40,4.05) (12.60,3.86) (12.80,3.99) (13.00,3.79) (13.20,3.91)
    (13.40,3.75) (13.60,3.87) (13.80,3.69) (14.00,3.85) (14.20,3.76)
    (14.40,3.96) (14.65,3.88)
  };
  \node at (4.25,3.35) {$Z_t^{i,\varepsilon}=0\quad (t\le s_i)$};
  \node[anchor=west,align=left,fill=white,inner sep=2pt] at (9.18,4.46) {Total input $\varepsilon$ on $[s_i,s_i+\eta_\varepsilon]$};
  \draw[->,black!65,line width=.5pt] (9.08,4.47) -- (8.39,4.23);
  \node[below=3pt] at (\xzero,\ybottom) {$0$};
  \node[below=3pt] at (\xbirth,\ybottom) {$s_i$};
  \node[below=3pt] at (\xend,\ybottom) {$s_i+h$};
  \node at (8,1.94) {$N_i(h)=\displaystyle\int_0^h L_\beta(h-r)Z^{i,\varepsilon}_{s_i+r}\,\mathrm dr$};

  \draw[black!25,line width=.4pt] (0.15,1.38) -- (15.8,1.38);
  \node at (8,0.95) {$V_{s_i}(h)=\displaystyle\int_0^h j_{s_i}(u)\,\mathrm du+M^X_{s_i+h}-M^X_{s_i}$};
  \node[font={\fontsize{8}{9.5}\selectfont}] at (8,0.35) {$V_{s_i}(0)=N_i(0)=0$: both masses are measured from birth; the history of $X$ still enters $j_{s_i}$.};
\end{tikzpicture}
}%
\endgroup
\caption{Pre-birth history and restarted mass.
The two panels use the same calendar-time axis and depict the states of the given exact solution and the $i$th immigrant clan, respectively.
Both resolvent masses are measured from $s_i$;
the pre-birth history of the given solution continues to affect its evolution through $j_{s_i}$.
The gray backgrounds indicate time intervals; the resolvent masses are defined by the weighted convolutions displayed in the figure.}
\label{fig:restart-history}
\end{figure}

Figure~\ref{fig:restart-history} compares the masses of the given exact solution and a newborn immigrant clan at the same age $h$.
In the figure,
\[
 N_i(h)=\int_0^hL_\beta(h-r)Z_{s_i+r}^i\,\mathrm dr
\]
denotes the resolvent mass of the $i$th immigrant clan measured from its birth time.
The history of the given exact solution on $[0,s_i]$ enters the restart drift $j_{s_i}$,
whereas the newborn clan has zero state before birth.

\FloatBarrier

The figure illustrates restarting at a general deterministic birth time, without imposing the history constraint $J_{s_i}\le R_0$.
The identity $V_{s_i}(0)=N_i(0)=0$ follows from the new lower limit of integration;
the state $X_{s_i}$ of the given solution may be positive.

Since the weight $(s-r)^{-1-a}$ is not integrable as $r\uparrow s$,
the finiteness of $J_s$ imposes a strong condition on the behaviour of the past trajectory near time $s$.
The available state-moment estimates do not directly control this functional.
The subsequent mass comparison, however, requires a deterministic upper bound on the restart drift only on an event of positive probability.
We therefore seek a uniform positive probability estimate for the history functional $J_s$ over the birth window.

\subsection{Bounded exponential tests and fractional comparison functions}
\label{an:tests-section}

By Lemma~\ref{an:restart}, the restart drift of the given exact solution at time $s$ is controlled by the history functional $J_s$.
To construct bounded-history events whose probabilities have a uniform positive lower bound throughout the birth window,
we study the Laplace transform of $J_s$.

The history functional involves a singular kernel that is not integrable at zero.
We regularize this kernel and use an exponential test process to derive estimates independent of the regularization parameter.
The following lemma constructs, from a deterministic fractional equation, an exponential process with terminal value $\exp\{-(f*Z)(T)\}$.
Retaining the history contribution explicitly in the convolution shows that this process takes values in $(0,1]$ throughout the time interval.
This boundedness allows us to estimate its drift using the actual quadratic-variation structure.

\begin{lemma}[Bounded exponential test]
\label{an:exponential-test}
Suppose that $Z$ satisfies the assumptions of Lemma~\ref{an:mass}.
Fix $T>0$, let $f\in C^1([0,T])$ be nonnegative, and let $\mathcal S:[0,\infty)\to[0,\infty)$ be continuous.
Suppose that the deterministic Volterra equation
\begin{equation}\label{an:deterministic-test-equation}
 v=K*\bigl(f+\beta v-\mathcal S(v)\bigr)
\end{equation}
has a bounded nonnegative continuous solution on $[0,T]$.

Define
\begin{align}
 \mathcal H_0
 &=z_0(L*v)(T)+\int_0^Tq(s)v(T-s)\,\mathrm ds,
 \notag\\
 \mathcal H_t
 &=\mathcal H_0+\int_0^tv(T-s)\,\mathrm dM_s
   +\int_0^t\mathcal S(v(T-s))Z_s\,\mathrm ds,
 \qquad F_t=e^{-\mathcal H_t}.
 \label{an:exponential-process}
\end{align}
Then, almost surely, simultaneously for all $0\le t\le T$,
\begin{equation}\label{an:exponential-bound-terminal}
 0<F_t\le1,\qquad F_T=\exp\{-(f*Z)(T)\}.
\end{equation}
Moreover, the exponential process $F$ satisfies
\begin{equation}\label{an:exponential-differential}
 \mathrm dF_t
 =-F_tv(T-t)\,\mathrm dM_t
 +F_t\left(\frac12v(T-t)^2g_t
 -\mathcal S(v(T-t))Z_t\right)\mathrm dt.
\end{equation}
\end{lemma}

\begin{proof}
Write
\[
 \phi=f+\beta v-\mathcal S(v).
\]
By \eqref{an:deterministic-test-equation} and the first-kind resolvent identity \eqref{an:kernel-resolvent},
\[
 v=K*\phi,\qquad L*v=1*\phi.
\]
Thus $L*v$ is absolutely continuous and $(L*v)'=\phi$.

To identify the exponential process at intermediate times, fix $t<T$, put $h=T-t$, and introduce
\[
 \pi_h(x)=\int_0^hv(h-u)L(x+u)\,\mathrm du,
 \qquad x\ge0.
\]
Write $\Delta_hv(x)=v(x+h)$ and let
\[
 B_h=(\Delta_hv)*L.
\]
Splitting the integral defining $(L*v)(x+h)$ at time $h$ gives
\[
\begin{aligned}
 (L*v)(x+h)
 &=\int_0^hL(x+h-u)v(u)\,\mathrm du
   +\int_h^{x+h}L(x+h-u)v(u)\,\mathrm du\\
 &=\pi_h(x)+B_h(x).
\end{aligned}
\]
Hence
\begin{equation}\label{an:shift-splitting}
 B_h(x)=(L*v)(x+h)-\pi_h(x),\qquad B_h(0)=0.
\end{equation}

Since $v$ is nonnegative and bounded and $L$ is nonnegative and decreasing, for every $x>0$ we have
\[
 -\pi_h'(x)
 =\frac{a}{\Gamma(1-a)}
 \int_0^h v(h-u)(x+u)^{-1-a}\,\mathrm du.
\]
Therefore
\begin{equation}\label{an:pi-derivative}
 \pi_h(x)\ge0,\qquad
 0\le-\pi_h'(x)
 \le\|v\|_\infty\bigl(L(x)-L(x+h)\bigr).
\end{equation}
Since $L$ is integrable near zero and $\pi_h$ is continuous at zero,
this derivative bound shows that $\pi_h$ is absolutely continuous on $[0,t]$.
By \eqref{an:shift-splitting}, $B_h$ is also absolutely continuous, with
\[
 B_h'(x)=\Delta_h\phi(x)-\pi_h'(x),
 \qquad B_h'\in L^1(0,t).
\]

Associativity of convolution and $L*K=1$ give
\[
 B_h*K=((\Delta_hv)*L)*K=(\Delta_hv)*1.
\]
Since $B_h(0)=0$, differentiating this identity yields
\begin{equation}\label{an:shift-convolution}
 B_h'*K=\Delta_hv.
\end{equation}
This shifted-convolution identity will be used to handle the history terms of the exponential process before time $t$.

Write
\[
 U_t=\int_0^t\bigl(q(s)+\beta Z_s\bigr)\,\mathrm ds+M_t.
\]
By \eqref{an:general-state-equation}, the state process satisfies $Z-z_0=K*\mathrm dU$.
Combining \eqref{an:shift-convolution} with the stochastic Fubini theorem gives
\begin{align}
 \int_0^tv(T-s)\,\mathrm dU_s
 &=(B_h'*(Z-z_0))(t)
 \notag\\
 &=(\Delta_h\phi*Z)(t)-(\pi_h'*Z)(t)-z_0B_h(t).
 \label{an:shift-stochastic-identity}
\end{align}

We verify the integrability conditions for this interchange of integrals.
Localize the finite-variation and martingale parts of $U$ as in Lemma~\ref{an:mass}.
When the quadratic-variation density is bounded, the required stochastic Fubini condition follows from
\[
\begin{aligned}
 \int_0^t|B_h'(r)|
 \left(\int_0^{t-r}K(u)^2\,\mathrm du\right)^{1/2}\mathrm dr\le
 \|B_h'\|_{L^1(0,t)}\|K\|_{L^2(0,t)}<\infty.
\end{aligned}
\]
For the finite-variation part, \eqref{an:pi-derivative} gives
\[
 |B_h'(x)|\le\|\phi\|_\infty+\|v\|_\infty L(x),
 \qquad 0<x\le t.
\]
Hence
\[
 (|B_h'|*K)(x)
 \le\|\phi\|_\infty\frac{x^a}{\Gamma(a+1)}
 +\|v\|_\infty,\qquad 0<x\le t.
\]
Thus $|B_h'|*K$ is bounded on finite time intervals.
Together with the local integrability of $q$ and the local boundedness of $Z$,
this verifies the Fubini integrability condition for the finite-variation part as well.
On the event that the localization time is at least $t$, the original convolution identity is recovered.
Letting the localization level tend to infinity proves \eqref{an:shift-stochastic-identity}.

Using
\[
 \mathrm dM_s=\mathrm dU_s-\bigl(q(s)+\beta Z_s\bigr)\,\mathrm ds,
\]
and substituting \eqref{an:shift-stochastic-identity} into the definition \eqref{an:exponential-process} of the exponential process, we obtain
\[
\begin{aligned}
 \mathcal H_t
 ={}&z_0(L*v)(T)+\int_0^Tq(s)v(T-s)\,\mathrm ds
 +(\Delta_h\phi*Z)(t)-(\pi_h'*Z)(t)-z_0B_h(t)\\
 &-\int_0^tv(T-s)\bigl(q(s)+\beta Z_s\bigr)\,\mathrm ds
 +\int_0^t\mathcal S(v(T-s))Z_s\,\mathrm ds.
\end{aligned}
\]
Since $\phi=f+\beta v-\mathcal S(v)$,
\[
 (\Delta_h\phi*Z)(t)
 =\int_0^t
 \bigl(f(T-s)+\beta v(T-s)-\mathcal S(v(T-s))\bigr)
 Z_s\,\mathrm ds.
\]
The terms involving $\beta v$ and $\mathcal S(v)$ therefore cancel.
Using also
\[
 (L*v)(T)-B_h(t)=\pi_h(t),
\]
we obtain the following representation of the exponent:
\begin{equation}\label{an:positive-exponent-representation}
\begin{aligned}
 \mathcal H_t
 ={}&z_0\pi_h(t)+\int_t^Tq(s)v(T-s)\,\mathrm ds
+(\Delta_hf*Z)(t)-(\pi_h'*Z)(t).
\end{aligned}
\end{equation}

Since $z_0,q,v,f,Z$ are nonnegative and $\pi_h'\le0$, all four terms on the right-hand side are nonnegative.
Thus $\mathcal H_t\ge0$.
Establishing this property at all rational times $t<T$ and then using the path continuity of the semimartingale $\mathcal H$ defined in \eqref{an:exponential-process},
we conclude that, almost surely, simultaneously for all $0\le t\le T$,
\[
 \mathcal H_t\ge0,\qquad 0<F_t\le1.
\]

We now identify the terminal value at time $T$.
As $t\uparrow T$, we have $h=T-t\downarrow0$.
The boundedness of $v$ and the continuity of $L$ at positive times imply $\pi_h(t)\to0$.
The local integrability of $q$ also gives
\[
 \int_t^Tq(s)v(T-s)\,\mathrm ds\longrightarrow0.
\]
For the third term,
\[
 (\Delta_hf*Z)(t)
 =\int_0^tf(T-s)Z_s\,\mathrm ds
 \longrightarrow(f*Z)(T).
\]
By \eqref{an:pi-derivative}, the remaining history term satisfies
\[
\begin{aligned}
 |(\pi_h'*Z)(t)|
 &\le\|Z\|_{\infty,[0,T]}\|v\|_\infty
 \int_0^t\bigl(L(x)-L(x+h)\bigr)\,\mathrm dx\\
 &\le\|Z\|_{\infty,[0,T]}\|v\|_\infty
 \int_0^hL(x)\,\mathrm dx\\
 &=\frac{\|Z\|_{\infty,[0,T]}\|v\|_\infty}
 {\Gamma(2-a)}h^{1-a}
 \longrightarrow0.
\end{aligned}
\]
By continuity of $\mathcal H$, letting $t\uparrow T$ through rational times yields
\[
 \mathcal H_T=(f*Z)(T),\qquad F_T=\exp\{-(f*Z)(T)\}.
\]
This proves \eqref{an:exponential-bound-terminal}.

By \eqref{an:exponential-process}, the semimartingale differential of $\mathcal H$ is
\[
 \mathrm d\mathcal H_t
 =v(T-t)\,\mathrm dM_t+\mathcal S(v(T-t))Z_t\,\mathrm dt,
\]
and the quadratic variation of its local martingale part is
\[
 \mathrm d\langle\mathcal H\rangle_t=v(T-t)^2g_t\,\mathrm dt.
\]
Applying It\^o's formula to $F_t=e^{-\mathcal H_t}$ gives
\[
\begin{aligned}
 \mathrm dF_t
 &=-F_t\,\mathrm d\mathcal H_t
   +\frac12F_t\,\mathrm d\langle\mathcal H\rangle_t\\
 &=-F_tv(T-t)\,\mathrm dM_t
   +F_t\left(\frac12v(T-t)^2g_t
   -\mathcal S(v(T-t))Z_t\right)\mathrm dt,
\end{aligned}
\]
which is \eqref{an:exponential-differential}.
\end{proof}

To apply Lemma~\ref{an:exponential-test} to the history functional $J_s$, regularize the singular cost function $t^{-1-a}$ by setting
\[
 f_\zeta(t)=(t+\zeta)^{-1-a},\qquad \zeta>0.
\]
The definition of the history functional and the monotone convergence theorem give
\[
 (f_\zeta*X)(s)
 =\int_0^s(s-r+\zeta)^{-1-a}X_r\,\mathrm dr
 \uparrow J_s,\qquad \zeta\downarrow0.
\]
We can therefore study $\exp\{-(f_\zeta*X)(s)\}$ and then let $\zeta\downarrow0$ to obtain an estimate for $\exp\{-J_s\}$.

To pass these estimates to the limit, we need an upper bound for the solution of the deterministic equation \eqref{an:deterministic-test-equation}
that is uniform in the regularization parameter $\zeta$.
We construct comparison functions from powers.
Since these functions have an integrable singularity at zero,
the fractional comparison argument requires a first-contact formula that allows such a singularity.

Write $D^a$ for the Riemann--Liouville fractional derivative of order $a$, that is,
\[
 D^az(t)=\frac{\mathrm d}{\mathrm dt}(L*z)(t)
 =\frac1{\Gamma(1-a)}
 \frac{\mathrm d}{\mathrm dt}\int_0^t(t-u)^{-a}z(u)\,\mathrm du.
\]
For a function satisfying
$z\in L^1(0,T)\cap C^1_{\mathrm{loc}}((0,T))$,
the fractional derivative has the pointwise expression
\begin{equation}\label{an:RL-contact-formula}
 D^az(t)=\frac1{\Gamma(1-a)}
 \left[z(t)t^{-a}
 +a\int_0^t\frac{z(t)-z(u)}{(t-u)^{1+a}}\,\mathrm du\right],
 \qquad 0<t<T.
\end{equation}
Indeed, the integrability of $z$ near zero makes the integral finite as $u\downarrow0$.
The local $C^1$ regularity of $z$ at positive times implies that the integrand is $O((t-u)^{-a})$ as $u\uparrow t$, which is also integrable.
Differentiating the integral truncated to $[0,t-\delta]$ and then letting $\delta\downarrow0$ using these integrability bounds gives \eqref{an:RL-contact-formula}.

In particular, if $z(t_0)=0$ and $z(u)<0$ for every $0<u<t_0$, then
\[
 D^az(t_0)
 =\frac{a}{\Gamma(1-a)}
 \int_0^{t_0}\frac{-z(u)}{(t_0-u)^{1+a}}\,\mathrm du>0.
\]
Similarly, if $z$ remains positive before its first zero, its fractional derivative at that time is strictly negative.
This is the first-contact principle used below to prove nonnegativity of the solution and establish the comparison estimates.

We will use quadratic and nonquadratic absorption terms according to the power appearing in the actual quadratic variation of the exponential test.
For quadratic absorption, we keep the dependence of the comparison bound on the absorption strength $B$ explicit,
so that the parameters can later be chosen together with the exit-probability estimate.
For nonquadratic absorption, the power in the comparison function must be chosen so that the resulting deterministic compensation term is integrable in time.

\begin{lemma}[Fractional comparison functions for singular costs]
\label{an:barrier}
Fix $T,B>0$ and $1+a<\kappa\le2$.
For each $\zeta>0$, the deterministic equation
\begin{equation}\label{an:regularized-Riccati}
 v_\zeta=K*\bigl(f_\zeta+\beta v_\zeta-Bv_\zeta^\kappa\bigr),
 \qquad f_\zeta(t)=(t+\zeta)^{-1-a},
\end{equation}
has a unique bounded nonnegative continuous solution on $[0,T]$.

Let
\begin{equation}\label{an:barrier-exponents}
 r=\frac{1+a}{\kappa},\qquad
 h_{a,r}=-\frac{\Gamma(1-r)}{\Gamma(1-a-r)}>0,\qquad
 q_B=\left(\frac{2\beta_+}{B}\right)^{1/(\kappa-1)},
\end{equation}
where $\beta_+=\max\{\beta,0\}$.
Choose a constant $C_B>0$ such that
\begin{equation}\label{an:general-barrier-constant}
 \frac B2C_B^\kappa-h_{a,r}C_BT^{1-r}\ge1.
\end{equation}
Then
\begin{equation}\label{an:general-barrier-bound}
 0\le v_\zeta(t)\le C_Bt^{-r}+q_B,\qquad 0<t\le T.
\end{equation}

In particular, when $\kappa=2$, the more explicit bound
\begin{equation}\label{an:quadratic-barrier-bound}
 v_\zeta(t)\le\widehat C_Bt^{-r}+\frac{\beta_+}{B},
 \qquad r=\frac{1+a}{2},
\end{equation}
holds, where
\begin{equation}\label{an:quadratic-barrier-constant}
 \widehat C_B
 =\frac{h_{a,r}T^{r-a}
 +\sqrt{h_{a,r}^2T^{2(r-a)}+4B}}{2B}
 \le\frac{h_{a,r}T^{r-a}}B+\frac1{\sqrt B}.
\end{equation}
All these comparison bounds are independent of the regularization parameter $\zeta$.
\end{lemma}

\begin{proof}
Extend the nonlinear absorption term to $B(v_+)^\kappa$ and consider the integral equation
\[
 v_\zeta
 =K*\bigl(f_\zeta+\beta v_\zeta-B(v_\zeta)_+^\kappa\bigr).
\]
The function $x\mapsto(x_+)^\kappa$ is locally Lipschitz on the real line.
On any bounded ball, let $C$ be a Lipschitz constant for the nonlinearity.
For a sufficiently small time length $h>0$, we have
\[
 C\int_0^hK(u)\,\mathrm du
 =\frac{Ch^a}{\Gamma(a+1)}<1.
\]
Reducing $h$ further if necessary ensures that the convolution map takes this ball into itself.
The Banach fixed-point theorem then gives a unique local continuous solution.

To apply the first-contact principle, we also need differentiability of the local solution at positive times.
On any bounded interval of existence, write
\[
 \phi_\zeta=f_\zeta+\beta v_\zeta-B(v_\zeta)_+^\kappa.
\]
Since $\phi_\zeta$ is bounded and $v_\zeta=K*\phi_\zeta$, the regularity of fractional integrals gives $v_\zeta\in C^a$.
Indeed, by the monotonicity of $K$, for $0\le u<t$ we have
\[
\begin{aligned}
 |v_\zeta(t)-v_\zeta(u)|
 &\le\|\phi_\zeta\|_\infty
 \left[\int_0^u\bigl(K(u-r)-K(t-r)\bigr)\,\mathrm dr
 +\int_u^tK(t-r)\,\mathrm dr\right]\\
 &\le\frac{2\|\phi_\zeta\|_\infty}{\Gamma(a+1)}|t-u|^a.
\end{aligned}
\]
The smoothness of $f_\zeta$ and the local Lipschitz continuity of the nonlinearity imply that $\phi_\zeta$ is also locally $a$-H\"older continuous.

Fix $\ell>0$. For $t>\ell$, split the fractional integral into a history integral over $[0,\ell]$ and a local integral over $[\ell,t]$.
In the former, the kernel is evaluated away from its singularity, so differentiation is immediate.
For the latter, we have
\[
\begin{aligned}
 &\frac{\mathrm d}{\mathrm dt}
 \left[\frac1{\Gamma(a)}
 \int_\ell^t(t-u)^{a-1}\phi_\zeta(u)\,\mathrm du\right]\\
 &\quad=\frac1{\Gamma(a)}
 \left[
 \phi_\zeta(t)(t-\ell)^{a-1}
 +(1-a)\int_\ell^t
 \frac{\phi_\zeta(t)-\phi_\zeta(u)}{(t-u)^{2-a}}
 \,\mathrm du\right].
\end{aligned}
\]
Since $\phi_\zeta$ is locally $a$-H\"older continuous, the integrand on the right-hand side is bounded by $C(t-u)^{2a-2}$ as $u\uparrow t$.
This bound is integrable because $a>1/2$.
The differentiation formula can first be established for smooth approximations and then passed to the limit using this integrable bound.
It follows that $v_\zeta$ is locally $C^1$ at positive times.

Combining this with $L*K=1$ shows that $v_\zeta$ satisfies the fractional equation
\[
 D^av_\zeta=f_\zeta+\beta v_\zeta-B(v_\zeta)_+^\kappa.
\]

We prove nonnegativity of the local solution.
The integral equation and $v_\zeta(0)=0$ give, as $t\downarrow0$,
\[
 v_\zeta(t)
 =\frac{f_\zeta(0)}{\Gamma(a+1)}t^a+o(t^a).
\]
Since $f_\zeta(0)>0$, we have $v_\zeta(t)>0$ for all sufficiently small $t>0$.
If there were a first positive time $t_0$ at which the solution reaches zero, then
\[
 v_\zeta(t_0)=0,\qquad v_\zeta(u)>0,\quad 0<u<t_0.
\]
By \eqref{an:RL-contact-formula},
\[
 D^av_\zeta(t_0)
 =-\frac{a}{\Gamma(1-a)}
 \int_0^{t_0}\frac{v_\zeta(u)}{(t_0-u)^{1+a}}\,\mathrm du<0.
\]
On the other hand, the fractional equation at time $t_0$ gives
\[
 D^av_\zeta(t_0)=f_\zeta(t_0)>0,
\]
a contradiction. Hence $v_\zeta$ remains nonnegative throughout its interval of existence.

To extend the local solution to the entire interval $[0,T]$, choose a constant $V_\zeta>0$ such that
\[
 BV_\zeta^\kappa-\beta V_\zeta
 \ge\|f_\zeta\|_{\infty,[0,T]}.
\]
Such a constant exists because $\kappa>1$.
If $v_\zeta$ first reached $V_\zeta$ from below at a time $t_0$, the first-contact principle would give
\[
 D^a(v_\zeta-V_\zeta)(t_0)>0.
\]
But $D^a1=L$ and the fractional equation imply
\[
\begin{aligned}
 D^a(v_\zeta-V_\zeta)(t_0)
 &=f_\zeta(t_0)+\beta V_\zeta
 -BV_\zeta^\kappa-V_\zeta L(t_0)\\
 &\le-V_\zeta L(t_0)<0,
\end{aligned}
\]
again a contradiction. Thus $0\le v_\zeta<V_\zeta$ on the interval of existence.

This bound keeps the integrand $\phi_\zeta$ bounded on finite intervals of existence,
so $v_\zeta$ has a continuous limit at any finite endpoint of such an interval.
Treating the accumulated history integral as a known term, the local contraction argument extends the solution beyond that endpoint.
This proves existence and uniqueness of a bounded nonnegative continuous solution to \eqref{an:regularized-Riccati} on all of $[0,T]$.

We now establish a power-function upper bound independent of $\zeta$.
Since $1+a<\kappa\le2$ and $r=(1+a)/\kappa$,
\[
 \frac{1+a}{2}\le r<1,\qquad 1<a+r<2.
\]
In particular, $t^{-r}$ is integrable near zero and $\Gamma(1-a-r)<0$.
The Beta integral formula gives
\[
 (L*t^{-r})(t)
 =\frac{\Gamma(1-r)}{\Gamma(2-a-r)}t^{1-a-r}.
\]
Differentiating this expression yields
\[
 D^at^{-r}
 =\frac{\Gamma(1-r)}{\Gamma(1-a-r)}t^{-a-r}
 =-h_{a,r}t^{-a-r}.
\]

Consider the comparison function
\[
 w(t)=C_Bt^{-r}+q_B,
 \qquad q_B=\left(\frac{2\beta_+}{B}\right)^{1/(\kappa-1)}.
\]
Since $\kappa>1$, we can choose $C_B$ sufficiently large to satisfy \eqref{an:general-barrier-constant}.
Moreover, $w\ge q_B$ implies
\[
 \beta w\le\beta_+w\le\frac B2w^\kappa.
\]
Together with $D^a1=L$ and $\kappa r=1+a$, this gives
\begin{align}
 D^aw-\beta w+Bw^\kappa
 &\ge-h_{a,r}C_Bt^{-a-r}+\frac B2C_B^\kappa t^{-\kappa r}
 \notag\\
 &=t^{-1-a}
 \left(\frac B2C_B^\kappa-h_{a,r}C_Bt^{1-r}\right)
 \notag\\
 &\ge t^{-1-a}>f_\zeta(t),\qquad 0<t\le T.
 \label{an:barrier-residual}
\end{align}
The last inequality uses $t^{1-r}\le T^{1-r}$ and \eqref{an:general-barrier-constant}.

Since $w$ is integrable near zero and locally differentiable at positive times,
the difference $v_\zeta-w$ satisfies the assumptions of \eqref{an:RL-contact-formula}.
Also, $w(t)\to\infty$ whereas $v_\zeta(t)\to0$ as $t\downarrow0$, so $v_\zeta(t)<w(t)$ for all sufficiently small $t>0$.

If a first contact occurred at some time $t_0>0$, setting $z=v_\zeta-w$ would give
\[
 z(t_0)=0,\qquad z(u)<0,\quad 0<u<t_0.
\]
The first-contact principle yields
\[
 D^az(t_0)
 =\frac{a}{\Gamma(1-a)}
 \int_0^{t_0}\frac{-z(u)}{(t_0-u)^{1+a}}\,\mathrm du>0.
\]
On the other hand, $v_\zeta(t_0)=w(t_0)$ and \eqref{an:barrier-residual} imply
\[
\begin{aligned}
 D^az(t_0)
 &=f_\zeta(t_0)+\beta v_\zeta(t_0)
 -Bv_\zeta(t_0)^\kappa-D^aw(t_0)\\
 &=f_\zeta(t_0)
 -\bigl(D^aw(t_0)-\beta w(t_0)+Bw(t_0)^\kappa\bigr)\\
 &<0,
\end{aligned}
\]
a contradiction. Therefore $v_\zeta(t)\le w(t)$, which proves \eqref{an:general-barrier-bound}.

For quadratic absorption, the dependence of the comparison bound on $B$ can be made more explicit.
When $\kappa=2$, take
\[
 r=\frac{1+a}{2},\qquad
 w(t)=\widehat C_Bt^{-r}+\frac{\beta_+}{B},
\]
where $\widehat C_B$ is defined in \eqref{an:quadratic-barrier-constant}.
Direct expansion gives
\[
\begin{aligned}
 D^aw-\beta w+Bw^2
 ={}&B\widehat C_B^2t^{-2r}
 -h_{a,r}\widehat C_Bt^{-a-r}
 +\frac{\beta_+}{B}L(t)\\
 &+(2\beta_+-\beta)\widehat C_Bt^{-r}
 +\frac{\beta_+^2-\beta\beta_+}{B}.
\end{aligned}
\]
The last three terms on the right-hand side are nonnegative.
Since $2r=1+a$ and $r-a>0$,
\[
\begin{aligned}
 D^aw-\beta w+Bw^2
 &\ge t^{-2r}
 \left(B\widehat C_B^2-h_{a,r}\widehat C_Bt^{r-a}\right)\\
 &\ge t^{-2r}
 \left(B\widehat C_B^2-h_{a,r}\widehat C_BT^{r-a}\right).
\end{aligned}
\]
The explicit expression for $\widehat C_B$ gives
\[
 B\widehat C_B^2-h_{a,r}T^{r-a}\widehat C_B=1.
\]
Therefore
\[
 D^aw-\beta w+Bw^2\ge t^{-1-a}>f_\zeta(t).
\]
Applying the first-contact principle once more proves \eqref{an:quadratic-barrier-bound}.

The inequality $\sqrt{x^2+4B}\le x+2\sqrt B$ for $x\ge0$ further gives
\[
 \widehat C_B\le\frac{h_{a,r}T^{r-a}}B+\frac1{\sqrt B}.
\]
This proves \eqref{an:quadratic-barrier-constant}.
Since none of the comparison functions depends on $\zeta$, the bounds in the lemma hold for all regularization parameters $\zeta>0$.
\end{proof}

Lemma~\ref{an:exponential-test} provides an exponential test process taking values in $(0,1]$,
and expresses its drift explicitly as the difference between a quadratic-variation term and an absorption term.
Lemma~\ref{an:barrier} supplies uniform comparison bounds for the corresponding deterministic fractional equation,
allowing us to control the regularization limit of the singular cost.

For the given exact solution $X$, the quadratic-variation density of the noise martingale is $g_t=\sigma^2X_t^p$.
We will choose an appropriate absorption term according to the value of $p$ and combine it with an exit-probability estimate for the state process
to obtain a lower bound on the Laplace transform of the history functional $J_s$.

\subsection{Exit-probability estimates}

When $0<p\le1$, for every $R>0$ and $x\in[0,R]$ we have
\[
 x^p\ge R^{p-1}x.
\]
Restricting the state process to $[0,R]$ therefore gives the linear lower bound on the variance needed for the exponential test.
The probability that the state process exits this interval within a finite time enters the Laplace-transform lower bound as an error term.

The following lemma gives an exponential decay estimate for the exit probability as a function of the level $R$.
Its constants depend only on the equation parameters and an upper bound on the deterministic input.
It therefore applies to the given exact solution $X$ and uniformly to the immigration approximations $Y^\varepsilon$.
In Section~\ref{co:separation-section}, it will also control the probability loss caused by the state leaving the prescribed range during the mass comparison.

\begin{lemma}[Exit-probability estimate for bounded input]
\label{an:exit-tail}
Let $0<p<2$, and fix $T>0$ and $D<\infty$.
Suppose that $Z$ is a continuous nonnegative weak solution of
\[
 Z_t=h(t)+\beta\int_0^tK(t-s)Z_s\,\mathrm ds
 +\sigma\int_0^tK(t-s)Z_s^{p/2}\,\mathrm dW_s,
\]
where $h$ is deterministic and $\sup_{t\le T}|h(t)|\le D$.

Define the first hitting time of level $R$ by
\[
 \tau_R=\inf\{t\ge0:Z_t\ge R\}.
\]
Then there exist constants $c,C,R_*>0$, depending only on $a,p,\beta,\sigma,T,D$, such that
\begin{equation}\label{an:exit-probability}
 \mathbb P(\tau_R\le T)\le C\exp\{-cR^{2-p}\},
 \qquad R\ge R_*.
\end{equation}
\end{lemma}

\begin{proof}
To control the stochastic convolution before the state process exits, take $R>D$ and define
\[
 V_t^R=\sigma\int_0^tK(t-s)
 \mathbf1_{\{s\le\tau_R\}}Z_s^{p/2}\,\mathrm dW_s.
\]
Here we stop the integrand of the stochastic convolution while keeping the observation time $t$ in the kernel fixed.
Continuity of $Z$ gives $Z_s\le R$ up to the stopping time,
which provides a deterministic bound on the corresponding quadratic variation.

For every $0\le u<t\le T$,
\[
\begin{aligned}
 V_t^R-V_u^R
 ={}&\sigma\int_0^u\bigl(K(t-r)-K(u-r)\bigr)
 \mathbf1_{\{r\le\tau_R\}}Z_r^{p/2}\,\mathrm dW_r\\
 &+\sigma\int_u^tK(t-r)
 \mathbf1_{\{r\le\tau_R\}}Z_r^{p/2}\,\mathrm dW_r.
\end{aligned}
\]
For fixed $u,t$, this increment is the terminal value at time $t$ of a continuous martingale starting from zero.
By the squared kernel-increment estimate \eqref{cl:kernel-increments} in Proposition~\ref{cl:kernel-properties},
the quadratic variation of this martingale at time $t$ is bounded by
\begin{equation}\label{an:exit-increment-variation}
\begin{aligned}
 &\sigma^2R^p\left[
 \int_0^u|K(t-r)-K(u-r)|^2\,\mathrm dr
 +\int_u^tK(t-r)^2\,\mathrm dr\right]\\
 &\qquad\le CR^p|t-u|^{2a-1}.
\end{aligned}
\end{equation}
The exponential inequality for continuous martingales therefore gives, for every $v>0$,
\begin{equation}\label{an:exit-increment-tail}
 \mathbb P\bigl(|V_t^R-V_u^R|>v\bigr)
 \le2\exp\left\{-\frac{v^2}{CR^p|t-u|^{2a-1}}\right\}.
\end{equation}
where $C$ is independent of $R,u,t$.

By \eqref{an:exit-increment-variation} and the Burkholder--Davis--Gundy inequality, for every $m\ge2$ we also have
\[
 \mathbb E|V_t^R-V_u^R|^m
 \le C_mR^{mp/2}|t-u|^{m(a-1/2)}.
\]
Since $a>1/2$, we can choose $m$ sufficiently large that $m(a-1/2)>1$.
The Kolmogorov continuity theorem then gives a continuous version of $V^R$, which we use throughout the proof.

We use the exponential tail bound for the increments to control the time supremum of the stochastic convolution.
Put $H=a-1/2>0$ and fix $0<\theta<H$.
Consider the dyadic grids on $[0,T]$ given by
\[
 t_{j,k}=\frac{kT}{2^j},
 \qquad j\ge0,\quad 0\le k\le2^j,
\]
and let the largest adjacent increment on the $j$th grid be
\[
 D_j=\max_{1\le k\le2^j}
 |V_{t_{j,k}}^R-V_{t_{j,k-1}}^R|.
\]
Since $V_0^R=0$, path continuity and successive dyadic approximation of each time give
\[
 \sup_{0\le t\le T}|V_t^R|\le\sum_{j=0}^\infty D_j.
\]

Taking $c_\theta=1-2^{-\theta}$ gives
\[
 \sum_{j=0}^\infty c_\theta2^{-j\theta}=1.
\]
Consequently, if $\sup_{t\le T}|V_t^R|>v$, then $D_j>c_\theta v2^{-j\theta}$ for at least one grid level.
The union bound and \eqref{an:exit-increment-tail} yield
\[
\begin{aligned}
 \mathbb P\left(\sup_{t\le T}|V_t^R|>v\right)
 &\le\sum_{j=0}^\infty
 \mathbb P(D_j>c_\theta v2^{-j\theta})\\
 &\le\sum_{j=0}^\infty2^{j+1}
 \exp\left\{-c\frac{v^2}{R^p}2^{2(H-\theta)j}\right\},
\end{aligned}
\]
where $c$ may depend on $T$ and $\theta$, but is independent of $R,v,j$.

Since $H-\theta>0$, this series is bounded by an exponential function whenever $v^2/R^p$ is bounded below by a fixed positive constant.
More precisely, write $\lambda=v^2/R^p$.
For $\lambda\ge1$,
\[
 \sum_{j=0}^\infty2^{j+1}e^{-c\lambda2^{2(H-\theta)j}}
 \le e^{-c\lambda/2}
 \sum_{j=0}^\infty2^{j+1}e^{-(c/2)2^{2(H-\theta)j}}.
\]
The series on the right converges because $2^{2(H-\theta)j}$ grows faster than $j$.
Thus there exist positive constants $c_T,C_T$ such that
\begin{equation}\label{an:exit-supremum-tail}
 \mathbb P\left(\sup_{t\le T}|V_t^R|>v\right)
 \le C_T\exp\{-c_Tv^2/R^p\},
 \qquad v\ge C_TR^{p/2}.
\end{equation}

We now apply this supremum estimate to the state process.
By locality of stochastic integration and the choice of continuous versions,
almost surely the stochastic convolution in the original equation equals $V_t^R$ simultaneously for all $0\le t\le T\wedge\tau_R$.
Nonnegativity of $Z$ and boundedness of the deterministic input give
\[
 Z_t\le D+\sup_{u\le T}|V_u^R|
 +\beta_+\int_0^tK(t-r)Z_r\,\mathrm dr.
\]
Write $C_R=D+\sup_{u\le T}|V_u^R|$.
For each path, iterate this convolution inequality on $[0,T\wedge\tau_R]$,
using the fractional-kernel identity
\[
 K^{*n}(t)=\frac{t^{na-1}}{\Gamma(na)},
 \qquad n\ge1,
\]
to obtain
\[
 Z_t\le C_R\sum_{k=0}^{n-1}
 \frac{\beta_+^kt^{ka}}{\Gamma(ka+1)}
 +R\frac{\beta_+^nt^{na}}{\Gamma(na+1)}.
\]
Since $Z_t\le R$ before exit, the remainder in this iteration tends to zero as $n\to\infty$ for each fixed $R$.
Hence
\begin{equation}\label{an:exit-pathwise-Gronwall}
 \sup_{t\le T\wedge\tau_R}Z_t
 \le C_G\left(D+\sup_{t\le T}|V_t^R|\right),
 \qquad C_G=\sum_{n=0}^\infty
 \frac{\beta_+^nT^{na}}{\Gamma(na+1)}<\infty.
\end{equation}
Here $C_G$ depends only on $a,\beta,T$ and is independent of the exit level $R$.

On the event $\{\tau_R\le T\}$, continuity of $Z$ and $Z_0<R$ give $Z_{\tau_R}=R$.
Thus \eqref{an:exit-pathwise-Gronwall} implies
\[
 R\le C_G\left(D+\sup_{t\le T}|V_t^R|\right).
\]
If $R\ge2C_GD$, this yields
\[
 \sup_{t\le T}|V_t^R|\ge\frac{R}{2C_G}.
\]
and hence
\[
 \{\tau_R\le T\}
 \subseteq
 \left\{\sup_{t\le T}|V_t^R|>\frac{R}{4C_G}\right\}.
\]

Since $p<2$, we have $R^{1-p/2}\to\infty$ as $R\to\infty$.
We can therefore choose $R_*>0$ sufficiently large that, for every $R\ge R_*$,
\[
 R\ge2C_GD,\qquad
 \frac{R}{4C_G}\ge C_TR^{p/2}.
\]
Applying \eqref{an:exit-supremum-tail} now gives
\[
\begin{aligned}
 \mathbb P(\tau_R\le T)
 &\le\mathbb P\left(\sup_{t\le T}|V_t^R|>\frac{R}{4C_G}\right)\\
 &\le C_T\exp\left\{-\frac{c_T}{16C_G^2}R^{2-p}\right\}.
\end{aligned}
\]
Renaming the constants proves \eqref{an:exit-probability}.
\end{proof}

Lemma~\ref{an:exit-tail} shows that, when $0<p<2$, the probability that the state process reaches a high level in finite time is bounded by a constant times $\exp\{-cR^{2-p}\}$.
By the uniform boundedness of the deterministic inputs in Lemma~\ref{cl:forcing},
this exit-probability estimate applies uniformly to $Y^\varepsilon$,
with constants independent of $\varepsilon\in(0,1]$, the number of immigrant clans, and the birth-time cutoff.

Together with the bounded exponential test and the fractional comparison functions,
this allows us to choose an absorption term suited to the variance exponent $p$
and establish a lower bound on the Laplace transform of $J_s$.

\subsection{Bounded-history events with uniformly positive probability}

We now combine the bounded exponential test, the fractional comparison functions, and the exit-probability estimate to study the history functional $J_s$ of the given exact solution $X$.
Our aim is a uniform positive lower bound on its Laplace transform throughout the birth window,
from which we will construct bounded-history events with uniformly positive probability.

The quadratic-variation density of the noise is $\sigma^2X_t^p$, so the choice of absorption term in the exponential test depends on $p$.
For $0<p\le1$, localization provides a linear lower bound on the variance,
and the exit-probability estimate controls the localization error.
For $1<p<1/a$, we choose a nonlinear absorption term so that the negative part of the drift of the exponential process is bounded by an integrable deterministic function.

\begin{lemma}[Bounded-history events with uniformly positive probability]
\label{an:history}
Let $1/2<a<1$ and $0<p<1/a$, and let $X$ be any continuous nonnegative weak solution of \eqref{an:reference-equation},
where $x_0,b\ge0$, $\sigma>0$, and $\beta\in\mathbb R$.
Fix a deterministic birth window
\[
 0<s_0<s_1<T_*,\qquad 0<\delta_0\le T_*-s_1.
\]
Then there exist constants $R_0,H_0<\infty$ and $p_0>0$,
depending only on the equation parameters and $s_0,s_1$, such that, for every $s\in[s_0,s_1]$, the event
\begin{equation}\label{an:history-events}
 E_s=\{J_s\le R_0\}\in\mathcal G_s,\qquad
 J_s=\int_0^s(s-r)^{-1-a}X_r\,\mathrm dr
\end{equation}
satisfies
\begin{equation}\label{an:history-uniform-probability}
 \inf_{s\in[s_0,s_1]}\mathbb P(E_s)\ge p_0.
\end{equation}
These constants can be chosen independently of the weak solution and of the state cutoff level used later for the clan processes.

Moreover, on $E_s$, the restart drift in Lemma~\ref{an:restart} satisfies
\begin{equation}\label{an:history-uniform-flux}
 0\le j_s(h)\le H_0,\qquad 0<h\le\delta_0,
\end{equation}
where
\[
 H_0=x_0L(s_0)+b+\frac{aR_0}{\Gamma(1-a)}.
\]
\end{lemma}

\begin{proof}
To handle the singularity of the history integral as $r\uparrow s$, define, for each $\zeta>0$, the regularized history functional
\[
 J_{s,\zeta}=\int_0^s(s-r+\zeta)^{-1-a}X_r\,\mathrm dr.
\]
Since $X$ is nonnegative, $J_{s,\zeta}$ increases to $J_s$ as $\zeta\downarrow0$.
It therefore suffices to find a constant $\eta_0>0$, independent of the birth time, regularization parameter, and choice of weak solution, such that
\begin{equation}\label{an:history-Laplace-target}
 \inf_{s\in[s_0,s_1],\,\zeta>0}\mathbb E e^{-J_{s,\zeta}}
 \ge\eta_0.
\end{equation}

Suppose that $0<p\le1$.
Take a cutoff level $R>\max\{1,x_0\}$, to be chosen later, and write
\[
 c_R=\sigma^2R^{p-1},\qquad B_R=\frac{c_R}{2},
 \qquad \tau_R=\inf\{t\ge0:X_t\ge R\}.
\]
Since $p\le1$, for every $0\le y\le R$ we have
\begin{equation}\label{an:low-power-variance}
 \sigma^2y^p\ge c_Ry=2B_Ry.
\end{equation}
This inequality allows us to use a quadratic absorption term in the exponential test.

Apply Lemma~\ref{an:barrier} with $\kappa=2$, $B=B_R$, and $T=s_1$ to obtain the nonnegative continuous solution $v_\zeta$ of the deterministic equation.
For any $s\in[s_0,s_1]$, apply Lemma~\ref{an:exponential-test} with terminal time $s$ and set
$z_0=x_0$, $q=b$, $f=f_\zeta$, and $\mathcal S(v)=B_Rv^2$.
The resulting exponential process satisfies
\[
 0<F_t\le1,\qquad F_s=e^{-J_{s,\zeta}},
\]
and has semimartingale differential
\[
\begin{aligned}
 \mathrm dF_t
 ={}&-\sigma F_tv_\zeta(s-t)X_t^{p/2}\,\mathrm dW_t\\
 &+F_tv_\zeta(s-t)^2
 \left(\frac{\sigma^2}{2}X_t^p-B_RX_t\right)\mathrm dt.
\end{aligned}
\]
By \eqref{an:low-power-variance}, this drift is nonnegative before $\tau_R$.

For fixed $R$ and $\zeta$, $v_\zeta$ is bounded and the stopped quadratic-variation density is at most $\sigma^2R^p$.
The stopped stochastic integral in the exponential process is therefore square-integrable.
Thus $(F_{t\wedge\tau_R})_{0\le t\le s}$ is a submartingale, and
\[
 \mathbb E F_{s\wedge\tau_R}\ge F_0
 =\exp\left\{-x_0(L*v_\zeta)(s)-b\int_0^sv_\zeta(u)\,\mathrm du\right\}.
\]
On $\{\tau_R>s\}$, we have $F_{s\wedge\tau_R}=F_s=e^{-J_{s,\zeta}}$.
On $\{\tau_R\le s\}$, boundedness of the exponential process gives $F_{s\wedge\tau_R}\le1$.
Hence
\[
 \mathbb E F_{s\wedge\tau_R}
 \le\mathbb E e^{-J_{s,\zeta}}+\mathbb P(\tau_R\le s).
\]
Combining these two estimates yields
\begin{equation}\label{an:localized-history-Laplace}
 \mathbb E e^{-J_{s,\zeta}}
 \ge\exp\left\{-x_0(L*v_\zeta)(s)-b\int_0^sv_\zeta(u)\,\mathrm du\right\}
 -\mathbb P(\tau_R\le s).
\end{equation}

To keep the right-hand side strictly positive, we compare the growth of the initial cost as the cutoff level $R$ increases with the decay of the exit probability as $R$ increases.

Put $r=(1+a)/2$.
The Beta integral formula gives
\[
 (L*(t\mapsto t^{-r}))(s)
 =\frac{\Gamma(1-r)}{\Gamma(2-a-r)}s^{1-a-r},
 \qquad
 \int_0^su^{-r}\,\mathrm du=\frac{s^{1-r}}{1-r}.
\]
Since $0<r<1$ and $s_0>0$, both quantities are uniformly bounded for $s\in[s_0,s_1]$.
Combining this with the quadratic comparison estimates
\eqref{an:quadratic-barrier-bound}--\eqref{an:quadratic-barrier-constant},
we obtain constants $C_1,C_2>0$, independent of $s,\zeta,R$ and of the weak solution, such that
\begin{equation}\label{an:low-power-initial-cost}
 x_0(L*v_\zeta)(s)+b\int_0^sv_\zeta(u)\,\mathrm du
 \le C_1(B_R^{-1}+B_R^{-1/2})\le C_2R^{1-p}.
\end{equation}
The last inequality uses $B_R=\sigma^2R^{p-1}/2$ and $R\ge1$.

The deterministic input of the given exact solution is $h(t)=x_0+bt^a/\Gamma(a+1)$, which is bounded on $[0,s_1]$.
Lemma~\ref{an:exit-tail} gives, for all sufficiently large $R$,
\[
 \sup_{s\in[s_0,s_1]}\mathbb P(\tau_R\le s)
 \le C_3\exp\{-c_3R^{2-p}\},
\]
where $c_3,C_3>0$ are independent of the choice of weak solution.

Substituting these two estimates into \eqref{an:localized-history-Laplace} gives
\[
 \mathbb E e^{-J_{s,\zeta}}
 \ge e^{-C_2R^{1-p}}-C_3e^{-c_3R^{2-p}}.
\]
Since $2-p>1-p$, the upper bound on the exit probability decays faster.
We may therefore choose a sufficiently large finite cutoff level $R=R_{\mathrm h}$ such that
\[
 C_3e^{-c_3R_{\mathrm h}^{2-p}}
 \le\frac12e^{-C_2R_{\mathrm h}^{1-p}}.
\]
It follows that, for every $s\in[s_0,s_1]$ and $\zeta>0$,
\[
 \mathbb E e^{-J_{s,\zeta}}
 \ge\frac12e^{-C_2R_{\mathrm h}^{1-p}}=:\eta_0>0.
\]
This proves \eqref{an:history-Laplace-target} for $0<p\le1$.
The cutoff level $R_{\mathrm h}$ is used only to establish the probability lower bound for the history events and remains fixed after being chosen in this section.
The cutoff level for the clan processes in the subsequent mass comparison will be chosen separately.

When $1<p<1/a$, the superlinear variance term and the nonlinear absorption term together directly control the negative part of the drift of the exponential process.
To ensure that the resulting deterministic compensation is integrable in time, choose
\begin{equation}\label{an:high-power-exponents}
 \max\left\{1+a,\frac2p\right\}<\kappa<\frac{2(1+a)}{1+ap},
 \qquad r=\frac{1+a}{\kappa},\qquad m=\frac{p\kappa-2}{p-1}.
\end{equation}
The conditions $ap<1$ and $p>1$ give, respectively,
\[
 \frac{2(1+a)}{1+ap}>1+a,\qquad
 \frac{2(1+a)}{1+ap}>\frac2p.
\]
Thus the interval of admissible values of $\kappa$ is nonempty.
Moreover, its upper endpoint is less than $2$ because $p>1$, so $\kappa$ satisfies the assumptions of Lemma~\ref{an:barrier}.

With this choice of exponents,
\begin{equation}\label{an:high-power-integrability}
 0<r<1,\qquad m>0,\qquad rm<1.
\end{equation}
The first two inequalities follow from $\kappa>1+a$ and $\kappa>2/p$, respectively.
For the third, observe that
\[
 rm=\frac{(1+a)(p\kappa-2)}{\kappa(p-1)}<1
 \quad\Longleftrightarrow\quad
 \kappa(1+ap)<2(1+a).
\]
which is precisely the upper bound on $\kappa$ in \eqref{an:high-power-exponents}.

Fix $B>0$.
By Lemma~\ref{an:barrier}, equation~\eqref{an:regularized-Riccati} has a unique bounded nonnegative continuous solution $v_\zeta$ satisfying, uniformly in $\zeta$, the estimate
\begin{equation}\label{an:high-power-barrier}
 0\le v_\zeta(t)\le Ct^{-r}+q_B,\qquad 0<t\le s_1.
\end{equation}
Applying Lemma~\ref{an:exponential-test} with $\mathcal S(v)=Bv^\kappa$ and terminal time $s\in[s_0,s_1]$ gives an exponential process $F$ such that
\[
 0<F_t\le1,\qquad F_s=e^{-J_{s,\zeta}}.
\]
By \eqref{an:exponential-differential}, its drift is
\[
 F_t\left(\frac{\sigma^2}{2}v_\zeta(s-t)^2X_t^p
 -Bv_\zeta(s-t)^\kappa X_t\right).
\]

To estimate the negative part of this drift, fix $v>0$ and consider
\[
 \Psi_v(y)=\frac{\sigma^2}{2}v^2y^p-Bv^\kappa y,\qquad y\ge0.
\]
Since $p>1$, $\Psi_v$ is strictly convex, with derivative
\[
 \Psi_v'(y)=\frac{p\sigma^2}{2}v^2y^{p-1}-Bv^\kappa.
\]
Solving $\Psi_v'(y)=0$ gives the unique minimizer
\[
 y_*=\left(\frac{2B}{p\sigma^2}\right)^{1/(p-1)}
 v^{(\kappa-2)/(p-1)}.
\]
Using the identity $p\sigma^2v^2y_*^{p-1}/2=Bv^\kappa$ at the minimizer, we obtain
\[
 \Psi_v(y_*)=-\frac{p-1}{p}Bv^\kappa y_*.
\]
Substituting the expression for $y_*$ and using $m=(p\kappa-2)/(p-1)$ gives
\begin{equation}\label{an:Young-compensation}
 \frac{\sigma^2}{2}v^2y^p-Bv^\kappa y
 \ge-D_{p,B,\sigma}v^m,\qquad v,y\ge0,
\end{equation}
where
\[
 D_{p,B,\sigma}
 =\frac{p-1}{p}B\left(\frac{2B}{p\sigma^2}\right)^{1/(p-1)}.
\]
Since $m>0$, this inequality also holds at $v=0$.

We can therefore compensate for the negative part of the drift by introducing a deterministic exponential factor.
Write $D_*=D_{p,B,\sigma}$ and define
\begin{equation}\label{an:compensated-exponential}
 G_t=\exp\left\{D_*\int_0^tv_\zeta(s-u)^m\,\mathrm du\right\}F_t.
\end{equation}
Set
\[
 \Lambda_t=D_*\int_0^tv_\zeta(s-u)^m\,\mathrm du.
\]
It\^o's formula gives
\[
\begin{aligned}
 \mathrm dG_t
 ={}&-\sigma G_tv_\zeta(s-t)X_t^{p/2}\,\mathrm dW_t\\
 &+G_t\left(
 \frac{\sigma^2}{2}v_\zeta(s-t)^2X_t^p
 -Bv_\zeta(s-t)^\kappa X_t
 +D_*v_\zeta(s-t)^m\right)\mathrm dt.
\end{aligned}
\]
By \eqref{an:Young-compensation}, the drift is nonnegative, so $G$ is a local submartingale.

To obtain a true submartingale, we control the compensating factor $e^{\Lambda_t}$.
By \eqref{an:high-power-barrier}, together with $r<1$ and $rm<1$, we have
\[
 \int_0^sv_\zeta(u)\,\mathrm du
 \le C\int_0^{s_1}(1+u^{-r})\,\mathrm du\le C,
\]
and
\[
 \int_0^sv_\zeta(u)^m\,\mathrm du
 \le C\int_0^{s_1}(1+u^{-rm})\,\mathrm du\le C.
\]
The Beta integral formula also gives
\[
 (L*(t\mapsto t^{-r}))(s)
 =\frac{\Gamma(1-r)}{\Gamma(2-a-r)}s^{1-a-r}.
\]
Since $s\in[s_0,s_1]$ and $s_0>0$, this quantity is uniformly bounded over the birth window.
Together with \eqref{an:high-power-barrier}, this yields a constant $C_0<\infty$, depending only on the fixed parameters and the birth window, such that
\begin{equation}\label{an:high-power-total-cost}
 x_0(L*v_\zeta)(s)+b\int_0^sv_\zeta(u)\,\mathrm du
 +D_*\int_0^sv_\zeta(u)^m\,\mathrm du\le C_0.
\end{equation}

In particular, since $0<F_t\le1$, for every $0\le t\le s$ we have
\[
 0<G_t=e^{\Lambda_t}F_t\le e^{C_0}.
\]
Thus $G$ is a bounded local submartingale.
Localizing and then removing the localization by conditional dominated convergence shows that $G$ is a submartingale.
Consequently,
\[
 \mathbb E G_s\ge G_0
 =\exp\left\{-x_0(L*v_\zeta)(s)-b\int_0^sv_\zeta(u)\,\mathrm du\right\}.
\]
Since $\Lambda_s$ is deterministic and $F_s=e^{-J_{s,\zeta}}$, we obtain
\[
\begin{aligned}
 \mathbb E e^{-J_{s,\zeta}}
 &=e^{-\Lambda_s}\mathbb E G_s\\
 &\ge\exp\left\{-x_0(L*v_\zeta)(s)-b\int_0^sv_\zeta(u)\,\mathrm du
 -D_*\int_0^sv_\zeta(u)^m\,\mathrm du\right\}\\
 &\ge e^{-C_0}.
\end{aligned}
\]
Taking $\eta_0=e^{-C_0}>0$ proves \eqref{an:history-Laplace-target} for $1<p<1/a$.

We have established a uniform positive lower bound on the Laplace transform of the regularized history functional throughout the strictly subcritical range $0<p<1/a$.
We now remove the regularization and use this lower bound to construct the bounded-history events.

For each fixed deterministic time $s\in[s_0,s_1]$, nonnegativity of $X$ and the monotone convergence theorem give
\[
 J_{s,\zeta}\uparrow J_s,\qquad \zeta\downarrow0.
\]
Adopt the convention $e^{-\infty}=0$.
Since $0\le e^{-J_{s,\zeta}}\le1$, bounded convergence and \eqref{an:history-Laplace-target} imply
\[
 \mathbb E e^{-J_s}
 =\lim_{\zeta\downarrow0}\mathbb E e^{-J_{s,\zeta}}
 \ge\eta_0.
\]
The constant $\eta_0$ is independent of the birth time $s$, so
\[
 \inf_{s\in[s_0,s_1]}\mathbb E e^{-J_s}\ge\eta_0.
\]

Choose the history threshold and probability lower bound as
\begin{equation}\label{an:history-constants}
 R_0=\log(2/\eta_0),\qquad p_0=\eta_0/2.
\end{equation}
Observe that
\[
 e^{-J_s}\le\mathbf1_{\{J_s\le R_0\}}+e^{-R_0}.
\]
Taking expectations yields
\[
 \mathbb P(J_s\le R_0)\ge\mathbb E e^{-J_s}-e^{-R_0}
 \ge\eta_0-e^{-R_0}=p_0.
\]
Therefore
\[
 \inf_{s\in[s_0,s_1]}\mathbb P(J_s\le R_0)\ge p_0>0.
\]

Each regularized history functional $J_{s,\zeta}$ is a nonnegative $\mathcal G_s$-measurable random variable,
so its monotone limit $J_s$ is a nonnegative extended-real-valued $\mathcal G_s$-measurable random variable.
It follows that $E_s=\{J_s\le R_0\}\in\mathcal G_s$,
which proves \eqref{an:history-events} and \eqref{an:history-uniform-probability}.

By the drift bound \eqref{an:restart-flux-bound} in Lemma~\ref{an:restart},
on $E_s$ we may use $s\ge s_0$ and the monotonicity of $L$ to obtain
\[
 0\le j_s(h)\le x_0L(s)+b+\frac{aR_0}{\Gamma(1-a)}
 \le x_0L(s_0)+b+\frac{aR_0}{\Gamma(1-a)}=H_0
\]
for all $0<h\le\delta_0$.
This proves \eqref{an:history-uniform-flux}.
\end{proof}

\begin{corollary}[An atom at zero]\label{an:zero-atom}
Under the assumptions of Lemma~\ref{an:history},
\[
 \inf_{s\in[s_0,s_1]}\mathbb P(X_s=0)\ge p_0>0,
\]
where $p_0$ is the constant in that lemma and is independent of the
choice of weak solution.
\end{corollary}

\begin{proof}
Fix $s\in[s_0,s_1]$.
On $\{X_s>0\}$, continuity gives a $\delta\in(0,s)$ such that
$X_r\ge X_s/2$ for $s-\delta\le r\le s$. Hence
\[
 J_s\ge\frac{X_s}{2}\int_{s-\delta}^s(s-r)^{-1-a}\,\mathrm dr=\infty.
\]
Thus $E_s=\{J_s\le R_0\}\subseteq\{X_s=0\}$ almost surely,
and the conclusion follows from \eqref{an:history-uniform-probability}.
\end{proof}

Lemma~\ref{an:history} fixes a common history threshold $R_0$, drift bound $H_0$, and probability lower bound $p_0$ for all immigrant clans in the birth window.
In particular, for every birth time satisfying $s_i\in[s_0,s_1]$, we have
\[
 E_{s_i}\in\mathcal G_{s_i},\qquad
 \mathbb P(E_{s_i})\ge p_0.
\]
On $E_{s_i}$, the restarted mass $V_{s_i}$ of the given exact solution starts from zero
and has a uniformly bounded drift over the age interval $(0,\delta_0]$.

To make the mass of a newborn immigrant clan exceed the corresponding restarted mass of the given exact solution,
we also need a lower bound on the clan's mass after birth.
In the next section, we use the augmented mass martingale to construct a size-biased measure,
show that this measure preserves the probabilities of pre-birth history events,
and establish a mass lower envelope for the newborn clan under this measure.

\section{Size biasing and single-clan mass estimates}
\label{cl:mass-estimate-section}\label{sec:clan-estimates}

Section~\ref{sec:history} established estimates for the restart drift of the given exact solution $X$ throughout the birth window.
To show that the mass of a newborn immigrant clan can exceed the corresponding restarted mass of $X$,
we now study the mass evolution of an individual clan after birth on the common probability space constructed in Section~\ref{sec:construction-coupling}.

By the resolvent mass identity, adding the immigration mass yet to be injected to the resolvent mass of a clan yields a strictly positive true martingale starting from $\varepsilon$, which we call the augmented mass martingale.
Using its normalized version as a Radon--Nikodym density process defines the size-biased measure $\mathbb Q_i$.
Under this measure, the augmented mass admits a representation as a time-changed three-dimensional Bessel process,
whose properties yield lower bounds for the clan mass.
Moreover, the augmented mass martingale is identically equal to $\varepsilon$ up to the birth time,
so size biasing preserves the probabilities of events determined before birth.
The bounded-history events obtained in the preceding section therefore remain available under the size-biased measure.

\subsection{Augmented mass and its strict positivity}

For an immigrant clan born at time $s_i$, let
\[
 B_\varepsilon(h)=\int_0^h q_i^\varepsilon(s_i+r)\,\mathrm dr
\]
denote the cumulative immigration mass injected by age $h$.
By the definition of the immigration rate in \eqref{cl:input-pulses},
$B_\varepsilon$ does not depend on the clan index $i$ and satisfies
\[
 0\le B_\varepsilon(h)\le\varepsilon,\qquad
 B_\varepsilon(h)=\varepsilon,\quad h\ge\eta_\varepsilon.
\]
The resolvent mass of the clan at age $h$ is defined by
\[
 N_i(h)=\int_0^hL_\beta(h-r)Z_{s_i+r}^i\,\mathrm dr.
\]
The resolvent mass identity expresses $N_i(h)$ as the sum of the cumulative immigration input and the clan martingale;
its finite-variation part is precisely $B_\varepsilon(h)$.
Adding the immigration mass $\varepsilon-B_\varepsilon(h)$ that has yet to be injected to $N_i(h)$ thus removes this finite-variation part.

We show that the resulting augmented mass is a true martingale and remains strictly positive throughout the short time interval.
Strict positivity ensures equivalence of the size-biased measure introduced below and allows us to use the augmented mass as a denominator in the mass comparison.

\begin{lemma}[Strict positivity and the true martingale property of the augmented mass]
\label{cl:augmented-mass}
For an immigrant clan with $s_i\le T_*$, define
\[
 \mathcal N_i(t)=\varepsilon+M_t^i,\qquad 0\le t\le T_*,
\]
and write its augmented mass at age $h$ as
\[
 n_i(h)=\mathcal N_i(s_i+h),\qquad 0\le h\le T_*-s_i.
\]
Then $\mathcal N_i$ is a strictly positive continuous true martingale on $[0,T_*]$,
and $\mathcal N_i(t)=\varepsilon$ for every $0\le t\le s_i$.

Moreover, almost surely, simultaneously for every $0\le h\le T_*-s_i$,
\begin{equation}\label{cl:augmented-identity}
 N_i(h)=B_\varepsilon(h)+M_{s_i+h}^i,\qquad
 n_i(h)=N_i(h)+\varepsilon-B_\varepsilon(h).
\end{equation}
In particular, all immigration input has been injected by age $h\ge\eta_\varepsilon$,
and hence $N_i(h)=n_i(h)$.
\end{lemma}

\begin{proof}
By Proposition~\ref{cl:finite-system}, the $i$th immigrant clan and its driving martingale vanish up to the birth time:
\[
 Z_t^i=M_t^i=0,\qquad 0\le t\le s_i.
\]
Shifting the time origin in the clan equation \eqref{cl:vector-equation} to $s_i$ therefore gives
\[
 Z_{s_i+h}^i
 =\int_0^hK(h-r)\bigl(q_i^\varepsilon(s_i+r)+\beta Z_{s_i+r}^i\bigr)
 \,\mathrm dr
 +\int_0^hK(h-r)\,\mathrm dM_{s_i+r}^i.
\]

Since $0\le Z_t^i\le Y_t^\varepsilon$, \eqref{cl:variance-sum} yields
\[
 0\le g_i(Z_t)\le\sigma^2(Y_t^\varepsilon)^p.
\]
The path continuity of $Y^\varepsilon$ then allows the quadratic variation density $g_i(Z_t)$ of the clan martingale to be localized to bounded processes by stopping times.
Thus the clan equation satisfies all the hypotheses of Lemma~\ref{an:mass}.

Applying the resolvent mass identity \eqref{an:mass-identity} to this equation and using $M_{s_i}^i=0$, we obtain
\[
 N_i(h)
 =\int_0^hL_\beta(h-r)Z_{s_i+r}^i\,\mathrm dr
 =B_\varepsilon(h)+M_{s_i+h}^i.
\]
By the definition of the augmented mass,
\[
 n_i(h)=\varepsilon+M_{s_i+h}^i
       =N_i(h)+\varepsilon-B_\varepsilon(h).
\]
This proves \eqref{cl:augmented-identity}.
Lemma~\ref{an:mass} ensures that these identities hold simultaneously for all admissible ages on a single event of full probability.

We next prove strict positivity of the augmented mass.
The positivity of the modified resolvent kernel in \eqref{an:positive-resolvent} and the nonnegativity of the clan state give, for every $0\le h\le T_*-s_i$,
\[
 N_i(h)\ge0,\qquad \varepsilon-B_\varepsilon(h)\ge0.
\]
Hence $n_i(h)\ge0$.

Before the immigration input is complete, that is, when $B_\varepsilon(h)<\varepsilon$,
\eqref{cl:augmented-identity} directly gives
\[
 n_i(h)\ge\varepsilon-B_\varepsilon(h)>0.
\]

Now suppose that the immigration input is complete, so that $B_\varepsilon(h)=\varepsilon$.
Then $n_i(h)=N_i(h)$.
If $n_i(h)=0$ at some admissible age $h$, then
\[
 N_i(h)=\int_0^hL_\beta(h-r)Z_{s_i+r}^i\,\mathrm dr=0.
\]
Since $L_\beta$ is strictly positive on $(0,h]$ and the clan state $Z^i$ is continuous and nonnegative,
this implies
\[
 Z_{s_i+r}^i=0,\qquad 0\le r\le h.
\]
As the clan also vanishes before birth, it follows that
$Z_t^i=0$ for every $0\le t\le s_i+h$.

By \eqref{cl:diagonal-coefficients}, the quadratic variation density vanishes whenever the state of the $i$th clan is zero.
Thus, along this path,
\[
 \langle M^i\rangle_{s_i+h}
 =\int_0^{s_i+h}g_i(Z_r)\,\mathrm dr=0.
\]
The Dambis--Dubins--Schwarz time-change representation of continuous local martingales implies, on a single event of full probability,
that $M_t^i=0$ at every time satisfying $\langle M^i\rangle_t=0$.
In particular, $M_{s_i+h}^i=0$.

Substitution into the resolvent mass identity gives
\[
 N_i(h)=B_\varepsilon(h)+M_{s_i+h}^i=\varepsilon>0,
\]
contradicting $N_i(h)=0$.
The augmented mass therefore remains strictly positive after the immigration input is complete.

Combining the two cases with $M_t^i=0$ before birth shows that, almost surely,
\[
 \mathcal N_i(t)>0
\]
simultaneously for every $0\le t\le T_*$.

It remains to verify the true martingale property.
By \eqref{cl:variance-sum} and Lemma~\ref{cl:uniform-moments},
\[
 \mathbb E\langle M^i\rangle_{T_*}
 =\mathbb E\int_0^{T_*}g_i(Z_r)\,\mathrm dr
 \le\sigma^2\int_0^{T_*}\mathbb E(Y_r^\varepsilon)^p\,\mathrm dr
 <\infty.
\]
Consequently, $M^i$ is a square-integrable martingale on $[0,T_*]$,
and $\mathcal N_i=\varepsilon+M^i$ is a strictly positive continuous true martingale.

Since $M^i$ vanishes before birth,
\[
 \mathcal N_i(t)=\varepsilon,\qquad 0\le t\le s_i.
\]
For $h\ge\eta_\varepsilon$, the equality $B_\varepsilon(h)=\varepsilon$
and \eqref{cl:augmented-identity} yield $N_i(h)=n_i(h)$.
\end{proof}

Lemma~\ref{cl:augmented-mass} shows that adding the immigration mass yet to be injected turns the resolvent mass, which originally contains a finite-variation term, into a strictly positive true martingale.
Since its initial value is $\varepsilon$,
\[
 \mathbb E\left[\frac{\mathcal N_i(t)}{\varepsilon}\right]=1,
 \qquad 0\le t\le T_*.
\]
The normalized process $\mathcal N_i/\varepsilon$ can therefore be used to define a size-biased measure under which to study the evolution of a single clan's mass.

\subsection{Size biasing and negative-moment estimates}

By Lemma~\ref{cl:augmented-mass}, the augmented mass $\mathcal N_i$ of each immigrant clan is a strictly positive true martingale starting from $\varepsilon$ on $[0,T_*]$.
Its normalized version defines a new probability measure that assigns greater weight to clans with larger mass.
Specifically, define the size-biased measure $\mathbb Q_i$ by
\begin{equation}\label{cl:size-biased-law}
 \frac{\mathrm d\mathbb Q_i}{\mathrm d\mathbb P}
 \bigg|_{\mathcal G_{T_*}}
 =\frac{\mathcal N_i(T_*)}{\varepsilon}.
\end{equation}
The true martingale property of $\mathcal N_i$ implies that the Radon--Nikodym density at any time $t\in[0,T_*]$ is
\[
 \frac{\mathrm d\mathbb Q_i}{\mathrm d\mathbb P}
 \bigg|_{\mathcal G_t}
 =\frac{\mathcal N_i(t)}{\varepsilon}.
\]

The $i$th immigrant clan vanishes before birth,
so its augmented mass is identically equal to $\varepsilon$ on $[0,s_i]$.
Size biasing therefore preserves the probabilities of events determined by the birth time:
\begin{equation}\label{cl:birth-law}
 \mathbb Q_i\big|_{\mathcal G_{s_i}}
 =\mathbb P\big|_{\mathcal G_{s_i}}.
\end{equation}
Indeed, for every $E\in\mathcal G_{s_i}$,
\[
 \mathbb Q_i(E)
 =\mathbb E\left[\mathbf1_E
 \frac{\mathcal N_i(s_i)}{\varepsilon}\right]
 =\mathbb P(E).
\]
In particular, for any birth time $s_i$ in the birth window,
the bounded-history event constructed in Section~\ref{sec:history} satisfies
\[
 \mathbb Q_i(E_{s_i})=\mathbb P(E_{s_i})\ge p_0.
\]
Thus, under the size-biased measure $\mathbb Q_i$, we can use both the control of the given exact solution's history before birth and the mass estimates for the newborn immigrant clan after birth.

Applying Girsanov's formula to the density process $\mathcal N_i/\varepsilon$ gives the augmented mass a positive drift under the new measure, determined by its quadratic variation density.
Using the quadratic variation as the time variable then represents the augmented mass as a time-changed three-dimensional Bessel process.

To obtain lower mass bounds in physical age from this representation,
we need to control the three-dimensional Bessel process over its entire intrinsic time interval.
Since the random clock need not have a deterministic upper bound,
the next lemma treats intrinsic times both near zero and arbitrarily large.

\begin{lemma}[An all-time lower envelope for the three-dimensional Bessel process]
\label{cl:bessel-envelope}
Let $\mathcal R$ be a three-dimensional Bessel process starting from $x\ge0$.
For any $\vartheta>1/2$, define
\[
 \mathcal B_\vartheta
 =\inf_{u>0}\frac{\mathcal R_u}{u^\vartheta\wedge1}.
\]
There exists a constant $C_\vartheta>0$, depending only on $\vartheta$, such that
\begin{equation}\label{cl:bessel-tail}
 \mathbb P_x(\mathcal B_\vartheta\le z)\le C_\vartheta z,
 \qquad z>0,\quad x\ge0.
\end{equation}
In particular, $\mathcal B_\vartheta$ is strictly positive almost surely.
Moreover, for every $0<d<1$,
\begin{equation}\label{cl:bessel-negative}
 \sup_{x\ge0}\mathbb E_x[\mathcal B_\vartheta^{-d}]<\infty.
\end{equation}
\end{lemma}

\begin{proof}
The three-dimensional Bessel process satisfies the stochastic differential equation
\[
 \mathrm d\mathcal R_u=\mathrm dB_u+\frac1{\mathcal R_u}\,\mathrm du.
\]
Since $\mathcal R_u>0$ almost surely for all $u>0$,
It\^o's formula shows that, for any fixed $u>0$,
$\mathcal R^{-1}$ is a nonnegative local martingale on $[u,\infty)$,
and hence a supermartingale.

The maximal inequality for this supermartingale gives
\[
 \mathbb P_x\left(\inf_{v\ge u}\mathcal R_v\le z\right)
 \le z\,\mathbb E_x[\mathcal R_u^{-1}].
\]
One can first apply the maximal inequality on a finite time interval and then let its right endpoint tend to infinity.

For $x>0$, the transition density of the three-dimensional Bessel process is
\[
 p_u(x,y)=\frac{y}{x\sqrt{2\pi u}}
 \left(e^{-(y-x)^2/(2u)}-e^{-(y+x)^2/(2u)}\right),
 \qquad y>0.
\]
Thus
\[
 \mathbb E_x[\mathcal R_u^{-1}]
 =\int_0^\infty\frac1y p_u(x,y)\,\mathrm dy
 =\frac{2\Phi(x/\sqrt u)-1}{x},
\]
where $\Phi$ is the standard normal distribution function.
The boundedness of the standard normal density yields
\[
 \mathbb E_x[\mathcal R_u^{-1}]
 \le\sqrt{\frac2\pi}\,u^{-1/2}.
\]
The same estimate holds for $x=0$, as follows directly from the transition density of the three-dimensional Bessel process started at zero.
Consequently, for all $x\ge0$, $u>0$ and $z>0$,
\[
 \mathbb P_x\left(\inf_{v\ge u}\mathcal R_v\le z\right)
 \le\sqrt{\frac2\pi}\,zu^{-1/2}.
\]

To control $\mathcal B_\vartheta$, decompose the intrinsic time interval $(0,1]$ into the dyadic intervals $[2^{-j-1},2^{-j}]$, $j\ge0$.
If some time $u$ in one of these intervals satisfies $\mathcal R_u\le zu^\vartheta$, then
\[
 \inf_{v\ge2^{-j-1}}\mathcal R_v\le z2^{-j\vartheta}.
\]
For $u\ge1$, we have $u^\vartheta\wedge1=1$,
so it suffices to control the infimum of the Bessel process after time $1$.

The union bound and the preceding supermartingale estimate give
\[
\begin{aligned}
 \mathbb P_x(\mathcal B_\vartheta<z)
 &\le\mathbb P_x\left(\inf_{u\ge1}\mathcal R_u\le z\right)
 +\sum_{j=0}^\infty
 \mathbb P_x\left(\inf_{u\ge2^{-j-1}}\mathcal R_u
 \le z2^{-j\vartheta}\right)\\
 &\le Cz\left(1+\sum_{j=0}^\infty
 2^{-j(\vartheta-1/2)}\right).
\end{aligned}
\]
The series on the right converges because $\vartheta>1/2$.
Replacing $z$ by $z+\epsilon$ and letting $\epsilon\downarrow0$ proves \eqref{cl:bessel-tail}.

Letting $z\downarrow0$ gives $\mathbb P_x(\mathcal B_\vartheta=0)=0$.
The tail integration formula further yields, for every $0<d<1$,
\[
\begin{aligned}
 \mathbb E_x[\mathcal B_\vartheta^{-d}]
 &=d\int_0^\infty z^{-d-1}
 \mathbb P_x(\mathcal B_\vartheta<z)\,\mathrm dz\\
 &\le dC_\vartheta\int_0^1z^{-d}\,\mathrm dz
 +d\int_1^\infty z^{-d-1}\,\mathrm dz\\
 &=\frac{dC_\vartheta}{1-d}+1.
\end{aligned}
\]
Since the right-hand side is independent of the initial value $x$,
this proves \eqref{cl:bessel-negative}.
\end{proof}

Lemma~\ref{cl:bessel-envelope} gives a random lower bound for the three-dimensional Bessel process over all intrinsic times.
To turn this bound into a lower bound for the single-clan mass in physical age,
we also need a quantitative relation between the clan state and the random clock.

By the variance allocation formula \eqref{cl:diagonal-coefficients},
when $p\ge1$, the inequality $Y^\varepsilon\ge Z^i$ yields
\[
 g_i(Z_t)=\sigma^2(Y_t^\varepsilon)^{p-1}Z_t^i
 \ge\sigma^2(Z_t^i)^p.
\]
When $0<p<1$, on a time interval where the total state does not exceed $R$,
\[
 g_i(Z_t)\ge\sigma^2R^{p-1}Z_t^i.
\]
Both cases therefore reduce to a variance lower bound of the form
\[
 g_h\ge cZ_h^r,\qquad 1\le r<2.
\]
The next proposition establishes negative-moment estimates for the augmented mass under this general assumption.
The variance density may depend on the entire immigrant clan system,
so the proposition allows the state of a clan to interact with the other clans,
and the variance lower bound need only hold before a stopping time.

\begin{proposition}[Killed negative-moment estimates for the resolvent mass]
\label{cl:killed-negative-moments}
Let $1\le r<2$ and $c>0$, and define
\begin{equation}\label{cl:mass-exponents}
 \rho_r=\frac{1-r(1-a)}{2-r},\qquad
 \chi_r=\frac{2a-1}{2-r}.
\end{equation}
Fix $H_*\le T_*$.
In the age filtration $(\mathcal H_h)_{0\le h\le H_*}$,
let $Z$ be a continuous nonnegative adapted process and $M$ a continuous local martingale starting from zero, with
\begin{equation}\label{cl:abstract-mass-identity}
 N_h=(L_\beta*Z)(h)=Q_h+M_h,\qquad
 Q_h=\int_0^h q(u)\,\mathrm du,
\end{equation}
where $q$ is a nonnegative deterministic input function supported on $[0,\eta]$,
with total input mass $\varepsilon>0$, and $0<\eta<H_*$.

Assume that the augmented mass $n_h=\varepsilon+M_h$ is a true martingale.
By \eqref{an:positive-resolvent},
\[
 n_h=N_h+\varepsilon-Q_h\ge0.
\]
Let $\zeta$ be a stopping time for the age filtration, and suppose that
\[
 \mathrm d\langle M\rangle_h=g_h\,\mathrm dh,\qquad
 g_h\ge cZ_h^r,\quad h<\zeta.
\]
Define the size-biased measure $\mathbb Q$ using the terminal density $n_{H_*}/\varepsilon$.

Then, for every $0<\nu<1-r/2$, there exists a constant $C>0$ depending only on $a,r,\beta,T_*,\nu$ such that
\begin{equation}\label{cl:killed-negative-bound}
 \mathbb E_{\mathbb Q}
 \left[n_t^{-\nu}\mathbf1_{\{t<\zeta\}}\mid\mathcal H_0\right]
 \le Cc^{-\nu/(2-r)}t^{-\rho_r\nu}
 \mathbf1_{\{\zeta>0\}},
 \qquad 2\eta\le t\le H_*.
\end{equation}
The constant is independent of the initial mass $\varepsilon$, the width $\eta$ and shape of the input pulse,
and the adapted process $g$ satisfying the stated variance lower bound.
\end{proposition}

\begin{proof}
We begin with the Bessel time-change representation of the augmented mass under size biasing.

Since $n$ is a nonnegative true martingale, it is absorbed upon hitting zero.
Any path that reaches zero during the observation interval therefore has terminal density $n_{H_*}/\varepsilon$ equal to zero.
By the definition of the size-biased measure,
$\mathbb Q$-almost surely, $n_h>0$ simultaneously for all $0\le h\le H_*$.

Girsanov's formula for continuous martingales, applied to the density process $n/\varepsilon$, shows that
\[
 \widetilde M_h=M_h-\int_0^h\frac{g_u}{n_u}\,\mathrm du
\]
is a continuous local martingale under $\mathbb Q$.
This formula is first established on intervals where $n$ is bounded away from zero and the quadratic variation is bounded,
and then extended to the entire observation interval by localization.
The augmented mass therefore satisfies
\[
 \mathrm dn_h=\mathrm d\widetilde M_h+\frac{g_h}{n_h}\,\mathrm dh,
 \qquad
 \mathrm d\langle\widetilde M\rangle_h=g_h\,\mathrm dh.
\]

Define the random clock by
\[
 \mathcal A_h=\langle\widetilde M\rangle_h=\int_0^h g_u\,\mathrm du.
\]
The Dambis--Dubins--Schwarz time-change theorem gives a Brownian motion $B$ in intrinsic time such that
\[
 \widetilde M_h=B_{\mathcal A_h}.
\]
Applying the corresponding time change to the finite-variation part gives
\[
 n_h=\varepsilon+B_{\mathcal A_h}
 +\int_0^h\frac1{n_u}\,\mathrm d\mathcal A_u.
\]
On any interval where $\mathcal A$ is constant, both $\widetilde M$ and the finite-variation part are constant,
and hence so is $n$.
Changing variables with the generalized inverse of the random clock, we obtain
\begin{equation}\label{cl:bessel-clock}
 n_h=\mathcal R_{\mathcal A_h},\qquad
 \mathrm d\mathcal R_u=\mathrm dB_u+\mathcal R_u^{-1}\,\mathrm du,
 \qquad \mathcal R_0=\varepsilon.
\end{equation}
Thus $\mathcal R$ is a three-dimensional Bessel process starting from $\varepsilon$.

Since the terminal clock $\mathcal A_{H_*}$ may be finite,
we may, if necessary, extend the driving Brownian motion in intrinsic time on an enlarged probability space under $\mathbb Q$.
Uniqueness for the three-dimensional Bessel equation then extends $\mathcal R$ to all of $[0,\infty)$.
This extension preserves the random variables on the original observation interval and their joint distribution.
For time changes of continuous local martingales and properties of Bessel processes, see~\cite{RY}.

We next consider a variance lower-bound coefficient $c=1$, observation age $1$, and pulse width $\eta\le1/2$,
assuming also a fixed upper bound on the absolute value of the drift parameter.
A suitable scaling of time and amplitude will reduce the general case to this one.

Since $\nu<1-r/2$, we can choose
\[
 \frac12<\vartheta<\frac{1-\nu}{r}.
\]
In particular, $r\vartheta<1$ and $\nu/(1-r\vartheta)<1$.
Let
\[
 \mathcal B_\vartheta
 =\inf_{u>0}\frac{\mathcal R_u}{u^\vartheta\wedge1}
\]
be the all-time lower envelope of the three-dimensional Bessel process in \eqref{cl:bessel-clock}.
By Lemma~\ref{cl:bessel-envelope}, $\mathcal B_\vartheta$ is strictly positive almost surely,
and its negative moments of order less than one are bounded uniformly in the initial value.

All the following pathwise estimates are restricted to the event $\{1<\zeta\}$.
If $\mathcal A_1\ge1$, the definition of the Bessel lower envelope directly yields
\[
 n_1=\mathcal R_{\mathcal A_1}\ge\mathcal B_\vartheta.
\]

If $\mathcal A_1<1$, the random clock is nondecreasing, so for every $0\le u\le1$,
\[
 n_u=\mathcal R_{\mathcal A_u}
 \ge\mathcal B_\vartheta\mathcal A_u^\vartheta.
\]
To estimate $\mathcal A_u$ further, the variance lower bound $g_v\ge Z_v^r$ gives
\[
 \int_0^uZ_v^r\,\mathrm dv\le\mathcal A_u,\qquad 0\le u\le1.
\]

On the other hand, the convolution representation of the actual mass and Tonelli's theorem give
\[
 \int_0^uN_v\,\mathrm dv
 =\int_0^uZ_w\int_0^{u-w}L_\beta(v)\,\mathrm dv\,\mathrm dw.
\]
Since $L_\beta=L-\beta$, for $0<u\le1$,
\[
 \int_0^{u-w}L_\beta(v)\,\mathrm dv
 \le\frac{u^{1-a}}{\Gamma(2-a)}+\beta_-u
 \le Cu^{1-a},
\]
where $\beta_-=\max\{-\beta,0\}$.
H\"older's inequality and the lower bound for the random clock yield
\[
 \int_0^uZ_v\,\mathrm dv
 \le u^{1-1/r}
 \left(\int_0^uZ_v^r\,\mathrm dv\right)^{1/r}
 \le u^{1-1/r}\mathcal A_u^{1/r}.
\]
For $r=1$, this inequality follows directly from the variance lower bound.
Consequently,
\begin{equation}\label{cl:mass-clock-integral}
 \int_0^uN_v\,\mathrm dv
 \le Cu^d\mathcal A_u^{1/r},
 \qquad d=2-a-\frac1r\in(0,1),\quad 0<u\le1.
\end{equation}

All immigration input has been injected by age $\eta$, so $n_u=N_u$ for $u\ge\eta$.
We can therefore combine the lower bound for the augmented mass provided by the Bessel lower envelope with \eqref{cl:mass-clock-integral}.
Define
\[
 F(u)=\int_\eta^u\mathcal A_v^\vartheta\,\mathrm dv,
 \qquad \eta\le u\le1.
\]
The two preceding estimates give
\begin{equation}\label{cl:clock-inequality}
 \mathcal B_\vartheta F(u)
 \le\int_\eta^uN_v\,\mathrm dv
 \le Cu^d\mathcal A_u^{1/r},
 \qquad \eta\le u\le1.
\end{equation}

On the event under consideration, before the stopping time, we necessarily have $\mathcal A_\eta>0$.
Otherwise the variance lower bound would imply
\[
 \int_0^\eta Z_v^r\,\mathrm dv=0.
\]
The nonnegativity and continuity of $Z$ would then give $Z_v=0$ for every $0\le v\le\eta$,
and hence $N_\eta=0$.
But all input has been injected at age $\eta$, so $N_\eta=n_\eta>0$, a contradiction.
Thus $F(u)>0$ for every $u>\eta$.

By \eqref{cl:clock-inequality},
\[
 \mathcal A_u^{1/r}
 \ge\frac{\mathcal B_\vartheta}{C}u^{-d}F(u).
\]
Together with $F'(u)=\mathcal A_u^\vartheta$, this yields the differential inequality
\[
 F'(u)\ge
 \left(\frac{\mathcal B_\vartheta}{C}\right)^{r\vartheta}
 u^{-dr\vartheta}F(u)^{r\vartheta}.
\]
Since $F(u)>0$ and $r\vartheta<1$,
dividing by $F(u)^{r\vartheta}$ and integrating over $[\eta+\epsilon,1]$ gives
\[
\begin{aligned}
 F(1)^{1-r\vartheta}-F(\eta+\epsilon)^{1-r\vartheta}
 \ge{}&(1-r\vartheta)
 \left(\frac{\mathcal B_\vartheta}{C}\right)^{r\vartheta}
 \int_{\eta+\epsilon}^1u^{-dr\vartheta}\,\mathrm du.
\end{aligned}
\]
Letting $\epsilon\downarrow0$, using $F(\eta)=0$, and restricting the integral to $[1/2,1]$, we obtain
\[
 F(1)^{1-r\vartheta}
 \ge(1-r\vartheta)
 \left(\frac{\mathcal B_\vartheta}{C}\right)^{r\vartheta}
 \int_{1/2}^1u^{-dr\vartheta}\,\mathrm du
 \ge c_0\mathcal B_\vartheta^{r\vartheta}.
\]
Here $c_0>0$ is independent of $\eta$. Hence
\[
 F(1)\ge c_1\mathcal B_\vartheta^{r\vartheta/(1-r\vartheta)}.
\]
Substituting this into \eqref{cl:clock-inequality} gives
\[
 \mathcal A_1^{1/r}\ge C^{-1}\mathcal B_\vartheta F(1)
 \ge c_2\mathcal B_\vartheta^{1/(1-r\vartheta)}.
\]
Thus
\[
 \mathcal A_1\ge c_3\mathcal B_\vartheta^{r/(1-r\vartheta)}.
\]
Using the Bessel lower envelope once more, on $\{\mathcal A_1<1,\ 1<\zeta\}$ we have
\[
 n_1\ge\mathcal B_\vartheta\mathcal A_1^\vartheta
 \ge c_4\mathcal B_\vartheta^{1/(1-r\vartheta)}.
\]

Combining this with the estimate for $\mathcal A_1\ge1$, we obtain
\[
 n_1^{-\nu}\mathbf1_{\{1<\zeta\}}
 \le\mathcal B_\vartheta^{-\nu}
 +C\mathcal B_\vartheta^{-\nu/(1-r\vartheta)}.
\]
The choice of $\vartheta$ ensures that
\[
 0<\nu<1,\qquad 0<\frac{\nu}{1-r\vartheta}<1.
\]
The negative-moment estimate in Lemma~\ref{cl:bessel-envelope} therefore gives
\begin{equation}\label{cl:unit-negative-bound}
 \mathbb E_{\mathbb Q}
 \left[n_1^{-\nu}\mathbf1_{\{1<\zeta\}}\right]\le C.
\end{equation}
The constant is independent of the initial mass $\varepsilon$, the pulse width $\eta$,
and the particular form of the variance density.

These pathwise estimates use the variance lower bound only on the event that the stopping time has not occurred.
When taking expectations, we use the negative-moment estimates for the three-dimensional Bessel process under the full size-biased measure $\mathbb Q$.

We now extend \eqref{cl:unit-negative-bound} by scaling to an arbitrary variance lower-bound coefficient $c>0$ and observation age $t\ge2\eta$.
Set
\[
 d_c=c^{1/(2-r)}.
\]
For $0\le u\le1$, define the rescaled augmented mass and state process by
\[
 \widetilde n_u=d_c^{-1}t^{-\rho_r}n_{tu},\qquad
 \widetilde Z_u=d_c^{-1}t^{-\chi_r}Z_{tu},
\]
where $\rho_r$ and $\chi_r$ are given by \eqref{cl:mass-exponents}.
Write
\[
 \widetilde\varepsilon=d_c^{-1}t^{-\rho_r}\varepsilon,\qquad
 \widetilde\eta=\frac{\eta}{t},\qquad
 \widetilde\zeta=\frac{\zeta}{t}.
\]
Since $t\ge2\eta$, we have $\widetilde\eta\le1/2$.

We explain how the choice of the scaling exponents $\rho_r$ and $\chi_r$ preserves the form of both the mass identity and the variance lower bound.
By \eqref{cl:mass-exponents},
\[
 \rho_r=\chi_r+1-a,\qquad 2\rho_r=1+r\chi_r.
\]
The first identity preserves the scaling relation for the mass convolution,
and the second gives a variance lower bound with coefficient one after rescaling.

Indeed, using $L_\beta(t)=L(t)-\beta$ and the homogeneity of the fractional kernel, we have
\[
 L_\beta(tu)=t^{-a}L_{\widetilde\beta}(u),
 \qquad \widetilde\beta=\beta t^a.
\]
Thus
\[
\begin{aligned}
 N_{tu}
 &=\int_0^{tu}L_\beta(tu-v)Z_v\,\mathrm dv\\
 &=d_ct^{\chi_r+1-a}
 \int_0^uL_{\widetilde\beta}(u-w)\widetilde Z_w\,\mathrm dw\\
 &=d_ct^{\rho_r}
 (L_{\widetilde\beta}*\widetilde Z)(u).
\end{aligned}
\]
Define
\[
 \widetilde N_u=d_c^{-1}t^{-\rho_r}N_{tu},\qquad
 \widetilde M_u=d_c^{-1}t^{-\rho_r}M_{tu},\qquad
 \widetilde Q_u=d_c^{-1}t^{-\rho_r}Q_{tu}.
\]
The rescaled mass identity is then
\[
 \widetilde N_u
 =(L_{\widetilde\beta}*\widetilde Z)(u)
 =\widetilde Q_u+\widetilde M_u,
 \qquad
 \widetilde n_u=\widetilde\varepsilon+\widetilde M_u.
\]
The input of $\widetilde Q$ is complete by age $\widetilde\eta$,
and its total input mass is $\widetilde\varepsilon$.

The scaling of quadratic variation gives
\[
 \mathrm d\langle\widetilde M\rangle_u
 =d_c^{-2}t^{1-2\rho_r}g_{tu}\,\mathrm du.
\]
Denote the rescaled variance density by $\widetilde g_u$.
For $u<\widetilde\zeta$, the original variance lower bound yields
\[
\begin{aligned}
 \widetilde g_u
 &\ge d_c^{-2}t^{1-2\rho_r}cZ_{tu}^r\\
 &=cd_c^{r-2}t^{1-2\rho_r+r\chi_r}\widetilde Z_u^r\\
 &=\widetilde Z_u^r,
\end{aligned}
\]
where the last equality uses $d_c=c^{1/(2-r)}$ and $2\rho_r=1+r\chi_r$.
Thus the rescaled variance lower-bound coefficient is exactly one.

Moreover, since $t\le T_*$, the rescaled drift parameter satisfies
\[
 |\widetilde\beta|\le|\beta|T_*^a.
\]
By \eqref{an:positive-resolvent} and the scaling relation for the kernel,
$L_{\widetilde\beta}$ remains strictly positive on $(0,1]$.
The rescaled processes therefore satisfy all the conditions for observation age one.

Since the augmented mass is a true martingale,
the density of the original size-biased measure at observation age $t$ satisfies
\[
 \frac{\mathrm d\mathbb Q}{\mathrm d\mathbb P}
 \bigg|_{\mathcal H_t}
 =\frac{n_t}{\varepsilon}
 =\frac{\widetilde n_1}{\widetilde\varepsilon}.
\]
The scaling of amplitude and time thus preserves the size-biased measure on the corresponding observation interval.
Applying \eqref{cl:unit-negative-bound} to the rescaled processes gives
\[
 \mathbb E_{\mathbb Q}
 \left[\widetilde n_1^{-\nu}
 \mathbf1_{\{1<\widetilde\zeta\}}\right]\le C.
\]
Using $n_t=d_ct^{\rho_r}\widetilde n_1$ and $\{1<\widetilde\zeta\}=\{t<\zeta\}$, we obtain
\[
\begin{aligned}
 \mathbb E_{\mathbb Q}
 \left[n_t^{-\nu}\mathbf1_{\{t<\zeta\}}\right]
 &=d_c^{-\nu}t^{-\rho_r\nu}
 \mathbb E_{\mathbb Q}
 \left[\widetilde n_1^{-\nu}
 \mathbf1_{\{1<\widetilde\zeta\}}\right]\\
 &\le Cc^{-\nu/(2-r)}t^{-\rho_r\nu}.
\end{aligned}
\]

To combine this estimate with the history events determined before birth,
we need its conditional version given the information $\mathcal H_0$ at age zero.

For any event $A\in\mathcal H_0$ with $\mathbb P(A)>0$,
the original martingale properties, mass identity and quadratic variation relation remain valid under the conditional probability measure $\mathbb P(\cdot\mid A)$,
and the initial mass is still the deterministic value $\varepsilon$.
On the other hand, the true martingale property of $n$ and $n_0=\varepsilon$ give
\[
 \mathbb Q(A)
 =\mathbb E_{\mathbb P}\left[
 \mathbf1_A\frac{n_{H_*}}{\varepsilon}\right]
 =\mathbb P(A).
\]
Thus $\mathbb Q$ and $\mathbb P$ agree on $\mathcal H_0$,
and the conditional probability measure $\mathbb Q(\cdot\mid A)$ is again defined relative to $\mathbb P(\cdot\mid A)$ by the terminal density $n_{H_*}/\varepsilon$.

The constants in the preceding negative-moment estimates are independent of the initial information,
so the same argument applies under these conditional probability measures.
Since $\zeta$ is a stopping time, the event $\{\zeta>0\}$ belongs to $\mathcal H_0$.
Applying the negative-moment estimate on $A\cap\{\zeta>0\}$ gives
\[
 \mathbb E_{\mathbb Q}
 \left[n_t^{-\nu}\mathbf1_{\{t<\zeta\}}\mathbf1_A\right]
 \le Cc^{-\nu/(2-r)}t^{-\rho_r\nu}
 \mathbb Q(A\cap\{\zeta>0\}).
\]
This inequality also holds trivially when $\mathbb Q(A\cap\{\zeta>0\})=0$.

The definition of conditional expectation and the arbitrariness of $A\in\mathcal H_0$ now give the conditional negative-moment estimate \eqref{cl:killed-negative-bound}.
\end{proof}

Proposition~\ref{cl:killed-negative-moments} shows that, under the size-biased measure,
a suitable power-function lower bound for the single-clan variance before a stopping time yields a negative-moment estimate independent of the initial immigration mass.
The exponent $\rho_r$ describes the growth scale of the augmented mass in physical age.

For the immigrant clan system considered here, setting
\[
 r=\max\{1,p\},\qquad c=\sigma^2R^{\min\{p-1,0\}},
\]
allows Proposition~\ref{cl:killed-negative-moments} to be applied to the mass of an individual clan while the total state does not exceed $R$.
The strictly subcritical condition $0<p<1/a$ gives
\[
 ar<1,\qquad
 1-\rho_r=\frac{1-ar}{2-r}>0.
\]
An exponent strictly between $\rho_r$ and $1$ can therefore be chosen to construct a lower envelope for the clan mass as a function of age.

The negative-moment estimates obtained so far concern each fixed observation age.
To control the mass ratio over an entire age interval in the subsequent mass comparison,
we must extend the fixed-time estimates to continuous time intervals.
The next subsection uses the supermartingale property of a negative power of the augmented mass under the size-biased measure to establish such a lower envelope.

\subsection{A mass lower envelope over an entire age interval}

Proposition~\ref{cl:killed-negative-moments} gives negative-moment estimates at fixed ages under the size-biased measure.
The subsequent mass-ratio comparison, however, requires a lower bound for the single-clan mass throughout an age interval.
We obtain this by using the supermartingale property of a negative power of the augmented mass to extend the fixed-time estimates to continuous time intervals.

For $R\ge1$, define the stopping time in the common filtration $(\mathcal G_t)$ by
\[
 \tau_R=\inf\{t\in[0,T_*]:Y_t^\varepsilon\ge R
 \ \text{or}\ X_t\ge R\},
 \qquad \inf\varnothing=\infty.
\]
Before $\tau_R$, the states of both the given exact solution and the immigration approximation are bounded by $R$.
To treat the different variance exponents within the same estimates, write
\begin{equation}\label{cl:effective-exponent}
 r=\max\{1,p\},\qquad c_R=\sigma^2R^{\min\{p-1,0\}},
 \qquad \rho=\rho_r=\frac{1-r(1-a)}{2-r}.
\end{equation}
By the definition of the single-clan variance in \eqref{cl:diagonal-coefficients},
when $p\ge1$, the inequality $Y_t^\varepsilon\ge Z_t^i$ gives
\[
 g_i(Z_t)=\sigma^2(Y_t^\varepsilon)^{p-1}Z_t^i
 \ge\sigma^2(Z_t^i)^p.
\]
When $0<p<1$, for $t<\tau_R$ we use $Y_t^\varepsilon<R$ to obtain
\[
 g_i(Z_t)=\sigma^2(Y_t^\varepsilon)^{p-1}Z_t^i
 \ge\sigma^2R^{p-1}Z_t^i,
\]
where the variance coefficient is defined to be zero when the total state is zero.
Thus in both cases,
\begin{equation}\label{cl:effective-variance-bound}
 g_i(Z_t)\ge c_R(Z_t^i)^r,\qquad t<\tau_R.
\end{equation}
At the same time, \eqref{cl:variance-sum} gives $g_i(Z_t)\le\sigma^2R^p$ before the stopping time.

The condition $0<p<1/a$ ensures that $ar<1$.
By the definition of $\rho$,
\[
 1-\rho=\frac{1-ar}{2-r}>0.
\]
We can therefore choose $q$ with $\rho<q<1$.
We show that, under the size-biased measure and for sufficiently small observation age $\delta$,
the augmented mass of an individual clan stays above $h^q$ throughout the age interval $[h_\varepsilon,\delta]$ with high probability,
where, as before, $h_\varepsilon=2\eta_\varepsilon=2\varepsilon^2$.

\begin{corollary}[A conditional mass lower envelope before the stopping time]
\label{cl:lower-envelope}
Let $r,c_R,\rho$ be as in \eqref{cl:effective-exponent},
and fix $0<\nu<1-r/2$ and $\rho<q<1$.
For an immigrant clan born at $s_i\le T_*$ and $h_\varepsilon\le t\le T_*-s_i$,
\begin{equation}\label{cl:clan-negative-bound}
 \mathbb E_{\mathbb Q_i}
 \left[n_i(t)^{-\nu}\mathbf1_{\{\tau_R>s_i+t\}}
 \mid\mathcal G_{s_i}\right]
 \le Cc_R^{-\nu/(2-r)}t^{-\rho\nu}
 \mathbf1_{\{\tau_R>s_i\}}.
\end{equation}

Moreover, if $h_\varepsilon\le\delta\le T_*-s_i$, then
\begin{equation}\label{cl:lower-envelope-bound}
\begin{aligned}
 &\mathbb Q_i\left(
 \exists h\in[h_\varepsilon,\delta]:
 s_i+h<\tau_R,\ n_i(h)\le h^q
 \,\middle|\,\mathcal G_{s_i}\right)\\
 &\qquad\le Cc_R^{-\nu/(2-r)}
 \delta^{(q-\rho)\nu}\mathbf1_{\{\tau_R>s_i\}}.
\end{aligned}
\end{equation}
The constant is independent of $R,\varepsilon$, the number of immigrant clans,
the particular birth time and the pre-birth history.
The dependence on the truncation level $R$ is entirely contained in the factor $c_R^{-\nu/(2-r)}$.
\end{corollary}

\begin{proof}
In the age filtration $\mathcal H_h^i=\mathcal G_{s_i+h}$ of the $i$th immigrant clan, define
\[
 \zeta_i=(\tau_R-s_i)^+.
\]
By Lemma~\ref{cl:augmented-mass}, the augmented mass $n_i$ is a strictly positive true martingale starting from $\varepsilon$ and satisfies the resolvent mass identity \eqref{cl:augmented-identity}.
Together with the variance lower bound \eqref{cl:effective-variance-bound} before the stopping time,
Proposition~\ref{cl:killed-negative-moments} applied to the clan mass gives \eqref{cl:clan-negative-bound}.

To extend the fixed-time negative-moment estimate to the whole age interval,
we show that the negative power of the augmented mass is a supermartingale under the size-biased measure.
For brevity, write $n_h=n_i(h)$.
The definition of the size-biased measure, Bayes' formula and the true martingale property of $n$ give, for any $0\le u<v\le T_*-s_i$,
\[
 \mathbb E_{\mathbb Q_i}[n_v^{-\nu}\mid\mathcal H_u^i]
 =\frac{\mathbb E_{\mathbb P}[n_v^{1-\nu}\mid\mathcal H_u^i]}{n_u}.
\]
Since $0<\nu<1$, the function $x\mapsto x^{1-\nu}$ is concave.
Conditional Jensen's inequality yields
\[
 \mathbb E_{\mathbb P}[n_v^{1-\nu}\mid\mathcal H_u^i]
 \le\left(\mathbb E_{\mathbb P}[n_v\mid\mathcal H_u^i]\right)^{1-\nu}
 =n_u^{1-\nu}.
\]
Hence
\[
 \mathbb E_{\mathbb Q_i}[n_v^{-\nu}\mid\mathcal H_u^i]
 \le n_u^{-\nu}.
\]
In particular, $\mathbb E_{\mathbb Q_i}[n_h^{-\nu}]\le\varepsilon^{-\nu}<\infty$,
so $n^{-\nu}$ is a nonnegative supermartingale with respect to the age filtration.

To include the state truncation, define
\[
 V_h=n_h^{-\nu}\mathbf1_{\{h<\zeta_i\}}.
\]
Since $\{u<\zeta_i\}\in\mathcal H_u^i$ and $\{v<\zeta_i\}\subseteq\{u<\zeta_i\}$,
\[
\begin{aligned}
 \mathbb E_{\mathbb Q_i}[V_v\mid\mathcal H_u^i]
 &=\mathbf1_{\{u<\zeta_i\}}
 \mathbb E_{\mathbb Q_i}
 \left[n_v^{-\nu}\mathbf1_{\{v<\zeta_i\}}\mid\mathcal H_u^i\right]\\
 &\le\mathbf1_{\{u<\zeta_i\}}
 \mathbb E_{\mathbb Q_i}[n_v^{-\nu}\mid\mathcal H_u^i]\\
 &\le n_u^{-\nu}\mathbf1_{\{u<\zeta_i\}}=V_u.
\end{aligned}
\]
Thus $V$ remains a nonnegative supermartingale.
It is continuous before the stopping time, equals zero at the stopping time and remains zero thereafter;
hence its paths are right-continuous with left limits.

To control the mass over the whole age interval,
take the dyadic age grid
\[
 h_j=2^jh_\varepsilon,\qquad j\ge0,\quad h_j\le\delta,
\]
and decompose $[h_\varepsilon,\delta]$ into finitely many intervals
\[
 I_j=[h_j,\min\{2h_j,\delta\}].
\]
If an interval $I_j$ contains an age $h<\zeta_i$ such that $n_h\le h^q$, then
\[
 V_h=n_h^{-\nu}\ge h^{-q\nu}\ge(2h_j)^{-q\nu}.
\]
Therefore
\[
 \{\exists h\in I_j:h<\zeta_i,\ n_h\le h^q\}
 \subseteq\left\{\sup_{h\in I_j}V_h\ge(2h_j)^{-q\nu}\right\}.
\]

The conditional maximal inequality for the nonnegative supermartingale $V$ on $I_j$ gives
\[
 \mathbb Q_i\left(\sup_{h\in I_j}V_h\ge(2h_j)^{-q\nu}
 \,\middle|\,\mathcal H_{h_j}^i\right)
 \le(2h_j)^{q\nu}V_{h_j}.
\]
The tower property of conditional expectation and \eqref{cl:clan-negative-bound} then yield
\[
\begin{aligned}
 &\mathbb Q_i\left(
 \exists h\in I_j:h<\zeta_i,\ n_h\le h^q
 \,\middle|\,\mathcal G_{s_i}\right)\\
 &\quad\le(2h_j)^{q\nu}
 \mathbb E_{\mathbb Q_i}[V_{h_j}\mid\mathcal G_{s_i}]\\
 &\quad\le Cc_R^{-\nu/(2-r)}
 h_j^{(q-\rho)\nu}\mathbf1_{\{\tau_R>s_i\}}.
\end{aligned}
\]
Since $q>\rho$, the exponent $(q-\rho)\nu$ is strictly positive.
Summing over all dyadic intervals with $h_j\le\delta$ and using
\[
 \sum_{h_j\le\delta}h_j^{(q-\rho)\nu}
 \le\frac{\delta^{(q-\rho)\nu}}{1-2^{-(q-\rho)\nu}},
\]
we obtain
\[
\begin{aligned}
 &\mathbb Q_i\left(
 \exists h\in[h_\varepsilon,\delta]:
 s_i+h<\tau_R,\ n_i(h)\le h^q
 \,\middle|\,\mathcal G_{s_i}\right)
 \le Cc_R^{-\nu/(2-r)}
 \delta^{(q-\rho)\nu}\mathbf1_{\{\tau_R>s_i\}}.
\end{aligned}
\]
This proves \eqref{cl:lower-envelope-bound}.
\end{proof}

Corollary~\ref{cl:lower-envelope} extends the fixed-time estimate for the single-clan mass to an entire age interval.
When $0<p<1$, the factor depending on the truncation level is
\[
 c_R^{-\nu/(2-r)}=\sigma^{-2\nu}R^{(1-p)\nu};
\]
when $p\ge1$, we have $c_R=\sigma^2$, so this factor is independent of $R$.
This explicit dependence will be used below when choosing the truncation level and observation age.

Since \eqref{cl:lower-envelope-bound} is a conditional probability estimate given the information $\mathcal G_{s_i}$ at birth,
it applies directly to the bounded-history events $E_{s_i}$ constructed in Section~\ref{sec:history}.
Together with \eqref{cl:birth-law}, it shows that size biasing preserves the probabilities of the pre-birth history events while providing a lower bound for the clan mass after birth.
On these events, the restart drift of the given exact solution is at most $H_0$,
and the augmented mass of the newborn immigrant clan is at least $h^q$ throughout the relevant age interval.
On the bounded-history event, the restart drift is bounded
by $H_0$. Before the relevant stopping times, the lower
envelope of the augmented clan mass yields
\[
 H_0\int_{h_\varepsilon}^{\delta}h^{-q}\,\mathrm dh
 \le \frac{H_0}{1-q}\delta^{1-q}.
\]
Since $q<1$, this bound tends to zero as $\delta\downarrow0$.
The contribution of the initial pulse layer
$[0,h_\varepsilon]$ is controlled separately under size biasing
in Section~\ref{co:separation-section}.
Since $q<1$, this integral is finite near age zero and tends to zero as $\delta\downarrow0$.

The choice of exponents also identifies the role of strict subcriticality in the proof.
When $0<p\le1$, we have $r=1$ and hence $\rho=a<1$.
In particular, in the square-root case $p=1$,
the single-clan variance is $\sigma^2Z_t^i$ and $c_R=\sigma^2$,
so these mass estimates are independent of the truncation level.

When $1<p<1/a$, we have $r=p$, and the corresponding mass exponent satisfies
\[
 1-\rho=\frac{1-ap}{2-p}>0.
\]
This allows the comparison exponent $q$ to be chosen in $(\rho,1)$.
At the same time, the absorption-exponent interval required by the history test in Section~\ref{sec:history},
\[
 \max\left\{1+a,\frac2p\right\}
 <\kappa<\frac{2(1+a)}{1+ap},
\]
is nonempty because $ap<1$.

At $ap=1$, the mass exponent $\rho$ reaches one,
and the absorption-exponent interval becomes empty.
Thus both the history control and the mass comparison in this paper rely on the strictly subcritical condition $ap<1$.

\section{Mass comparison and quantitative pathwise separation}
\label{co:separation-section}\label{sec:separation}

Section~\ref{sec:history} controls the restart drift of the given exact
solution $X$, and Section~\ref{cl:mass-estimate-section} establishes a
lower envelope for a single clan's mass under size biasing.
We now combine these estimates within the common filtration
$(\mathcal G_t)$ to compare a newborn clan's mass with the mass of $X$
measured from the same birth time.
Bounds on the probabilities of single-clan success events and their
pairwise intersections will give a mass gap between $Y^\varepsilon$ and
$X$ that persists as $\varepsilon\downarrow0$.

\subsection{Ratio estimates under size biasing}

Fix a birth window $0<s_0<s_1<T_*$ and choose $0<\delta_0\le1$ such that
$s_1+\delta_0<T_*$.
Lemma~\ref{an:history} gives constants $R_0,H_0,p_0>0$, independent of
the birth time and the choice of weak solution, such that
\begin{equation}\label{co:history-events}
 E_s=\{J_s\le R_0\}\in\mathcal G_s,\qquad
 \inf_{s\in[s_0,s_1]}\mathbb P(E_s)\ge p_0.
\end{equation}
By Lemma~\ref{an:restart}, the restarted mass of the exact solution satisfies
\begin{equation}\label{co:restart-mass}
 V_s(h)=\int_0^h j_s(u)\,\mathrm du+M^X_{s+h}-M^X_s.
\end{equation}
On $E_s$, its drift satisfies
\begin{equation}\label{co:restart-drift}
 0\le j_s(h)\le H_0,\qquad 0<h\le\delta_0.
\end{equation}
The constants $R_0,H_0,p_0$ are fixed before the state cutoff level is
chosen.

For a clan born at $s_i\in[s_0,s_1]$, retain the notation
$n_i(h)=\mathcal N_i(s_i+h)$ for its augmented mass and $\mathbb Q_i$ for
its size-biased measure. Write $p_i=\mathbb P(E_{s_i})$.
By~\eqref{cl:birth-law}, $\mathbb Q_i(E_{s_i})=p_i\ge p_0$.

Take $R>1+x_0$, and retain the common exit time $\tau_R$ from the previous
section and the exponents
\begin{equation}\label{co:effective-exponents}
 r=\max\{1,p\},\qquad c_R=\sigma^2R^{\min\{p-1,0\}},\qquad
 \rho=\frac{1-r(1-a)}{2-r}.
\end{equation}
By~\eqref{cl:effective-variance-bound} and~\eqref{cl:variance-sum},
\begin{equation}\label{co:variance-unified}
 c_R(Z_t^i)^r\le\frac{\mathrm d\langle M^i\rangle_t}{\mathrm dt}
 =\sigma^2(Y_t^\varepsilon)^{p-1}Z_t^i\le\sigma^2R^p,
 \qquad t<\tau_R,
\end{equation}
with the variance density defined to be zero when the total state is zero.
Since $0<p<1/a$, we have $a\le\rho<1$.
Fix $0<\nu<1-r/2$ and $\rho<q<1$, and take
$h_\varepsilon<\delta\le\delta_0$, where $h_\varepsilon=2\varepsilon^2$.
Let
\[
 F_i=\{\exists h\in[h_\varepsilon,\delta]:s_i+h<\tau_R,\ n_i(h)\le h^q\}
\]
be the event that the lower envelope fails before exit.
Corollary~\ref{cl:lower-envelope} gives
\begin{equation}\label{co:killed-envelope}
 \mathbb Q_i(F_i\mid\mathcal G_{s_i})\le
 C_{q,\nu}c_R^{-\nu/(2-r)}\delta^{(q-\rho)\nu}
 \mathbf1_{\{\tau_R>s_i\}}.
\end{equation}

The upper bound on the restart drift and the lower envelope for the clan
mass allow us to study the ratio of the two masses.
The density process of the size-biased measure is the augmented mass
divided by $\varepsilon$.
Under this measure, the drift corrections from the change of measure
cancel the quadratic variation and covariation terms in It\^o's quotient
formula. The following lemma uses this cancellation to estimate the ratio.

\begin{lemma}[Ratio estimates under size biasing]
\label{co:ratio}
Let $s_i\in[s_0,s_1]$, and define
\[
 R_i(h)=\frac{V_{s_i}(h)}{n_i(h)},\qquad 0\le h\le T_*-s_i.
\]
Under $\mathbb Q_i$, with respect to the age filtration
$\mathcal H_h^i=\mathcal G_{s_i+h}$,
\begin{equation}\label{co:ratio-identity}
 R_i(h)=\int_0^h\frac{j_{s_i}(u)}{n_i(u)}\,\mathrm du
 +\mathcal M_i(h),\qquad R_i(0)=0,
\end{equation}
where $\mathcal M_i$ is a continuous local martingale starting from zero.

If $\rho<q<1$ and $h_\varepsilon<\delta\le\delta_0$, then, for every
$\vartheta>0$,
\begin{equation}\label{co:ratio-probability}
\begin{aligned}
 &\mathbb Q_i\big(E_{s_i}\cap\{\tau_R>s_i+\delta\}
 \cap F_i^c\cap\{R_i(\delta)\ge\vartheta\}\big)\\
 &\qquad\le\frac{p_iH_0}{\vartheta}
 \left(2\varepsilon+\frac{\delta^{1-q}}{1-q}\right).
\end{aligned}
\end{equation}
\end{lemma}

\begin{proof}
For brevity, write $V=V_{s_i}$ and $n=n_i$, and set
$B_h=M^X_{s_i+h}-M^X_{s_i}$ and $M_h=M^i_{s_i+h}$.
By~\eqref{co:restart-mass} and the definition of the augmented mass, under
the original measure,
\[
 \mathrm dV_h=j_{s_i}(h)\,\mathrm dh+\mathrm dB_h,\qquad
 n_h=\varepsilon+M_h.
\]
The density process of $\mathbb Q_i$ in the age filtration is
$n/\varepsilon$. Girsanov's formula therefore shows that
\[
 \widetilde B_h=B_h-\int_0^h\frac{\mathrm d\langle B,M\rangle_u}{n_u},
 \qquad
 \widetilde M_h=M_h-\int_0^h\frac{\mathrm d\langle M\rangle_u}{n_u}
\]
are continuous local martingales under $\mathbb Q_i$.
Applying It\^o's formula to $V/n$ and substituting these decompositions gives
\[
\begin{aligned}
 \mathrm d(V/n)
 &=n^{-1}\mathrm dV-Vn^{-2}\mathrm dn
 -n^{-2}\mathrm d\langle B,M\rangle+Vn^{-3}\mathrm d\langle M\rangle\\
 &=\frac{j_{s_i}}{n}\,\mathrm dh+n^{-1}\mathrm d\widetilde B
 -Vn^{-2}\mathrm d\widetilde M.
\end{aligned}
\]
The two finite variation terms introduced by the change of measure cancel
the covariation and quadratic variation terms in the quotient formula.
Thus, setting
\[
 \mathcal M_i(h)=\int_0^h n_u^{-1}\,\mathrm d\widetilde B_u
 -\int_0^h V_un_u^{-2}\,\mathrm d\widetilde M_u
\]
proves~\eqref{co:ratio-identity}.
The computation can first be made while $n$ is bounded away from zero and
the states and quadratic variations are bounded.
Since $n$ is continuous and strictly positive on compact age intervals,
and the restart drift is integrable there, localization gives the
identity on the entire observation interval.

To bound the accumulated drift of the ratio, treat $[0,h_\varepsilon]$
and $[h_\varepsilon,\delta]$ separately.
The mass lower envelope applies only from age $h_\varepsilon$ onward.
On the initial age interval, the size-biasing density formula directly
cancels the denominator.
Since $E_{s_i}\in\mathcal G_{s_i}$, $B$ is a true martingale, and
\eqref{co:restart-drift} holds,
\begin{equation}\label{co:first-age-cost}
\begin{aligned}
 \mathbb E_{\mathbb Q_i}[\mathbf1_{E_{s_i}}R_i(h_\varepsilon)]
 &=\varepsilon^{-1}\mathbb E[\mathbf1_{E_{s_i}}V_{s_i}(h_\varepsilon)]\\
 &\le p_iH_0h_\varepsilon/\varepsilon=2p_iH_0\varepsilon.
\end{aligned}
\end{equation}

For the evolution after age $h_\varepsilon$, define the stopping time
\[
 \zeta_i=\delta\wedge\inf\{h\in[h_\varepsilon,\delta]:
 n_i(h)\le h^q\ \text{or}\ \tau_R\le s_i+h\},
\]
with $\inf\varnothing=\infty$.
If the stopping condition already holds at age $h_\varepsilon$, then
$\zeta_i=h_\varepsilon$.
On $E_{s_i}$, for $h_\varepsilon\le h<\zeta_i$,
\[
 \frac{j_{s_i}(h)}{n_i(h)}\le H_0h^{-q}.
\]
Integrate~\eqref{co:ratio-identity} from $h_\varepsilon$ to $\zeta_i$,
localize the local martingale increment, multiply by
$\mathbf1_{E_{s_i}}$, and take expectations under $\mathbb Q_i$.
Using~\eqref{co:first-age-cost} and $\mathbb Q_i(E_{s_i})=p_i$, then
removing the localization by Fatou's lemma and nonnegativity of the
terminal ratio, yields
\[
\begin{aligned}
 \mathbb E_{\mathbb Q_i}[\mathbf1_{E_{s_i}}R_i(\zeta_i)]
 &\le 2p_iH_0\varepsilon+p_iH_0\int_{h_\varepsilon}^\delta h^{-q}\,\mathrm dh\\
 &\le p_iH_0\left(2\varepsilon+\frac{\delta^{1-q}}{1-q}\right).
\end{aligned}
\]
The condition $q<1$ makes the drift bound integrable near age zero.
On the event on the left-hand side of~\eqref{co:ratio-probability},
$\zeta_i=\delta$ and $R_i(\zeta_i)\ge\vartheta$.
Markov's inequality proves~\eqref{co:ratio-probability}.
\end{proof}

\subsection{Single-clan success events and probability estimates}

Lemma~\ref{co:ratio} shows that, on a bounded-history event and under the
clan mass lower envelope, shortening the comparison age controls the
ratio of the restarted mass of the given exact solution to the mass of
the newborn clan.
To turn this into mass separation for the aggregate process, we first
specify success for an individual clan and estimate its probability.

For $s_i\in[s_0,s_1]$, write $t_i=s_i+\delta$.
Define the success event for the $i$th clan by
\begin{equation}\label{co:success-event}
\begin{aligned}
 D_i={}&E_{s_i}\cap\{\tau_R>t_i\}
 \cap\{n_i(h)>h^q\text{ for all }h\in[h_\varepsilon,\delta]\}\\
 &\cap\{V_{s_i}(\delta)\le n_i(\delta)/2\}.
\end{aligned}
\end{equation}
On this event, the history contribution of the exact solution has a
deterministic upper bound, both states remain below the cutoff throughout
the comparison, the clan mass satisfies the lower envelope, and its
terminal mass is at least twice the restarted mass of the exact solution.
By continuity of $n_i$, the condition over the entire age interval can
be written as $\min_{h\in[h_\varepsilon,\delta]}(n_i(h)-h^q)>0$.
Hence $D_i\in\mathcal G_{t_i}$.

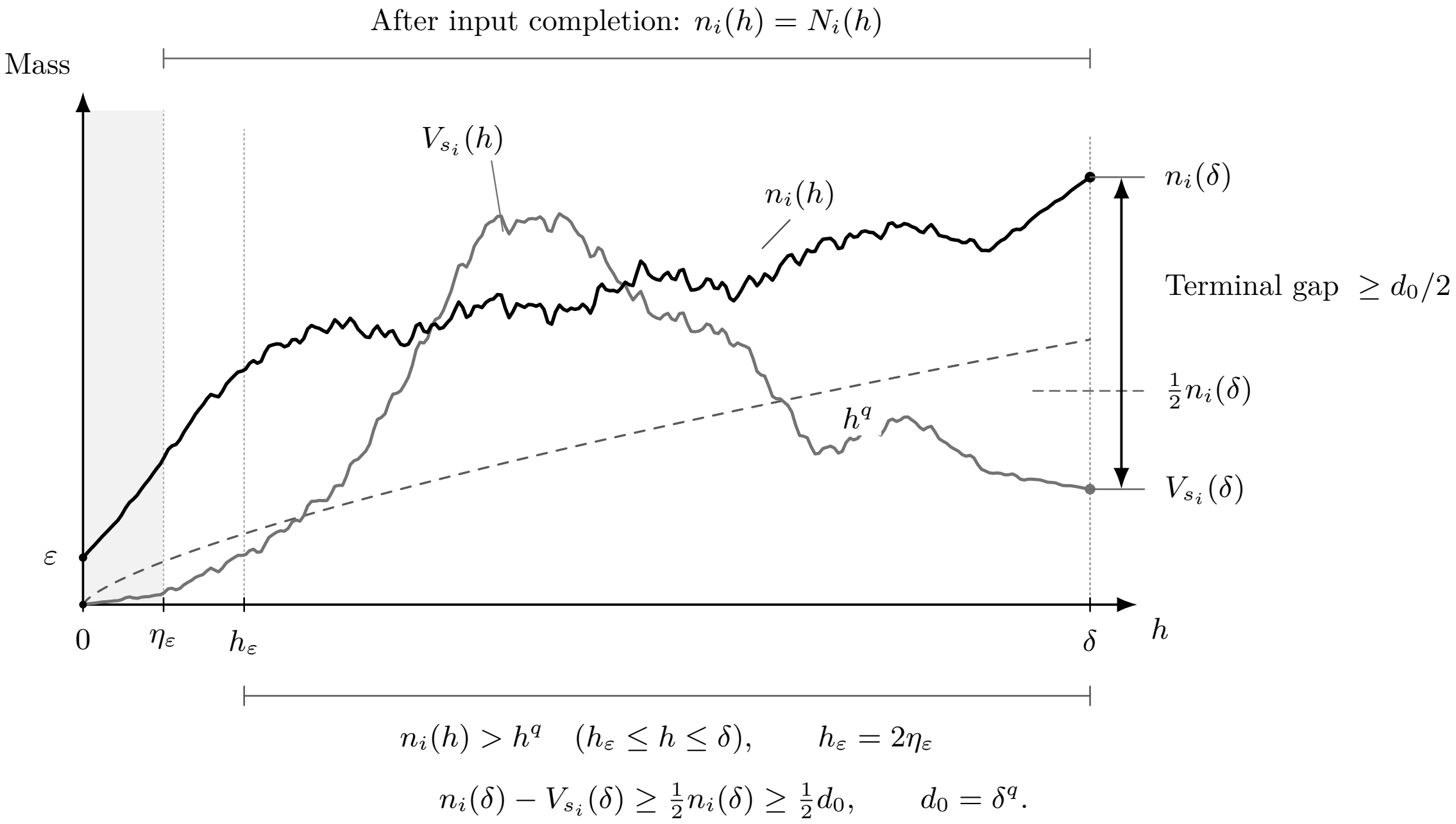
\begin{figure}[!htbp]
\centering
\begingroup
\linespread{1}\selectfont
\resizebox{\linewidth}{!}{%
\begin{tikzpicture}[x=1cm,y=1cm,font={\fontsize{9}{11}\selectfont},line cap=round,line join=round,>=Latex]
\path[use as bounding box] (0,0) rectangle (16,9);
\fill[black!5] (1.150,2.150) rectangle (1.998,7.35);
\draw[black!30,densely dotted,line width=.45pt] (1.998,2.150) -- (1.998,7.35);
\draw[black!35,densely dotted,line width=.45pt] (2.846,2.150) -- (2.846,7.15);
\draw[black!40,densely dotted,line width=.5pt] (11.750,2.150) -- (11.750,7.10);
\draw[->,line width=.7pt] (1.150,2.150) -- (12.25,2.150) node[below right] {$h$};
\draw[->,line width=.7pt] (1.150,2.150) -- (1.150,7.55);
\node[anchor=south] at (.67,7.60) {Mass};
\draw[black!65,dashed,line width=.65pt] plot coordinates {(1.1500,2.1500) (1.1908,2.2009) (1.2315,2.2339) (1.2723,2.2623) (1.3131,2.2881) (1.3538,2.3122) (1.3946,2.3350) (1.4354,2.3567) (1.4762,2.3775) (1.5169,2.3977) (1.5577,2.4172) (1.5985,2.4362) (1.6392,2.4547) (1.6800,2.4727) (1.7208,2.4904) (1.7615,2.5078) (1.8023,2.5248) (1.8431,2.5415) (1.8838,2.5580) (1.9246,2.5742) (1.9654,2.5901) (2.0062,2.6058) (2.0469,2.6214) (2.0877,2.6367) (2.1285,2.6519) (2.1692,2.6668) (2.2100,2.6816) (2.2508,2.6963) (2.2915,2.7108) (2.3323,2.7251) (2.3731,2.7393) (2.4138,2.7534) (2.4546,2.7673) (2.4954,2.7812) (2.5362,2.7949) (2.5769,2.8085) (2.6177,2.8220) (2.6585,2.8354) (2.6992,2.8487) (2.7400,2.8619) (2.7808,2.8749) (2.8215,2.8880) (2.8623,2.9009) (2.9031,2.9137) (2.9438,2.9264) (2.9846,2.9391) (3.0254,2.9517) (3.0662,2.9642) (3.1069,2.9766) (3.1477,2.9890) (3.1885,3.0013) (3.2292,3.0135) (3.2700,3.0257) (3.3108,3.0378) (3.3515,3.0498) (3.3923,3.0618) (3.4331,3.0737) (3.4738,3.0855) (3.5146,3.0973) (3.5554,3.1090) (3.5962,3.1207) (3.6369,3.1323) (3.6777,3.1439) (3.7185,3.1554) (3.7592,3.1669) (3.8000,3.1783) (3.8408,3.1897) (3.8815,3.2010) (3.9223,3.2123) (3.9631,3.2235) (4.0038,3.2347) (4.0446,3.2458) (4.0854,3.2569) (4.1262,3.2679) (4.1669,3.2789) (4.2077,3.2899) (4.2485,3.3008) (4.2892,3.3117) (4.3300,3.3226) (4.3708,3.3334) (4.4115,3.3441) (4.4523,3.3548) (4.4931,3.3655) (4.5338,3.3762) (4.5746,3.3868) (4.6154,3.3974) (4.6562,3.4079) (4.6969,3.4185) (4.7377,3.4289) (4.7785,3.4394) (4.8192,3.4498) (4.8600,3.4602) (4.9008,3.4705) (4.9415,3.4809) (4.9823,3.4911) (5.0231,3.5014) (5.0638,3.5116) (5.1046,3.5218) (5.1454,3.5320) (5.1862,3.5421) (5.2269,3.5522) (5.2677,3.5623) (5.3085,3.5724) (5.3492,3.5824) (5.3900,3.5924) (5.4308,3.6024) (5.4715,3.6123) (5.5123,3.6222) (5.5531,3.6321) (5.5938,3.6420) (5.6346,3.6518) (5.6754,3.6617) (5.7162,3.6715) (5.7569,3.6812) (5.7977,3.6910) (5.8385,3.7007) (5.8792,3.7104) (5.9200,3.7201) (5.9608,3.7297) (6.0015,3.7393) (6.0423,3.7489) (6.0831,3.7585) (6.1238,3.7681) (6.1646,3.7776) (6.2054,3.7871) (6.2462,3.7966) (6.2869,3.8061) (6.3277,3.8156) (6.3685,3.8250) (6.4092,3.8344) (6.4500,3.8438) (6.4908,3.8532) (6.5315,3.8625) (6.5723,3.8719) (6.6131,3.8812) (6.6538,3.8905) (6.6946,3.8997) (6.7354,3.9090) (6.7762,3.9182) (6.8169,3.9274) (6.8577,3.9366) (6.8985,3.9458) (6.9392,3.9550) (6.9800,3.9641) (7.0208,3.9732) (7.0615,3.9823) (7.1023,3.9914) (7.1431,4.0005) (7.1838,4.0096) (7.2246,4.0186) (7.2654,4.0276) (7.3062,4.0366) (7.3469,4.0456) (7.3877,4.0546) (7.4285,4.0635) (7.4692,4.0725) (7.5100,4.0814) (7.5508,4.0903) (7.5915,4.0992) (7.6323,4.1081) (7.6731,4.1169) (7.7138,4.1258) (7.7546,4.1346) (7.7954,4.1434) (7.8362,4.1522) (7.8769,4.1610) (7.9177,4.1698) (7.9585,4.1785) (7.9992,4.1873) (8.0400,4.1960) (8.0808,4.2047) (8.1215,4.2134) (8.1623,4.2221) (8.2031,4.2307) (8.2438,4.2394) (8.2846,4.2480) (8.3254,4.2567) (8.3662,4.2653) (8.4069,4.2739) (8.4477,4.2824) (8.4885,4.2910) (8.5292,4.2996) (8.5700,4.3081) (8.6108,4.3166) (8.6515,4.3252) (8.6923,4.3337) (8.7331,4.3422) (8.7738,4.3506) (8.8146,4.3591) (8.8554,4.3676) (8.8962,4.3760) (8.9369,4.3844) (8.9777,4.3929) (9.0185,4.4013) (9.0592,4.4096) (9.1000,4.4180) (9.1408,4.4264) (9.1815,4.4348) (9.2223,4.4431) (9.2631,4.4514) (9.3038,4.4598) (9.3446,4.4681) (9.3854,4.4764) (9.4262,4.4846) (9.4669,4.4929) (9.5077,4.5012) (9.5485,4.5094) (9.5892,4.5177) (9.6300,4.5259) (9.6708,4.5341) (9.7115,4.5423) (9.7523,4.5505) (9.7931,4.5587) (9.8338,4.5669) (9.8746,4.5751) (9.9154,4.5832) (9.9562,4.5914) (9.9969,4.5995) (10.0377,4.6076) (10.0785,4.6157) (10.1192,4.6238) (10.1600,4.6319) (10.2008,4.6400) (10.2415,4.6481) (10.2823,4.6561) (10.3231,4.6642) (10.3638,4.6722) (10.4046,4.6802) (10.4454,4.6883) (10.4862,4.6963) (10.5269,4.7043) (10.5677,4.7123) (10.6085,4.7202) (10.6492,4.7282) (10.6900,4.7362) (10.7308,4.7441) (10.7715,4.7521) (10.8123,4.7600) (10.8531,4.7679) (10.8938,4.7758) (10.9346,4.7838) (10.9754,4.7917) (11.0162,4.7995) (11.0569,4.8074) (11.0977,4.8153) (11.1385,4.8231) (11.1792,4.8310) (11.2200,4.8388) (11.2608,4.8467) (11.3015,4.8545) (11.3423,4.8623) (11.3831,4.8701) (11.4238,4.8779) (11.4646,4.8857) (11.5054,4.8935) (11.5462,4.9013) (11.5869,4.9090) (11.6277,4.9168) (11.6685,4.9245) (11.7092,4.9323) (11.7500,4.9400)};
\draw[black!55,line width=.95pt] plot coordinates {(1.1500,2.1500) (1.1908,2.1567) (1.2315,2.1620) (1.2723,2.1657) (1.3131,2.1720) (1.3538,2.1782) (1.3946,2.1808) (1.4354,2.1847) (1.4762,2.1894) (1.5169,2.1918) (1.5577,2.2020) (1.5985,2.2227) (1.6392,2.2314) (1.6800,2.2208) (1.7208,2.2165) (1.7615,2.2270) (1.8023,2.2330) (1.8431,2.2344) (1.8838,2.2437) (1.9246,2.2511) (1.9654,2.2540) (2.0062,2.2773) (2.0469,2.3173) (2.0877,2.3217) (2.1285,2.3056) (2.1692,2.3198) (2.2100,2.3572) (2.2508,2.3823) (2.2915,2.4050) (2.3323,2.4361) (2.3731,2.4532) (2.4138,2.4668) (2.4546,2.5059) (2.4954,2.5349) (2.5362,2.5135) (2.5769,2.4952) (2.6177,2.5349) (2.6585,2.5902) (2.6992,2.6188) (2.7400,2.6446) (2.7808,2.6688) (2.8215,2.6679) (2.8623,2.6763) (2.9031,2.7187) (2.9438,2.7334) (2.9846,2.7006) (3.0254,2.7076) (3.0662,2.7848) (3.1069,2.8577) (3.1477,2.8868) (3.1885,2.9130) (3.2292,2.9280) (3.2700,2.9223) (3.3108,2.9536) (3.3515,3.0211) (3.3923,3.0408) (3.4331,3.0282) (3.4738,3.0849) (3.5146,3.1890) (3.5554,3.2377) (3.5962,3.2388) (3.6369,3.2467) (3.6777,3.2447) (3.7185,3.2457) (3.7592,3.3115) (3.8000,3.3952) (3.8408,3.4058) (3.8815,3.4046) (3.9223,3.4994) (3.9631,3.6235) (4.0038,3.6650) (4.0446,3.6811) (4.0854,3.7239) (4.1262,3.7664) (4.1669,3.8400) (4.2077,3.9831) (4.2485,4.0989) (4.2892,4.1202) (4.3300,4.1587) (4.3708,4.2780) (4.4115,4.3659) (4.4523,4.3751) (4.4931,4.4001) (4.5338,4.4664) (4.5746,4.5433) (4.6154,4.6664) (4.6562,4.8308) (4.6969,4.9123) (4.7377,4.9035) (4.7785,4.9555) (4.8192,5.0820) (4.8600,5.1523) (4.9008,5.1724) (4.9415,5.2436) (4.9823,5.3475) (5.0231,5.4460) (5.0638,5.5841) (5.1046,5.7176) (5.1454,5.7332) (5.1862,5.7032) (5.2269,5.7843) (5.2677,5.9225) (5.3085,5.9884) (5.3492,6.0356) (5.3900,6.1419) (5.4308,6.1742) (5.4715,6.1903) (5.5123,6.2366) (5.5531,6.2402) (5.5938,6.1322) (5.6346,6.0524) (5.6754,6.1151) (5.7162,6.1933) (5.7569,6.1835) (5.7977,6.1754) (5.8385,6.2092) (5.8792,6.2140) (5.9200,6.2093) (5.9608,6.2335) (6.0015,6.1968) (6.0423,6.0892) (6.0831,6.0787) (6.1238,6.1966) (6.1646,6.2655) (6.2054,6.2366) (6.2462,6.2145) (6.2869,6.1753) (6.3277,6.1007) (6.3685,6.0449) (6.4092,6.0188) (6.4500,5.9258) (6.4908,5.8109) (6.5315,5.8255) (6.5723,5.9085) (6.6131,5.8797) (6.6538,5.7673) (6.6946,5.6929) (6.7354,5.6317) (6.7762,5.5549) (6.8169,5.5271) (6.8577,5.5139) (6.8985,5.4273) (6.9392,5.3566) (6.9800,5.4065) (7.0208,5.4477) (7.0615,5.3496) (7.1023,5.2280) (7.1431,5.1914) (7.1838,5.1692) (7.2246,5.1563) (7.2654,5.1978) (7.3062,5.2166) (7.3469,5.1570) (7.3877,5.1407) (7.4285,5.2139) (7.4692,5.2203) (7.5100,5.1090) (7.5508,5.0259) (7.5915,5.0232) (7.6323,5.0289) (7.6731,5.0520) (7.7138,5.1043) (7.7546,5.0907) (7.7954,5.0118) (7.8362,5.0028) (7.8769,5.0506) (7.9177,5.0080) (7.9585,4.9010) (7.9992,4.8709) (8.0400,4.9058) (8.0808,4.8838) (8.1215,4.8700) (8.1623,4.8479) (8.2031,4.7398) (8.2438,4.6069) (8.2846,4.5687) (8.3254,4.5565) (8.3662,4.4552) (8.4069,4.3425) (8.4477,4.3173) (8.4885,4.3164) (8.5292,4.2823) (8.5700,4.2462) (8.6108,4.1780) (8.6515,4.0394) (8.6923,3.9308) (8.7331,3.9233) (8.7738,3.9067) (8.8146,3.8111) (8.8554,3.7362) (8.8962,3.7421) (8.9369,3.7922) (8.9777,3.8055) (9.0185,3.8186) (9.0592,3.7981) (9.1000,3.7452) (9.1408,3.7623) (9.1815,3.8561) (9.2223,3.9024) (9.2631,3.8838) (9.3038,3.8997) (9.3446,3.9507) (9.3854,3.9671) (9.4262,3.9643) (9.4669,3.9703) (9.5077,3.9521) (9.5485,3.9362) (9.5892,3.9967) (9.6300,4.0866) (9.6708,4.1030) (9.7115,4.0780) (9.7523,4.0939) (9.7931,4.1240) (9.8338,4.1254) (9.8746,4.0938) (9.9154,4.0645) (9.9562,4.0175) (9.9969,3.9891) (10.0377,4.0156) (10.0785,4.0270) (10.1192,3.9666) (10.1600,3.8971) (10.2008,3.8706) (10.2415,3.8482) (10.2823,3.8110) (10.3231,3.7873) (10.3638,3.7659) (10.4046,3.7290) (10.4454,3.7123) (10.4862,3.7217) (10.5269,3.6963) (10.5677,3.6258) (10.6085,3.5736) (10.6492,3.5568) (10.6900,3.5371) (10.7308,3.5322) (10.7715,3.5359) (10.8123,3.5313) (10.8531,3.5161) (10.8938,3.5176) (10.9346,3.5259) (10.9754,3.5052) (11.0162,3.4706) (11.0569,3.4616) (11.0977,3.4702) (11.1385,3.4706) (11.1792,3.4670) (11.2200,3.4641) (11.2608,3.4526) (11.3015,3.4391) (11.3423,3.4364) (11.3831,3.4327) (11.4238,3.4170) (11.4646,3.4035) (11.5054,3.4021) (11.5462,3.4016) (11.5869,3.3955) (11.6277,3.3880) (11.6685,3.3801) (11.7092,3.3718) (11.7500,3.3650)};
\draw[black,line width=1.05pt] plot coordinates {(1.1500,2.6450) (1.1908,2.6910) (1.2315,2.7354) (1.2723,2.7778) (1.3131,2.8235) (1.3538,2.8688) (1.3946,2.9101) (1.4354,2.9529) (1.4762,2.9965) (1.5169,3.0374) (1.5577,3.0960) (1.5985,3.1678) (1.6392,3.2255) (1.6800,3.2606) (1.7208,3.3030) (1.7615,3.3628) (1.8023,3.4174) (1.8431,3.4665) (1.8838,3.5250) (1.9246,3.5811) (1.9654,3.6320) (2.0062,3.7040) (2.0469,3.7839) (2.0877,3.8218) (2.1285,3.8358) (2.1692,3.8854) (2.2100,3.9621) (2.2508,4.0245) (2.2915,4.0841) (2.3323,4.1534) (2.3731,4.2065) (2.4138,4.2553) (2.4546,4.3168) (2.4954,4.3621) (2.5362,4.3481) (2.5769,4.3377) (2.6177,4.3957) (2.6585,4.4720) (2.6992,4.5168) (2.7400,4.5583) (2.7808,4.5980) (2.8215,4.6082) (2.8623,4.6293) (2.9031,4.6903) (2.9438,4.7188) (2.9846,4.6914) (3.0254,4.7108) (3.0662,4.8065) (3.1069,4.8713) (3.1477,4.8847) (3.1885,4.8947) (3.2292,4.8914) (3.2700,4.8638) (3.3108,4.8798) (3.3515,4.9384) (3.3923,4.9407) (3.4331,4.9050) (3.4738,4.9508) (3.5146,5.0524) (3.5554,5.0889) (3.5962,5.0693) (3.6369,5.0577) (3.6777,5.0344) (3.7185,5.0148) (3.7592,5.0713) (3.8000,5.1489) (3.8408,5.1133) (3.8815,5.0639) (3.9223,5.1100) (3.9631,5.1646) (4.0038,5.1222) (4.0446,5.0497) (4.0854,5.0088) (4.1262,4.9674) (4.1669,4.9627) (4.2077,5.0397) (4.2485,5.0845) (4.2892,5.0183) (4.3300,4.9723) (4.3708,5.0213) (4.4115,5.0334) (4.4523,4.9529) (4.4931,4.8909) (4.5338,4.8776) (4.5746,4.8920) (4.6154,4.9647) (4.6562,5.0860) (4.6969,5.1097) (4.7377,5.0272) (4.7785,5.0162) (4.8192,5.0929) (4.8600,5.1034) (4.9008,5.0549) (4.9415,5.0665) (4.9823,5.1166) (5.0231,5.1603) (5.0638,5.2506) (5.1046,5.3356) (5.1454,5.2818) (5.1862,5.1742) (5.2269,5.1975) (5.2677,5.2879) (5.3085,5.2933) (5.3492,5.2767) (5.3900,5.3296) (5.4308,5.3585) (5.4715,5.3684) (5.5123,5.4139) (5.5531,5.4091) (5.5938,5.2730) (5.6346,5.1701) (5.6754,5.2348) (5.7162,5.3178) (5.7569,5.2972) (5.7977,5.2786) (5.8385,5.3093) (5.8792,5.3060) (5.9200,5.2914) (5.9608,5.3109) (6.0015,5.2586) (6.0423,5.1230) (6.0831,5.1016) (6.1238,5.2314) (6.1646,5.3034) (6.2054,5.2603) (6.2462,5.2421) (6.2869,5.2710) (6.3277,5.2584) (6.3685,5.2678) (6.4092,5.3122) (6.4500,5.2779) (6.4908,5.2177) (6.5315,5.3100) (6.5723,5.4827) (6.6131,5.5239) (6.6538,5.4668) (6.6946,5.4544) (6.7354,5.4575) (6.7762,5.4422) (6.8169,5.4845) (6.8577,5.5441) (6.8985,5.5173) (6.9392,5.5092) (6.9800,5.6430) (7.0208,5.7665) (7.0615,5.7262) (7.1023,5.6308) (7.1431,5.5938) (7.1838,5.5740) (7.2246,5.5650) (7.2654,5.6201) (7.3062,5.6484) (7.3469,5.5845) (7.3877,5.5715) (7.4285,5.6639) (7.4692,5.6777) (7.5100,5.5530) (7.5508,5.4614) (7.5915,5.4645) (7.6323,5.4774) (7.6731,5.5108) (7.7138,5.5785) (7.7546,5.5687) (7.7954,5.4821) (7.8362,5.4778) (7.8769,5.5403) (7.9177,5.4963) (7.9585,5.3767) (7.9992,5.3475) (8.0400,5.3947) (8.0808,5.4614) (8.1215,5.5376) (8.1623,5.6042) (8.2031,5.5695) (8.2438,5.5057) (8.2846,5.5533) (8.3254,5.6314) (8.3662,5.6049) (8.4069,5.5647) (8.4477,5.6276) (8.4885,5.7190) (8.5292,5.7715) (8.5700,5.8215) (8.6108,5.8338) (8.6515,5.7633) (8.6923,5.7280) (8.7331,5.8117) (8.7738,5.8847) (8.8146,5.8647) (8.8554,5.8691) (8.8962,5.9480) (8.9369,5.9961) (8.9777,6.0011) (9.0185,6.0058) (9.0592,5.9709) (9.1000,5.8979) (9.1408,5.9073) (9.1815,6.0069) (9.2223,6.0506) (9.2631,6.0180) (9.3038,6.0259) (9.3446,6.0752) (9.3854,6.0837) (9.4262,6.0696) (9.4669,6.0660) (9.5077,6.0339) (9.5485,6.0044) (9.5892,6.0648) (9.6300,6.1598) (9.6708,6.1684) (9.7115,6.1282) (9.7523,6.1361) (9.7931,6.1609) (9.8338,6.1517) (9.8746,6.1285) (9.9154,6.1141) (9.9562,6.0790) (9.9969,6.0657) (10.0377,6.1169) (10.0785,6.1504) (10.1192,6.0995) (10.1600,6.0378) (10.2008,6.0268) (10.2415,6.0205) (10.2823,5.9969) (10.3231,5.9891) (10.3638,5.9840) (10.4046,5.9607) (10.4454,5.9612) (10.4862,5.9924) (10.5269,5.9825) (10.5677,5.9197) (10.6085,5.8784) (10.6492,5.8788) (10.6900,5.8757) (10.7308,5.9075) (10.7715,5.9494) (10.8123,5.9816) (10.8531,6.0013) (10.8938,6.0406) (10.9346,6.0880) (10.9754,6.1011) (11.0162,6.0981) (11.0569,6.1250) (11.0977,6.1726) (11.1385,6.2107) (11.1792,6.2440) (11.2200,6.2783) (11.2608,6.3022) (11.3015,6.3239) (11.3423,6.3583) (11.3831,6.3915) (11.4238,6.4106) (11.4646,6.4324) (11.5054,6.4682) (11.5462,6.5052) (11.5869,6.5356) (11.6277,6.5644) (11.6685,6.5927) (11.7092,6.6204) (11.7500,6.6500)};
\node[fill=white,inner sep=2pt] at (8.70,6.46) {$n_i(h)$};
\draw[black!70,line width=.45pt] (8.59,6.20) -- (8.30,5.90);
\node[fill=white,inner sep=2pt] at (5.15,7.04) {$V_{s_i}(h)$};
\draw[black!55,line width=.45pt] (5.45,6.82) -- (5.57,6.08);
\node[fill=white,inner sep=2pt] at (9.31,4.12) {$h^q$};
\draw[line width=.5pt] (1.150,2.080) -- (1.150,2.220);
\node[anchor=north] at (1.150,2.020) {$0$};
\draw[line width=.5pt] (1.998,2.080) -- (1.998,2.220);
\node[anchor=north] at (1.998,2.020) {$\eta_\varepsilon$};
\draw[line width=.5pt] (2.846,2.080) -- (2.846,2.220);
\node[anchor=north] at (2.846,2.020) {$h_\varepsilon$};
\draw[line width=.5pt] (11.750,2.080) -- (11.750,2.220);
\node[anchor=north] at (11.750,2.020) {$\delta$};
\fill (1.150,2.645) circle (1.25pt);
\node[anchor=east] at (1.020,2.645) {$\varepsilon$};
\fill (1.150,2.150) circle (1.15pt);
\fill (11.750,6.650) circle (1.6pt);
\fill[black!55] (11.750,3.365) circle (1.6pt);
\draw[black!60,densely dashed,line width=.5pt] (11.150,4.400) -- (12.33,4.400);
\draw[<->,line width=.75pt] (12.08,3.365) -- (12.08,6.650);
\draw[black!60,line width=.5pt] (11.750,6.650) -- (12.32,6.650);
\draw[black!60,line width=.5pt] (11.750,3.365) -- (12.32,3.365);
\node[anchor=west] at (12.40,6.650) {$n_i(\delta)$};
\node[anchor=west] at (12.40,4.400) {$\frac12n_i(\delta)$};
\node[anchor=west] at (12.40,3.365) {$V_{s_i}(\delta)$};
\node[anchor=west,align=left] at (12.40,5.49) {Terminal gap\; $\ge d_0/2$};
\draw[black!60,line width=.5pt] (1.998,7.90) -- (11.750,7.90);
\draw[black!60,line width=.5pt] (1.998,7.80) -- (1.998,8.00);
\draw[black!60,line width=.5pt] (11.750,7.80) -- (11.750,8.00);
\node[anchor=south,fill=white,inner sep=2pt] at (6.875,8.04) {After input completion: $n_i(h)=N_i(h)$};
\draw[black!65,line width=.5pt] (2.846,1.19) -- (11.750,1.19);
\draw[black!65,line width=.5pt] (2.846,1.09) -- (2.846,1.29);
\draw[black!65,line width=.5pt] (11.750,1.09) -- (11.750,1.29);
\node[anchor=north] at (7.30,1.03) {$n_i(h)>h^q\quad (h_\varepsilon\le h\le\delta),\qquad h_\varepsilon=2\eta_\varepsilon$};
\node[anchor=north] at (8.0,.41) {$n_i(\delta)-V_{s_i}(\delta)\ge\frac12n_i(\delta)\ge\frac12d_0,\qquad d_0=\delta^q.$};
\end{tikzpicture}
}%
\endgroup
\caption{A single-clan mass lower envelope and terminal mass separation
on the success event.
The black curve is $n_i$, the gray curve is $V_{s_i}$, and the dashed
curve is the deterministic lower envelope $h^q$.
We have $n_i(h)>h^q$ on $[h_\varepsilon,\delta]$ and
$V_{s_i}(\delta)\le n_i(\delta)/2$ at the terminal age.
The two mass curves may cross earlier; the arrow on the right marks a
terminal mass gap of at least $d_0/2$.
All displayed relations are considered on the success event $D_i$.}
\label{fig:mass-separation}
\end{figure}

Write
\begin{equation}\label{co:mass-kernel-integral}
 d_0=\delta^q,\qquad B_\delta=\int_0^\delta L_\beta(u)\,\mathrm du
 =\frac{\delta^{1-a}}{\Gamma(2-a)}-\beta\delta
\end{equation}
for the mass lower bound on the success event and the kernel integral.
Positivity of the modified resolvent kernel gives $B_\delta>0$.
For $0<\delta\le\delta_0$, there is a constant $C$, independent of
$\delta$, such that $B_\delta\le C\delta^{1-a}$.
Figure~\ref{fig:mass-separation} illustrates the two mass conditions in
$D_i$. The lower-envelope condition holds throughout
$[h_\varepsilon,\delta]$, whereas the mass-ratio condition is imposed at
the terminal age $\delta$.
Since the input has been fully delivered by then,
$n_i(\delta)=N_i(\delta)$, and on $D_i$,
\[
 N_i(\delta)-V_{s_i}(\delta)\ge\frac12n_i(\delta)\ge\frac12d_0.
\]
Proposition~\ref{co:separation} will use this single-clan mass gap to
establish mass separation between the aggregate process and the given
exact solution.

\FloatBarrier

We next estimate the success probabilities for general parameter choices.
Different clans share the total state, and every success event involves
the same exact solution, so these events may be dependent.
Orthogonality of the clan martingales will control their pairwise
intersection probabilities.

\begin{lemma}[Success probabilities and pairwise intersections]
\label{co:success-bounds}
Let $R>1+x_0$, $0<\varepsilon\le1$, and
$h_\varepsilon<\delta\le\delta_0$, and retain $q,\nu,d_0,B_\delta$ as
above. For $s_i,s_j\in[s_0,s_1]$ with $i\ne j$,
\begin{align}
 \mathbb Q_i(D_i)&\ge p_i-\mathbb Q_i(\tau_R\le t_i)
 -C_{q,\nu}c_R^{-\nu/(2-r)}\delta^{(q-\rho)\nu}\notag\\
 &\quad-2p_iH_0\left(2\varepsilon+\frac{\delta^{1-q}}{1-q}\right),
 \label{co:tilted-success}\\
 \mathbb P(D_i)&\ge\frac{\varepsilon}{RB_\delta}\mathbb Q_i(D_i),
 \label{co:original-success}\\
 \mathbb P(D_i\cap D_j)&\le\frac{\varepsilon^2}{d_0^2}.
 \label{co:pair-success}
\end{align}
\end{lemma}

\begin{proof}
By~\eqref{cl:birth-law}, $\mathbb Q_i(E_{s_i})=p_i$.
On $\{\tau_R>t_i\}$, the event $F_i^c$ is exactly the lower-envelope
condition for the clan mass over the entire comparison age interval.
Subtracting from the bounded-history event the probabilities of exit,
failure of the lower envelope, and failure of the ratio bound gives
\[
\begin{aligned}
 \mathbb Q_i(D_i)\ge{}&p_i-\mathbb Q_i(\tau_R\le t_i)-\mathbb Q_i(F_i)\\
 &-\mathbb Q_i\big(E_{s_i}\cap\{\tau_R>t_i\}\cap F_i^c
 \cap\{R_i(\delta)\ge1/2\}\big).
\end{aligned}
\]
By~\eqref{co:killed-envelope}, the probability that the lower envelope
fails is at most
$C_{q,\nu}c_R^{-\nu/(2-r)}\delta^{(q-\rho)\nu}$.
Taking $\vartheta=1/2$ in Lemma~\ref{co:ratio}
proves~\eqref{co:tilted-success}.

To transfer the success probability from the size-biased measure to the
original measure, we bound the density on the success event.
Since $\delta>h_\varepsilon=2\eta_\varepsilon$, the input of the $i$th
clan has been fully delivered by the comparison endpoint.
On $D_i$, the lower envelope, $Z^i\le Y^\varepsilon<R$, and $L_\beta>0$
give
\begin{equation}\label{co:success-mass-range}
 d_0\le n_i(\delta)=N_i(\delta)
 =\int_0^\delta L_\beta(\delta-h)Z_{s_i+h}^i\,\mathrm dh
 \le RB_\delta.
\end{equation}
Since $D_i\in\mathcal G_{t_i}$, the density-process formula yields
\[
 \mathbb P(D_i)=\varepsilon\mathbb E_{\mathbb Q_i}
 \left[\frac{\mathbf1_{D_i}}{n_i(\delta)}\right]
 \ge\frac{\varepsilon}{RB_\delta}\mathbb Q_i(D_i),
\]
which is~\eqref{co:original-success}.

For two distinct clans, stop their augmented mass martingales at their
respective comparison endpoints and write
\[
 U_i(t)=\mathcal N_i(t\wedge t_i),\qquad
 U_j(t)=\mathcal N_j(t\wedge t_j),\qquad 0\le t\le T_*.
\]
Lemma~\ref{cl:augmented-mass} shows that these are nonnegative continuous
true martingales, both starting from $\varepsilon$.
Pairwise orthogonality of the clan martingales gives
$\langle U_i,U_j\rangle\equiv0$.
By It\^o's product formula, $U_iU_j$ is a nonnegative local martingale
starting from $\varepsilon^2$, and hence a supermartingale.
Therefore,
\[
 \mathbb E[\mathcal N_i(t_i)\mathcal N_j(t_j)]
 =\mathbb E[U_i(T_*)U_j(T_*)]\le\varepsilon^2.
\]
On $D_i\cap D_j$, \eqref{co:success-mass-range} implies
$\mathcal N_i(t_i)\mathcal N_j(t_j)\ge d_0^2$.
Markov's inequality gives
\[
 \mathbb P(D_i\cap D_j)\le d_0^{-2}
 \mathbb E[\mathcal N_i(t_i)\mathcal N_j(t_j)]\le\varepsilon^2/d_0^2,
\]
proving~\eqref{co:pair-success}.
\end{proof}

The exit probabilities in Lemma~\ref{co:success-bounds} are computed under
different size-biased measures.
Summing the success probabilities over all candidate clans in the birth
window requires a bound on the sum of these exit probabilities, without
separate exit estimates for every size-biased measure.
Since all clan densities are defined by their augmented masses at the
same terminal time $T_*$, the aggregate exit loss can be bounded using
state moments under the original measure.

\begin{lemma}[Aggregate exit loss]
\label{co:cap-loss}
For every finite $k\ge1$, there is a constant $C_k<\infty$ such that,
for $0<\varepsilon\le1$ and every set of candidate indices
$\mathcal I\subset\{i:s_i\le T_*\}$,
\begin{equation}\label{co:cap-bound}
 \varepsilon\sum_{i\in\mathcal I}\mathbb Q_i(\tau_R\le T_*)
 \le C_N\mathbb P(\tau_R\le T_*)^{1/2}\le C_kR^{-k/2}.
\end{equation}
The constants are independent of $R,\varepsilon,\mathcal I$ and the
finite birth-time cutoff.
\end{lemma}

\begin{proof}
Let
\[
 S_N(t)=\sum_{s_i\le T_*}\mathcal N_i(t),\qquad 0\le t\le T_*,
\]
be the sum of the augmented masses of all clans born by $T_*$.
Clans born after $T_*$ vanish on this observation interval, so the
definition of augmented mass gives
$S_N(t)=\varepsilon n_\varepsilon(T_*)+M_t^\Sigma$.
The birth grid also gives $\varepsilon n_\varepsilon(T_*)\le A(T_*)$.
Using the quadratic variation of the total martingale and
Lemma~\ref{cl:uniform-moments},
\[
 \mathbb E S_N(T_*)^2\le A(T_*)^2+\sigma^2\int_0^{T_*}
 \mathbb E[(Y_t^\varepsilon)^p]\,\mathrm dt\le C_N^2,
\]
where $C_N$ is independent of $\varepsilon$ and the birth-time cutoff.

The definition~\eqref{cl:size-biased-law}, nonnegativity of the augmented
masses, and Cauchy--Schwarz give
\[
\begin{aligned}
 \varepsilon\sum_{i\in\mathcal I}\mathbb Q_i(\tau_R\le T_*)
 &=\mathbb E\left[\mathbf1_{\{\tau_R\le T_*\}}
 \sum_{i\in\mathcal I}\mathcal N_i(T_*)\right]\\
 &\le\mathbb E[\mathbf1_{\{\tau_R\le T_*\}}S_N(T_*)]\\
 &\le C_N\mathbb P(\tau_R\le T_*)^{1/2}.
\end{aligned}
\]
The uniform state-moment estimate in Lemma~\ref{cl:uniform-moments}
also gives
\[
 \mathbb P(\tau_R\le T_*)\le R^{-k}\mathbb E\left[
 \sup_{t\le T_*}(Y_t^\varepsilon)^k+\sup_{t\le T_*}X_t^k\right]\le C_kR^{-k}.
\]
Combining these inequalities proves~\eqref{co:cap-bound}.
\end{proof}

\subsection{Parameter choices and uniform mass separation of the aggregate process}

We have obtained lower bounds for single-clan success probabilities,
upper bounds for pairwise intersection probabilities, and a bound on the
aggregate exit loss.
To obtain mass separation with uniformly positive probability as
$\varepsilon\downarrow0$, we must coordinate the state cutoff $R$,
comparison age $\delta$, and birth window for candidate clans.
Shortening the comparison age reduces the probabilities of failure of
the lower envelope and of an excessive mass ratio; increasing the cutoff
reduces the total exit loss.
The cumulative input mass assigned to candidate clans determines both
the sum of their success probabilities and the total contribution of
pairwise intersections.
The following proposition chooses the parameters accordingly and converts
single-clan mass separation into quantitative separation between the
aggregate process and the exact solution.

\begin{proposition}[Uniform mass separation for the finite systems]
\label{co:separation}
There exist a fixed birth window $I=[u,v]\subset[s_0,s_1]$ and constants
$\delta,d_0,\eta_*>0$, with $v+\delta<T_*$, such that, for all sufficiently
small $\varepsilon>0$ and every finite birth-time cutoff at least $T_*$,
\begin{equation}\label{co:fixed-gap}
 \mathbb P\left(\sup_{s\in I}\int_0^\delta L_\beta(\delta-h)
 (Y_{s+h}^\varepsilon-X_{s+h})\,\mathrm dh\ge\frac{d_0}{2}\right)\ge\eta_*.
\end{equation}
One may take $d_0=\delta^q$ and $\eta_*=p_0\Lambda/4$, where
$\Lambda=A(v)-A(u)$ is the cumulative input mass over $I$.
The choices of $q$ and the remaining parameters are given in the proof.
\end{proposition}

\begin{proof}
Lemma~\ref{co:success-bounds} requires the deterministic errors in the
single-clan success probability to be small, and the augmented mass upper
bound $RB_\delta$ on the success event to be at most one.
Lemma~\ref{co:cap-loss} additionally requires the aggregate exit loss to
be small relative to the cumulative input mass of the candidate clans.

Fix $R_0,H_0,p_0$ from Lemma~\ref{an:history}, choose $0<\nu<1-r/2$, and set
\begin{equation}\label{co:parameter-functions}
\begin{gathered}
 q=\frac{1+\rho}{2},\qquad m=\frac{2}{1-a},\qquad \delta(R)=\delta_0R^{-m},\\
 d_0(R)=\delta(R)^q,\qquad \Lambda(R)=\frac{p_0d_0(R)^2}{16}.
\end{gathered}
\end{equation}
Since $\rho<1$, we have $\rho<q<1$.
Taking $\Lambda(R)$ proportional to $d_0(R)^2$ will make the sum of
pairwise intersection probabilities smaller than the sum of the
single-clan success probabilities.

We check that these choices control all the errors simultaneously.
For $0<p\le1$, we have $r=1$, $\rho=a$, and
$c_R=\sigma^2R^{p-1}$.
Since $m(q-a)=1$,
\begin{equation}\label{co:small-power-error}
 c_R^{-\nu/(2-r)}\delta(R)^{(q-\rho)\nu}
 =\sigma^{-2\nu}\delta_0^{(1-a)\nu/2}R^{-p\nu}\longrightarrow0.
\end{equation}
For $1<p<1/a$, $c_R=\sigma^2$, and the same error is a constant times
$R^{-m(q-\rho)\nu}$, which also tends to zero.
Since $q<1$, the ratio-estimate error $\delta(R)^{1-q}$ tends to zero as
$R\to\infty$.

The bound $B_\delta\le C\delta^{1-a}$ and the identity $m(1-a)=2$ give
\[
 RB_{\delta(R)}\le C\delta_0^{1-a}R^{-1}\longrightarrow0.
\]
Thus increasing $R$ simultaneously reduces the lower-envelope error,
the ratio error, and the upper bound on the augmented mass on a success event.

On the other hand, $\Lambda(R)$ is proportional to $R^{-2mq}$.
In Lemma~\ref{co:cap-loss}, fix a moment order
\begin{equation}\label{co:moment-order}
 k>4mq.
\end{equation}
Then $C_kR^{-k/2}=o(\Lambda(R))$, so the aggregate exit loss is negligible
relative to the cumulative input mass of the candidate clans.
Since $x_0+b>0$, $A$ is strictly increasing, and
$A(s_1)-A(s_0)>0$.

We may therefore choose a sufficiently large finite $R>1+x_0$ such that
\begin{align}
 C_{q,\nu}c_R^{-\nu/(2-r)}\delta(R)^{(q-\rho)\nu}&\le p_0/8,
 &\frac{2H_0}{1-q}\delta(R)^{1-q}&\le p_0/8,
 \label{co:choose-errors}\\
 RB_{\delta(R)}&\le1,
 &C_kR^{-k/2}&\le p_0\Lambda(R)/16,
 \label{co:choose-cap}\\
 0<\Lambda(R)&<A(s_1)-A(s_0).&&
 \label{co:choose-window}
\end{align}
Fix this cutoff, and write $\delta=\delta(R)$, $d_0=d_0(R)$, and
$\Lambda=\Lambda(R)$.
By continuity and strict monotonicity of $A$, choose
\[
 u=s_0,\qquad v=A^{-1}(A(s_0)+\Lambda),\qquad I=[u,v].
\]
Then $I\subset[s_0,s_1]$ and $A(v)-A(u)=\Lambda$.
Since $\delta\le\delta_0$ and $s_1+\delta_0<T_*$, we have $v+\delta<T_*$.

Choose $\varepsilon_0\in(0,1]$ sufficiently small that, for every
$0<\varepsilon\le\varepsilon_0$,
\begin{equation}\label{co:epsilon-small}
 h_\varepsilon<\delta,\qquad 4H_0\varepsilon\le p_0/8,
 \qquad \varepsilon\le\Lambda/8.
\end{equation}
The birth window, comparison age, and mass-separation threshold are now
fixed independently of the parameter $\varepsilon$ that will tend to zero.

With these choices, \eqref{co:tilted-success}, $p_0\le p_i\le1$, and
$t_i\le T_*$ give, for every $s_i\in I$,
\[
 \mathbb Q_i(D_i)\ge p_i-\frac{3p_0}{8}-\mathbb Q_i(\tau_R\le T_*)
 \ge\frac{p_0}{2}-\mathbb Q_i(\tau_R\le T_*).
\]
Also, \eqref{co:original-success} and $RB_\delta\le1$ imply
$\mathbb P(D_i)\ge\varepsilon\mathbb Q_i(D_i)$.
Thus the single-clan success probability under the original measure satisfies
\[
 \mathbb P(D_i)\ge\frac{p_0\varepsilon}{2}
 -\varepsilon\mathbb Q_i(\tau_R\le T_*).
\]

Let $n_I=\#\{i:s_i\in I\}$ be the number of candidate clans in $I$.
Since $A(s_i)=i\varepsilon$,
\[
 |\varepsilon n_I-\Lambda|\le2\varepsilon,\qquad
 \frac{3\Lambda}{4}\le\varepsilon n_I\le\frac{5\Lambda}{4},
\]
where the second estimate uses~\eqref{co:epsilon-small}.
Summing the lower bounds and using~\eqref{co:cap-bound}
and~\eqref{co:choose-cap} for the aggregate exit loss gives
\[
\begin{aligned}
 \sum_{s_i\in I}\mathbb P(D_i)
\ge\frac{p_0}{2}\varepsilon n_I
 -\varepsilon\sum_{s_i\in I}\mathbb Q_i(\tau_R\le T_*)
 \ge\frac{3p_0\Lambda}{8}-\frac{p_0\Lambda}{16}.
\end{aligned}
\]
For the pairwise intersections, \eqref{co:pair-success} and
$\Lambda=p_0d_0^2/16$ yield
\[
\begin{aligned}
 \sum_{\substack{i<j\\s_i,s_j\in I}}\mathbb P(D_i\cap D_j)
 \le\frac{\varepsilon^2n_I(n_I-1)}{2d_0^2}
 \le\frac{25\Lambda^2}{32d_0^2}
 =\frac{25p_0\Lambda}{512}<\frac{p_0\Lambda}{16}.
\end{aligned}
\]
Bonferroni's inequality therefore gives
\begin{equation}\label{co:union-success}
 \mathbb P\left(\bigcup_{s_i\in I}D_i\right)\ge\frac{p_0\Lambda}{4}=: \eta_*.
\end{equation}

On every success event $D_i$, we have $Y^\varepsilon\ge Z^i$ and
$L_\beta>0$.
The definition of $D_i$ and $n_i(\delta)=N_i(\delta)$ imply
\[
\begin{aligned}
 &\int_0^\delta L_\beta(\delta-h)(Y_{s_i+h}^\varepsilon-X_{s_i+h})\,\mathrm dh
 \ge N_i(\delta)-V_{s_i}(\delta)
 \ge\frac12n_i(\delta)\ge\frac{d_0}{2}.
\end{aligned}
\]
Consequently, on $\bigcup_{s_i\in I}D_i$,
\[
 \sup_{s\in I}\int_0^\delta L_\beta(\delta-h)
 (Y_{s+h}^\varepsilon-X_{s+h})\,\mathrm dh\ge\frac{d_0}{2}.
\]
For every continuous function $f$, integrability of $L_\beta$ on
$(0,\delta)$ makes the map
\[
 s\longmapsto\int_0^\delta L_\beta(\delta-h)f(s+h)\,\mathrm dh
\]
continuous on $I$.
Indeed, the difference between its values at two times is bounded by
$\|L_\beta\|_{L^1(0,\delta)}$ times the uniform modulus of continuity of
$f$.
The supremum above is therefore measurable.
Combining this with~\eqref{co:union-success} proves~\eqref{co:fixed-gap}.
\end{proof}

Proposition~\ref{co:separation} gives uniform mass separation between the
aggregate approximation and the exact solution under their common noise.
In particular, the birth window $I$, comparison age $\delta$, mass
threshold $d_0/2$, and probability lower bound $\eta_*$ are independent of
$\varepsilon$.
The next section uses the tightness estimates and common-noise martingale
identities to identify a joint limit and transfer this fixed mass
separation to the limiting processes.
This yields two distinct exact solutions with the same initial value and
the same driving Brownian motion.

\section{Joint limits and proof of the main theorem}
\label{li:section}

Proposition~\ref{co:separation} established uniform mass separation between the immigration approximation $Y^\varepsilon$ and the given exact solution $X$ under a common noise.
To obtain another global exact solution of the original equation from the finite immigrant clan systems,
we must preserve the relation between the two state processes and the common Brownian motion as the immigration mass tends to zero and the birth-time cutoff tends to infinity.
We therefore include both driving martingales in the joint limit.
Martingale and quadratic covariation identities identify the common Brownian driver in the limit,
and the resolvent of the first kind then recovers the original Volterra equation.
The mass separation scale and probability lower bound from the preceding section are independent of the approximation parameters,
so the separation estimate also passes to the limit.

\subsection{The initial layer and global joint tightness}

Retain the global nonnegative continuous weak solution $(X,W)$ fixed in Section~\ref{sec:analytic}, together with its noise martingale $M^X$.
Take $\varepsilon_n\downarrow0$ and $T_n\uparrow\infty$,
where $0<\varepsilon_n\le1$ and $T_n\ge T_*$.
For each $n$, use the construction of Section~\ref{sec:construction-coupling} to obtain a finite immigrant clan system with immigration mass $\varepsilon_n$ and birth-time cutoff $T_n$,
and couple it to the given exact solution under a common noise by means of the conditional probability kernel.
Although each system retains only finitely many birth times,
all immigrant clans and their driving martingales are defined on the entire time half-line.

Write $Y^n,H^n,M^n$ for the aggregate process, deterministic input and total martingale of the $n$th system,
and $X^n,W^n,M^{X,n}$ for the exact solution, common Brownian motion and exact solution's driving martingale on the corresponding common space.
By Lemma~\ref{co:gluing}, for each $n$, the triple $(X^n,W^n,M^{X,n})$ has the prescribed joint distribution of $(X,W,M^X)$,
and $Y^n$ and $X^n$ are driven by the same Brownian motion $W^n$.
These joint realizations may be defined on different probability spaces.

Write the deterministic input of the original equation as
\[
 H(t)=x_0+\frac{bt^a}{\Gamma(a+1)},\qquad t\ge0.
\]
When $x_0>0$, the immigration approximation starts from zero, $Y_0^n=0$,
whereas the target process has initial value $x_0$.
This initial layer arises from the approximation of the deterministic input,
so $Y^n$ should not be treated directly in a continuous path space that includes time zero.
Separate the deterministic input from the aggregate process by setting
\[
 U_t^n=Y_t^n-H^n(t),\qquad t\ge0.
\]
Then $U_0^n=0$, and the aggregate equation \eqref{cl:aggregate-equation} gives
\[
 U_t^n=\beta\int_0^tK(t-s)Y_s^n\,\mathrm ds
       +\int_0^tK(t-s)\,\mathrm dM_s^n.
\]
Fix any $T<\infty$. For all sufficiently large $n$, the birth-time cutoff satisfies $T_n\ge T$,
so the input approximation properties of Lemma~\ref{cl:forcing} hold on $[0,T]$:
\begin{equation}\label{li:input-convergence}
\begin{gathered}
 \sup_n\|H^n\|_{\infty,[0,T]}<\infty,\\
 H^n\longrightarrow H\quad\text{in }L^2(0,T)\text{ and }C_{\rm loc}((0,T]).
\end{gathered}
\end{equation}
It therefore suffices to establish tightness using the increment estimates for $U^n$;
the state process with the correct initial value is then recovered in the limit as $H+U$.
The next lemma gives both joint tightness and the uniform integrability needed to pass the martingale identities to the limit.

\begin{lemma}[Global joint tightness and uniform integrability]
\label{li:tightness}
The joint laws of the quintuple $(U^n,X^n,W^n,M^n,M^{X,n})$ are tight in $C([0,\infty);\mathbb R)^5$, equipped with the topology of locally uniform convergence.
For every $T<\infty$ and $m\ge2$,
\begin{equation}\label{li:moment-bounds}
 \sup_n\mathbb E\sup_{0\le t\le T}
 \left((Y_t^n)^m+(X_t^n)^m+|M_t^n|^m+|M_t^{X,n}|^m\right)<\infty.
\end{equation}
These moment bounds are independent of the finite birth-time cutoff.
Moreover, for each fixed $t\in[0,T]$, each of the following families of random variables is uniformly integrable:
\[
\begin{gathered}
 W_t^n,\quad (W_t^n)^2,\quad M_t^n,\quad M_t^{X,n},\\
 (M_t^n)^2,\quad (M_t^{X,n})^2,\quad M_t^nW_t^n,\quad M_t^{X,n}W_t^n,\\
 \int_0^t(Y_s^n)^p\,\mathrm ds,\quad \int_0^t(Y_s^n)^\gamma\,\mathrm ds,\quad
 \int_0^t(X_s^n)^p\,\mathrm ds,\quad \int_0^t(X_s^n)^\gamma\,\mathrm ds.
\end{gathered}
\]
\end{lemma}

\begin{proof}
By Lemma~\ref{cl:forcing}, the deterministic inputs $H^n$ are uniformly bounded on each fixed observation interval $[0,T]$,
with a bound independent of the birth-time cutoff.
Applying Lemma~\ref{cl:uniform-moments} to the aggregate process and the given exact solution gives \eqref{li:moment-bounds}.
That lemma also yields, for every $0\le s<t\le T$,
\[
 \mathbb E|U_t^n-U_s^n|^m\le C_{m,T}|t-s|^{m(a-1/2)},\qquad
 \mathbb E|M_t^n-M_s^n|^m\le C_{m,T}|t-s|^{m/2}.
\]
Choose $m$ large enough that $m(a-1/2)>1$.
Since $U_0^n=M_0^n=0$, Kolmogorov's tightness criterion implies that $(U^n,M^n)$ is tight in $C([0,T];\mathbb R)^2$.
The joint law of $(X^n,W^n,M^{X,n})$ does not depend on $n$,
so these three coordinates are also tight in $C([0,T];\mathbb R)^3$.
A finite product of compact sets is compact;
hence the quintuple is jointly tight in $C([0,T];\mathbb R)^5$.

To extend tightness to the whole time half-line, fix any $\xi>0$.
For each positive integer $j$, tightness on finite intervals gives a compact set $\mathcal K_j\subset C([0,j];\mathbb R)^5$ such that
\[
 \inf_n\mathbb P\bigl((U^n,X^n,W^n,M^n,M^{X,n})|_{[0,j]}\in\mathcal K_j\bigr)
 \ge1-\xi2^{-j}.
\]
Set
\[
 \mathcal K=\{z\in C([0,\infty);\mathbb R)^5:z|_{[0,j]}\in\mathcal K_j
 \text{ for all }j\ge1\}.
\]
The restriction maps are continuous, so $\mathcal K$ is closed.
Given any sequence in $\mathcal K$, successively extract uniformly convergent subsequences on the integer time intervals and then take a diagonal subsequence.
This gives a locally uniformly convergent subsequence,
so $\mathcal K$ is compact in the topology of locally uniform convergence.
On the other hand, the union bound shows that the probability that the quintuple lies outside $\mathcal K$ is at most $\sum_{j\ge1}\xi2^{-j}=\xi$.
Since $\xi>0$ is arbitrary, global joint tightness follows.

We next verify the uniform integrability needed for the martingale tests.
By \eqref{li:moment-bounds}, the fourth moments of $M_t^n,M_t^{X,n}$ are uniformly bounded.
Together with the fourth-moment bound for the Brownian motion $W_t^n$,
this gives uniform second-moment bounds for the squares of the martingales and their products with $W_t^n$.
For the integral compensators, Cauchy--Schwarz and the state moment estimates give, for $v=p$ or $v=\gamma$,
\[
 \mathbb E\left(\int_0^T(Y_s^n)^v\,\mathrm ds\right)^2
 \le T\int_0^T\mathbb E(Y_s^n)^{2v}\,\mathrm ds\le C_{v,T}.
\]
The corresponding integrals for the given exact solution satisfy the same estimate.
When $2v<2$, it suffices to use $x^{2v}\le1+x^2$.
Thus every family listed in the lemma is uniformly integrable.
\end{proof}

The space $C([0,\infty);\mathbb R)^5$ is Polish in the topology of locally uniform convergence,
so Prokhorov's theorem provides a weakly convergent subsequence.
Retaining the same notation for the subsequence, write its limit as $(U,X,W,M,M^X)$:
\begin{equation}\label{li:global-convergence}
 (U^n,X^n,W^n,M^n,M^{X,n})\Rightarrow(U,X,W,M,M^X).
\end{equation}
By the Skorokhod representation theorem, these quintuples can be realized on a common probability space so that they converge locally uniformly almost surely.
We retain the same notation for the processes with the corresponding joint laws.
This representation is used only to establish distributional properties of the limit;
the martingale properties in the limiting filtration will be verified in the next subsection.

Define the candidate limiting process by
\[
 Y_t=H(t)+U_t,\qquad t\ge0.
\]
By \eqref{li:input-convergence} and the locally uniform convergence of the quintuples,
almost surely, simultaneously for every finite $T>0$,
\begin{equation}\label{li:state-convergence}
 Y^n=H^n+U^n\longrightarrow Y=H+U
 \quad\text{in }L^2(0,T)\text{ and }C_{\rm loc}((0,T]).
\end{equation}
Since $Y^n$ is nonnegative, $Y_t\ge0$ for every $t>0$.
Also, $U_0^n=0$ and $H(0)=x_0$ imply $U_0=0$ and $Y_0=x_0$.
The continuity of $H$ and $U$ then shows that $Y$ is a global nonnegative continuous process.
Preservation of the fixed joint law further implies that the limiting coordinates $(X,W,M^X)$ have the prescribed joint distribution of the exact solution and its driving martingale.

By \eqref{li:moment-bounds}, for any $v\ge1$, $T>0$ and $0<h<T$,
the uniform convergence of $Y^n$ on $[h,T]$ and Fatou's lemma give
\[
 \mathbb E\sup_{h\le t\le T}Y_t^v
 \le\liminf_{n\to\infty}\mathbb E\sup_{h\le t\le T}(Y_t^n)^v\le C_{v,T}.
\]
Letting $h\downarrow0$, the continuity of $Y$ and monotone convergence yield
\begin{equation}\label{li:limit-moments}
 \mathbb E\sup_{0\le t\le T}(X_t^v+Y_t^v)<\infty,
 \qquad T<\infty,\quad v\ge1.
\end{equation}
The moment estimate for $X$ follows directly from its original law.
We have now constructed a candidate limiting process with the correct initial value.
It remains to identify the common driver in a filtration containing the past of all the limiting coordinates.

\subsection{Identification of the common Brownian driver and the limiting equations}

Although the two state processes in each approximating system are driven by the same Brownian motion,
joint weak convergence alone does not ensure that the limiting Brownian motion has independent increments relative to the common filtration,
or that the stochastic integral relations are preserved.
Including both driving martingales in the quintuple allows us to test martingale increments against the joint past and to pass the quadratic variation and quadratic covariation identities to the limit.
These identities identify the common Brownian driver.

\begin{lemma}[The common Brownian driver in the limit]
\label{li:identification}
Let $(U,X,W,M,M^X)$ be a joint limit in \eqref{li:global-convergence},
and set $Y=H+U$.
Write the raw natural filtration of the quintuple as
\[
 \mathcal G_t^0=\sigma(U_s,X_s,W_s,M_s,M_s^X:0\le s\le t),
\]
and let $(\mathcal G_t)$ be its usual augmentation.
Then $W$ is a one-dimensional standard Brownian motion with respect to $(\mathcal G_t)$,
and $X,Y$ are nonnegative continuous processes adapted to this filtration.
Moreover, $M,M^X$ are continuous martingales, and in the common filtration,
\begin{equation}\label{li:common-integrals}
 M_t=\sigma\int_0^tY_s^\gamma\,\mathrm dW_s,\qquad
 M_t^X=\sigma\int_0^tX_s^\gamma\,\mathrm dW_s,\qquad t\ge0.
\end{equation}
\end{lemma}

\begin{proof}
Since $Y=H+U$ and $H$ is deterministic, the processes $X,Y$ are both adapted to $(\mathcal G_t^0)$.
In each approximating system, the common-noise representation established in Section~\ref{co:section} gives
\[
 M_t^n=\sigma\int_0^t(Y_s^n)^\gamma\,\mathrm dW_s^n,\qquad
 M_t^{X,n}=\sigma\int_0^t(X_s^n)^\gamma\,\mathrm dW_s^n.
\]
Consequently, the moment estimates in Lemma~\ref{li:tightness} show that all the following processes are true martingales:
\[
\begin{gathered}
 W_t^n,\quad (W_t^n)^2-t,\quad M_t^n,\quad M_t^{X,n},\\
 (M_t^n)^2-\sigma^2\int_0^t(Y_s^n)^p\,\mathrm ds,\qquad
 M_t^nW_t^n-\sigma\int_0^t(Y_s^n)^\gamma\,\mathrm ds,\\
 (M_t^{X,n})^2-\sigma^2\int_0^t(X_s^n)^p\,\mathrm ds,\qquad
 M_t^{X,n}W_t^n-\sigma\int_0^t(X_s^n)^\gamma\,\mathrm ds.
\end{gathered}
\]
Each is adapted to the natural filtration of $(U^n,X^n,W^n,M^n,M^{X,n})$,
and hence remains a martingale in this smaller filtration.
These martingale properties can be characterized by testing identities for the joint law,
so they remain valid under the Skorokhod representation.

Fix a finite $T>0$. Under this representation, the locally uniform convergence of $U^n$ and \eqref{li:input-convergence} give, almost surely,
\[
 \sup_n\|Y^n\|_{\infty,[0,T]}
 \le\sup_n\|H^n\|_{\infty,[0,T]}+\sup_n\|U^n\|_{\infty,[0,T]}<\infty.
\]
Pointwise convergence at positive times and dominated convergence therefore yield, for every $v>0$,
\begin{equation}\label{li:power-convergence}
 \int_0^T|(Y_s^n)^v-Y_s^v|\,\mathrm ds\longrightarrow0\qquad\text{a.s.}
\end{equation}
The uniform convergence of $X^n$ on $[0,T]$ gives the corresponding convergence of its power integrals.
Taking $v=p$ and $v=\gamma$, we see that all the integral compensators in the preceding martingale expressions converge uniformly in the upper integration limit on $[0,T]$.

To verify the martingale properties in the limiting common filtration,
write $\Xi^n=(U^n,X^n,W^n,M^n,M^{X,n})$ and $\Xi=(U,X,W,M,M^X)$.
For any $0\le s<t<\infty$, take $0\le s_1<\cdots<s_k\le s$ and a bounded continuous function $f:\mathbb R^{5k}\to\mathbb R$.
Let $A^n$ be any of the martingales above and $A$ its corresponding limiting process. Then
\[
 \mathbb E\left[(A_t^n-A_s^n)f(\Xi_{s_1}^n,\ldots,\Xi_{s_k}^n)\right]=0.
\]
The locally uniform convergence of the quintuples and \eqref{li:power-convergence} imply that the product converges almost surely to $(A_t-A_s)f(\Xi_{s_1},\ldots,\Xi_{s_k})$.
Lemma~\ref{li:tightness} ensures uniform integrability of these products, so passage to the limit gives
\[
 \mathbb E\left[(A_t-A_s)f(\Xi_{s_1},\ldots,\Xi_{s_k})\right]=0.
\]
Cylinder functions generate the joint natural filtration.
The monotone class theorem therefore extends the testing identity to every bounded $\mathcal G_s^0$-measurable random variable.
All the limiting processes thus retain the corresponding martingale identities.

In particular, $W,M,M^X$ are continuous martingales starting from zero, and $\langle W\rangle_t=t$.
Uniqueness of the quadratic variation and quadratic covariation of continuous martingales gives
\begin{equation}\label{li:limit-brackets}
 \langle M\rangle_t=\sigma^2\int_0^tY_s^p\,\mathrm ds,\qquad
 \langle M,W\rangle_t=\sigma\int_0^tY_s^\gamma\,\mathrm ds,
\end{equation}
and
\begin{equation}\label{li:reference-brackets}
 \langle M^X\rangle_t=\sigma^2\int_0^tX_s^p\,\mathrm ds,\qquad
 \langle M^X,W\rangle_t=\sigma\int_0^tX_s^\gamma\,\mathrm ds.
\end{equation}
Since the martingale tests hold for every finite $s<t$,
these identities all hold in the same global raw natural filtration.
The usual augmentation argument in the proof of Lemma~\ref{co:gluing} preserves the continuous local martingales and their quadratic covariations in the augmented common filtration.
The moment bounds on finite time intervals ensure that $W,M,M^X$ remain true martingales in this filtration.
L\'evy's characterization therefore shows that $W$ is a Brownian motion with respect to $(\mathcal G_t)$.

To identify the stochastic integral representation of the limiting martingale $M$, set
\[
 R_t=M_t-\sigma\int_0^tY_s^\gamma\,\mathrm dW_s.
\]
The continuity and adaptedness of $Y$, together with \eqref{li:limit-moments}, ensure that the stochastic integral is well defined,
and $R$ is a continuous local martingale starting from zero.
Using $p=2\gamma$ and \eqref{li:limit-brackets}, we obtain
\[
\begin{aligned}
 \langle R\rangle_t
 &=\langle M\rangle_t+\sigma^2\int_0^tY_s^{2\gamma}\,\mathrm ds
 -2\sigma\int_0^tY_s^\gamma\,\mathrm d\langle M,W\rangle_s\\
 &=\sigma^2\int_0^t(Y_s^p+Y_s^{2\gamma}-2Y_s^{2\gamma})\,\mathrm ds=0.
\end{aligned}
\]
Thus $R\equiv0$, that is, $M_t=\sigma\int_0^tY_s^\gamma\,\mathrm dW_s$.
The same calculation for $M^X$, using \eqref{li:reference-brackets}, gives $M_t^X=\sigma\int_0^tX_s^\gamma\,\mathrm dW_s$.
By continuity, \eqref{li:common-integrals} holds almost surely simultaneously for all $t\ge0$.
\end{proof}

Lemma~\ref{li:identification} identifies the common Brownian driver of the two limiting processes.
To prove that they satisfy the original Volterra equation, we must also identify the stochastic convolution with the singular kernel $K$.
Passing the stochastic convolution directly to the limit requires an additional argument because $K$ is singular at zero.
Instead, we use the resolvent of the first kind to transform the approximate equations into integral identities involving continuous paths,
pass these identities to the limit, and then invert the convolution.

\begin{proposition}[Identification of the equations for the limiting processes]
\label{li:equation-identification}
In the common filtration constructed in Lemma~\ref{li:identification},
the limiting processes $X,Y$ are global nonnegative continuous weak solutions with the same initial value $x_0$ and the same driving Brownian motion $W$.
That is, almost surely, simultaneously for every $t\ge0$,
\[
\begin{aligned}
 X_t&=x_0+\int_0^tK(t-s)(b+\beta X_s)\,\mathrm ds
       +\sigma\int_0^tK(t-s)X_s^\gamma\,\mathrm dW_s,\\
 Y_t&=x_0+\int_0^tK(t-s)(b+\beta Y_s)\,\mathrm ds
       +\sigma\int_0^tK(t-s)Y_s^\gamma\,\mathrm dW_s.
\end{aligned}
\]
\end{proposition}

\begin{proof}
The aggregate equation for the approximating system gives
\[
 U_t^n=\beta\int_0^tK(t-s)Y_s^n\,\mathrm ds+\int_0^tK(t-s)\,\mathrm dM_s^n.
\]
Convolving both sides with $L$, using $L*K=1$ and stochastic Fubini, yields
\begin{equation}\label{li:prelimit-resolvent}
 (L*U^n)(t)=\beta\int_0^tY_s^n\,\mathrm ds+M_t^n.
\end{equation}
Indeed, $\mathrm d\langle M^n\rangle_s=\sigma^2(Y_s^n)^p\,\mathrm ds$ and the moment bounds in Lemma~\ref{li:tightness} give, for every fixed $0<t\le T$,
\[
\begin{aligned}
 &\int_0^tL(t-u)\left(\int_0^uK(u-s)^2\mathbb E(Y_s^n)^p\,\mathrm ds\right)^{1/2}\mathrm du\\
 &\qquad\le C_T\int_0^t(t-u)^{-a}u^{a-1/2}\,\mathrm du<\infty.
\end{aligned}
\]
Since $a<1$ and $a>1/2$, the integral on the right is finite at both endpoints.
This verifies the integrability condition for stochastic Fubini.
Interchanging the integrals in the drift term is justified by local integrability of the kernels and the first-moment estimate for the state.
Continuity of both sides implies that \eqref{li:prelimit-resolvent} holds almost surely simultaneously for every $t\ge0$.
This identity involves only deterministic integrals of continuous paths and is therefore preserved under the Skorokhod representation.

Fix any finite $T>0$. Since $L\in L^1(0,T)$,
\[
 \|L*(U^n-U)\|_{\infty,[0,T]}
 \le\|L\|_{L^1(0,T)}\|U^n-U\|_{\infty,[0,T]}\longrightarrow0.
\]
Also, \eqref{li:state-convergence} and Cauchy--Schwarz give
\[
 \sup_{t\le T}\left|\int_0^t(Y_s^n-Y_s)\,\mathrm ds\right|
 \le\sqrt T\|Y^n-Y\|_{L^2(0,T)}\longrightarrow0.
\]
Using the uniform convergence of $M^n$ on $[0,T]$ and letting $n\to\infty$ in \eqref{li:prelimit-resolvent}, we obtain
\begin{equation}\label{li:limit-resolvent}
 (L*U)(t)=\beta\int_0^tY_s\,\mathrm ds+M_t.
\end{equation}
The argument applies on every integer time interval,
so this identity holds almost surely simultaneously for all $t\ge0$.

We now invert the convolution using the first-kind resolvent identity.
In the limiting common filtration, define
\[
 V_t=\beta\int_0^tK(t-s)Y_s\,\mathrm ds+\int_0^tK(t-s)\,\mathrm dM_s.
\]
By \eqref{li:limit-brackets}, \eqref{li:limit-moments} and $K\in L^2_{\rm loc}(\mathbb R_+)$,
the stochastic convolution is well defined at each fixed time.
Following the increment argument in Lemma~\ref{cl:uniform-moments} and using the squared-kernel increment estimate from Proposition~\ref{cl:kernel-properties}, given in \eqref{cl:kernel-increments},
we obtain, for every $m\ge2$,
\[
 \mathbb E|V_t-V_u|^m\le C_{m,T}|t-u|^{m(a-1/2)},\qquad 0\le u<t\le T.
\]
Choose $m$ large enough that $m(a-1/2)>1$.
Kolmogorov's continuity theorem gives a continuous version of $V$ starting from zero.
Replacing $Y^n$ by $Y$ in the preceding Fubini estimate,
\eqref{li:limit-moments} verifies the same integrability condition.
Hence
\[
 (L*V)(t)=\beta\int_0^tY_s\,\mathrm ds+M_t.
\]
Together with \eqref{li:limit-resolvent}, this gives $L*(U-V)=0$.
Convolving once more with $K$ and using associativity and $K*L=1$, we obtain
\[
 0=(K*L)*(U-V)(t)=\int_0^t(U_s-V_s)\,\mathrm ds.
\]
The continuity of $U,V$ implies $U=V$.
Substituting $Y=H+U$ and the representation of $M$ in \eqref{li:common-integrals}, we find
\[
 Y_t=x_0+\int_0^tK(t-s)(b+\beta Y_s)\,\mathrm ds
 +\sigma\int_0^tK(t-s)Y_s^\gamma\,\mathrm dW_s.
\]

For the given exact solution, preservation of the original joint law of $(X,W,M^X)$ retains the deterministic path identity
\[
 (L*(X-H))(t)=\beta\int_0^tX_s\,\mathrm ds+M_t^X.
\]
Using the representation of $M^X$ as an integral with respect to the common Brownian motion in \eqref{li:common-integrals},
the same convolution inversion gives
\[
 X_t=x_0+\int_0^tK(t-s)(b+\beta X_s)\,\mathrm ds
 +\sigma\int_0^tK(t-s)X_s^\gamma\,\mathrm dW_s.
\]
Taking continuous versions and a countable intersection over integer time intervals shows that both equations hold almost surely simultaneously for all nonnegative times.
Thus $X,Y$ are exact weak solutions driven by the same Brownian motion in a single global filtration.
\end{proof}

\subsection{Passing separation to the limit and proving the main theorem}

Proposition~\ref{li:equation-identification} identifies the joint limit of the immigration approximations as a global exact solution of the original equation.
To show that this limiting solution and the given exact solution are not indistinguishable,
we must pass the uniform mass separation of Proposition~\ref{co:separation} to the limit.
The comparison window $I=[u,v]$ is bounded away from time zero,
so both state processes converge uniformly on the entire comparison interval $[u,v+\delta]$.
Continuity of the mass-difference functional then transfers the separation probability at the fixed threshold to the limit,
and the resolvent mass difference yields a quantitative lower bound for the state difference.

\begin{lemma}[Preservation of mass separation in the limit]
\label{li:gap-closedness}
Let $I=[u,v]$, $\delta$, $d_0/2$ and $\eta_*$ be the fixed birth window, comparison age, mass threshold and probability lower bound from Proposition~\ref{co:separation}.
For continuous functions $x,y$ on $[u,v+\delta]$, define
\[
 \Phi(x,y)=\sup_{s\in I}\int_0^\delta L_\beta(\delta-h)(x(s+h)-y(s+h))\,\mathrm dh.
\]
Then $\Phi$ is continuous in the uniform norm on the two paths,
and the joint limit $(Y,X)$ above satisfies
\begin{equation}\label{li:limit-mass-gap}
 \mathbb P\bigl(\Phi(Y,X)\ge d_0/2\bigr)\ge\eta_*.
\end{equation}
In particular, writing $B_\delta=\int_0^\delta L_\beta(h)\,\mathrm dh$ and setting
\begin{equation}\label{li:state-gap-constants}
 r_*=\frac{d_0}{2B_\delta}>0,\qquad c_*=\eta_*>0,
\end{equation}
we have
\[
 \mathbb P\left(\sup_{0\le t\le T_*}(Y_t-X_t)\ge r_*\right)\ge c_*.
\]
\end{lemma}

\begin{proof}
Write $J=[u,v+\delta]$.
Since $L_\beta\in L^1(0,\delta)$, for any $x,y,\widetilde x,\widetilde y\in C(J)$,
\[
 |\Phi(x,y)-\Phi(\widetilde x,\widetilde y)|
 \le\|L_\beta\|_{L^1(0,\delta)}\|(x-y)-(\widetilde x-\widetilde y)\|_{C(J)}.
\]
Thus $\Phi$ is continuous and, in particular, Borel measurable.
Since $u>0$, \eqref{li:state-convergence} and the locally uniform convergence of $X^n$ imply that $(Y^n,X^n)$ converges jointly and uniformly on $J$ to $(Y,X)$ almost surely.
Therefore
\[
 \Phi(Y^n,X^n)\longrightarrow\Phi(Y,X)\qquad\text{a.s.}
\]

By Proposition~\ref{co:separation}, for all sufficiently small $\varepsilon_n$, each approximating system satisfies $\mathbb P(\Phi(Y^n,X^n)\ge d_0/2)\ge\eta_*$.
The constants in that proposition are independent of the birth-time cutoff,
so the separation threshold and probability lower bound remain unchanged as $T_n\uparrow\infty$.
Applying the Portmanteau theorem to the closed set $[d_0/2,\infty)$ yields
\[
 \mathbb P(\Phi(Y,X)\ge d_0/2)
 \ge\limsup_{n\to\infty}\mathbb P(\Phi(Y^n,X^n)\ge d_0/2)\ge\eta_*.
\]
This proves \eqref{li:limit-mass-gap}.

On the other hand, $v+\delta<T_*$ and the strict positivity of $L_\beta$ on $(0,\delta]$ give
\[
 \Phi(Y,X)\le B_\delta\sup_{0\le t\le T_*}(Y_t-X_t).
\]
Since $B_\delta>0$, \eqref{li:limit-mass-gap} implies
\[
 \mathbb P\left(\sup_{0\le t\le T_*}(Y_t-X_t)\ge\frac{d_0}{2B_\delta}\right)\ge\eta_*.
\]
The desired state separation estimate follows from \eqref{li:state-gap-constants}.
\end{proof}

\begin{proof}[Proof of Theorem~\ref{thm:main}]
Start from any global nonnegative continuous weak solution $(X,W)$ of the original equation.
Under the strictly subcritical condition $0<p=2\gamma<1/a$,
Section~\ref{sec:construction-coupling} constructs finite immigrant clan systems driven by the same Brownian motion as this solution.
Combining the history control from Section~\ref{sec:history} with the single-clan mass estimates from Section~\ref{cl:mass-estimate-section},
Proposition~\ref{co:separation} establishes mass separation independent of the approximation parameters and the finite birth-time cutoff.

By Lemma~\ref{li:tightness}, a jointly weakly convergent subsequence can be extracted in the global continuous path space.
Lemma~\ref{li:identification} and Proposition~\ref{li:equation-identification} show that, in the usual augmentation of the natural filtration of the limiting quintuple,
$X,Y$ have the same initial value $x_0$, are driven by the same Brownian motion $W$, and both satisfy the original equation \eqref{eq:target}.
The joint law of the exact solution $(X,W)$ remains the prescribed joint law.
By \eqref{li:limit-moments}, for every $T<\infty$ and $v\ge1$,
\[
 \mathbb E\sup_{0\le t\le T}(X_t^v+Y_t^v)<\infty.
\]
By Lemma~\ref{li:gap-closedness}, taking
\[
 r_*=\frac{d_0}{2\int_0^\delta L_\beta(h)\,\mathrm dh}>0,\qquad
 c_*=\eta_*=\frac{p_0\Lambda}{4}>0,
\]
we obtain
\[
 \mathbb P\left(\sup_{0\le t\le T_*}(Y_t-X_t)\ge r_*\right)\ge c_*.
\]
The birth window can be fixed once $T_*$ is given,
and all remaining parameters are chosen as in the proof of Proposition~\ref{co:separation}.
Thus $T_*,r_*,c_*$ depend only on the fixed model parameters.
The two solutions consequently have different paths with positive probability,
and pathwise uniqueness fails for the original equation within the class of nonnegative continuous solutions.
\end{proof}

\appendix

\section{Boundary properties and the input condition}
\label{sec:boundary}\label{app:boundary}

The diffusion coefficient $x^\gamma$ is locally Lipschitz on the positive
half-line and loses regularity only at zero.
The nonzero input condition $x_0+b>0$ in the main theorem ensures that the
cumulative input $A$ is strictly increasing, as required for the clan
construction.
The following proposition clarifies the roles of the zero boundary and
the nonzero input condition in pathwise nonuniqueness.

\begin{proposition}[Pathwise uniqueness before hitting zero and with zero input]
\label{bd:boundary-input}
\label{bd:before-zero}\label{bd:zero-input}
\leavevmode
\begin{enumerate}
\item[(i)]
Let $x_0>0$, and let $X,Y$ be two nonnegative continuous solutions
of~\eqref{eq:target} on the same filtered probability space, driven by
the same Brownian motion. Set
\[
 \tau_0=\inf\{t\ge0:X_t\wedge Y_t=0\}.
\]
Then, almost surely, $X_t=Y_t$ simultaneously for all $0\le t\le\tau_0$.
In particular, the two solutions have the same first hitting time of zero.

\item[(ii)]
If $x_0=b=0$ and the remaining parameters are in the range considered in
this paper, every nonnegative continuous weak solution of~\eqref{eq:target}
is identically zero.
Thus pathwise uniqueness holds under zero input.
\end{enumerate}
\end{proposition}

\begin{proof}
To prove (i), fix $T<\infty$, take an integer $n$ large enough that
$n^{-1}<x_0<n$, and define
\[
 \tau_n=T\wedge\inf\{t\ge0:X_t\wedge Y_t\le n^{-1}
 \ \text{or}\ X_t\vee Y_t\ge n\}.
\]
Write $D=X-Y$.
Since $x\mapsto x^\gamma$ is Lipschitz on the compact interval
$[n^{-1},n]$, localization yields a moment estimate for the difference.

For a deterministic $t\in[0,T]$, define the convolution with stopped
source processes by
\[
\begin{aligned}
 D_t^{(n)}
 ={}&\beta\int_0^tK_a(t-s)\mathbf1_{\{s\le\tau_n\}}D_s\,\mathrm ds\\
 &+\sigma\int_0^tK_a(t-s)\mathbf1_{\{s\le\tau_n\}}
 (X_s^\gamma-Y_s^\gamma)\,\mathrm dW_s.
\end{aligned}
\]
Only the integrands are stopped; the observation time $t$ in the kernel
remains fixed.
Locality of stochastic integration gives $D_t^{(n)}=D_t$ on
$\{t\le\tau_n\}$.

Let $c_n$ be the Lipschitz constant of $x^\gamma$ on $[n^{-1},n]$, and set
\[
 f_n(t)=\mathbb E[\mathbf1_{\{t\le\tau_n\}}|D_t|^2].
\]
The stopped coefficients are bounded and $K_a\in L^2(0,T)$.
Applying Cauchy--Schwarz to the drift term and It\^o's isometry to the
stochastic convolution gives
\[
 f_n(t)\le\mathbb E|D_t^{(n)}|^2
 \le C_{n,T}\int_0^t(t-s)^{2a-2}f_n(s)\,\mathrm ds.
\]
Since $a>1/2$, the kernel on the right is integrable near zero.
Write $\omega=2a-1>0$.
Using $f_n\le4n^2$ and iterating the convolution inequality yields
\[
 f_n(t)\le4n^2
 \frac{[C_{n,T}\Gamma(\omega)]^j t^{j\omega}}
 {\Gamma(j\omega+1)},\qquad j\ge1.
\]
The right-hand side tends to zero as $j\to\infty$.
Thus $f_n(t)=0$ for every deterministic $t\in[0,T]$.

Taking the probability-one intersection over rational times and using
continuity of $X,Y$ gives, almost surely,
\[
 X_t=Y_t,\qquad 0\le t\le\tau_n.
\]
Continuous paths are bounded on finite intervals, and both $X$ and $Y$
have a strictly positive minimum on every compact interval strictly
before $\tau_0$.
Consequently, $\tau_n\uparrow T\wedge\tau_0$.
Letting $n\to\infty$ and then taking $T$ over the positive integers proves
(i).

For (ii), Lemma~\ref{cl:uniform-moments} also applies when the deterministic
input is zero.
Hence, for every finite $t\ge0$,
\[
 \mathbb E\int_0^tK_a(t-s)^2X_s^p\,\mathrm ds<\infty.
\]
The stochastic convolution in the original equation is therefore
square-integrable and has mean zero.
Set $m(t)=\mathbb E X_t$.
Taking expectations in~\eqref{eq:target} gives
\[
 m(t)=\beta\int_0^tK_a(t-s)m(s)\,\mathrm ds.
\]
For fixed $T<\infty$, the moment estimate implies
$B_T=\sup_{t\le T}m(t)<\infty$.
Using $K_a^{*j}(t)=t^{ja-1}/\Gamma(ja)$ and iterating the integral equation,
\[
 0\le m(t)\le B_T\frac{|\beta|^jt^{ja}}{\Gamma(ja+1)}
 \longrightarrow0,\qquad j\to\infty.
\]
Thus $m(t)=0$ for every $t\in[0,T]$.
Nonnegativity gives $X_t=0$ almost surely at every deterministic $t\ge0$.
Countability of the rational times and continuity of the paths then imply
$X\equiv0$.
\end{proof}

\section*{AI Disclosure}

The authors acknowledge the use of GPT-6 Astra (OpenAI)
as an auxiliary tool in developing the proof strategy
and mathematical arguments presented in this paper.
The arguments were subsequently reviewed and refined
by the authors.

\end{document}